\documentclass[12pt]{article}
\usepackage{amsmath,amssymb,amsthm}
\usepackage[normalem]{ulem}
\usepackage{needspace}
\usepackage{algorithm}
\usepackage{algpseudocode}
\usepackage{graphicx,booktabs}
\usepackage{tikz}
\usetikzlibrary{arrows.meta}
\usepackage{tcolorbox}
\tcbuselibrary{breakable,skins}
\RequirePackage[numbers]{natbib}
\RequirePackage[colorlinks,citecolor=blue]{hyperref}

\newcommand{\norm}[1]{\left\lVert#1\right\rVert}
\DeclareMathOperator{\av}{av}
\usepackage[intoc,noprefix,notocbasic]{nomencl}

\usepackage{color}

\usepackage[margin = 2.2cm]{geometry}
\theoremstyle{plain}
\newtheorem{thm}{Theorem}[section]
\newtheorem{lem}[thm]{Lemma}
\newtheorem{cor}[thm]{Corollary}
\newtheorem{prop}[thm]{Proposition}
\theoremstyle{definition}
\newtheorem{defn}[thm]{Definition}
\newtheorem{example}{Example}[section]
\theoremstyle{remark}
\newtheorem{rem}{Remark}[section]

\definecolor{darkred}{rgb}{0.8, 0.0, 0.0}
\definecolor{darkgreen}{rgb}{0.0, 0.8, 0.0}
\definecolor{darkblue}{rgb}{0.0, 0.0, 0.7}
\definecolor{actiongreen}{HTML}{145A32}
\definecolor{actiongreenback}{HTML}{F4FAF6}

\title{The $G$--Equivariant Gromov--Wasserstein distance}
\author{Facundo M\'emoli \and Tom Needham \and Trung Nghia Nguyen}

\begin{document}
\maketitle

\begin{abstract}
For $p\in[1,\infty]$, we introduce the $G$--Equivariant
Gromov--Wasserstein distance on
metric measure spaces with a continuous $G$--action of a fixed
topological group $G$ and a $G$--invariant probability measure, by restricting the
Gromov--Wasserstein problem to couplings invariant under the diagonal
$G$--action. We establish attainment and
metricity up to $G$--isomorphism, study its geometric and topological
properties and its behavior under changes of the acting group, develop
lower bounds sensitive to symmetry, and give finite optimization formulations. Experiments on planar curves with
different $C_2$--actions illustrate the lower bounds and finite
optimization formulations.
\end{abstract}

\tableofcontents
\begingroup
\small
\raggedright
\setlength{\nomitemsep}{1pt}
\renewcommand{\nomgroup}[1]{}
\renewcommand{\nompreamble}{Symbols are listed in order of first appearance in the text.\par\medskip}
\makeatletter
\nom@tempdim=4.5cm\relax
\makeatother
\begin{thenomenclature}
\nomgroup{A}
  \item [{$\mathcal P_p(X)$}]\begingroup Borel probabilities: finite $p$-moment ($p<\infty$), bounded support ($p=\infty$) (\S\ref{subsecGWbackground}).\nomeqref {0}\nompageref{2}
  \item [{$\mathcal M_p$}]\begingroup Metric measure spaces (mm-spaces) of order $p$ (\S\ref{subsecGWbackground}).\nomeqref {0}\nompageref{2}
  \item [{$\mathcal C(\mu_X,\mu_Y)$}]\begingroup Probability measures on $X\times Y$ with marginals $\mu_X,\mu_Y$ (\S\ref{subsecGWbackground}).\nomeqref {0}\nompageref{2}
  \item [{$\operatorname{dis}_p(\mu)$}]\begingroup $p$-distortion of $\mu$ (Def.~\ref{defGWdistance}).\nomeqref {0}\nompageref{2}
  \item [{$d_{\mathrm{GW},p}$}]\begingroup Standard Gromov--Wasserstein distance (Def.~\ref{defGWdistance}).\nomeqref {0}\nompageref{2}
  \item [{$\alpha_X$}]\begingroup $G$--action on $X$ (\S\ref{subsecgroupactions}).\nomeqref {0}\nompageref{2}
  \item [{$\sigma_G$}]\begingroup Haar probability measure on compact $G$ (\S\ref{subsecgroupactions}).\nomeqref {0}\nompageref{2}
  \item [{$\mathcal C^G\bigl((\mu_X,\alpha_X),(\mu_Y,\alpha_Y)\bigr)$}]\begingroup $G$--couplings of $(\mu_X,\alpha_X)$ and $(\mu_Y,\alpha_Y)$ (Def.~\ref{defGcouplings}).\nomeqref {0}\nompageref{2}
  \item [{$d_{\mathrm W,p}^{(Z,d_Z)}$}]\begingroup Wasserstein distance on $(Z,d_Z)$, abbreviated $d_{\mathrm W,p}^{Z}$ (\S\ref{subsecequivariantOT}).\nomeqref {0}\nompageref{2}
  \item [{$d_{\mathrm W,p}^{Z,G}$}]\begingroup Invariant Wasserstein distance between $G$--invariant measures on $(Z,d_Z)$ with a fixed continuous action $\alpha_Z$ (\S\ref{subsecequivariantOT}).\nomeqref {0}\nompageref{2}
  \item [{$\av^G$}]\begingroup Haar averaging operator (\S\ref{subsecequivariantOT}).\nomeqref {0}\nompageref{2}
  \item [{$\mathcal M_p^G,\ \mathcal M_{p,\mathrm{isom}}^G$}]\begingroup $G$--mm-spaces, with isometric $G$--actions for the latter (Def.~\ref{defGmetricspaces}).\nomeqref {0}\nompageref{2}
  \item [{$d_{\mathrm{GW},p}^{G}$}]\begingroup $G$--Equivariant Gromov--Wasserstein distance (Def.~\ref{defGGWdistance}).\nomeqref {0}\nompageref{2}
  \item [{$\mathbb M_p^G,\ \mathbb M_{p,\mathrm{isom}}^G$}]\begingroup $G$-isomorphism classes in $\mathcal M_p^G$ and $\mathcal M_{p,\mathrm{isom}}^G$, respectively (Theorem~\ref{thmmetricityGA-GW}).\nomeqref {0}\nompageref{2}
  \item [{$Z_{G,p}$}]\begingroup Target space for the network embedding: $L^p(G\times G,\sigma_G^{\otimes2};\mathbb R)$ for $p<\infty$, $C(G\times G,\mathbb R)$ for $p=\infty$; see~\eqref{eq:zgw-target}.\nomeqref {0}\nompageref{2}
  \item [{$(\mathcal X,\alpha_X)/G$}]\begingroup Quotient mm-space for a compact group acting isometrically (\S\ref{subsecgroupsquotients}).\nomeqref {0}\nompageref{2}
  \item [{$dh_X(x),\ s_{X,p}(x)$}]\begingroup Local distance distribution and $p$-eccentricity at $x$ (\S\ref{subsubsecGWGlowerbounds}).\nomeqref {0}\nompageref{2}
  \item [{$\operatorname{FLB}_p,\ \operatorname{SLB}_p,\ \operatorname{TLB}_p$}]\begingroup First, second, and third GW lower bounds, respectively (\S\ref{subsubsecGWGlowerbounds}).\nomeqref {0}\nompageref{2}
  \item [{$\begin{aligned}[t]\mathcal C^G\bigl(&(\mu_X^{\otimes2},\alpha_{X\times X}),\\[-2pt]&(\mu_Y^{\otimes2},\alpha_{Y\times Y})\bigr)\end{aligned}$}]\begingroup \parbox[t]{\linewidth}{$G$--couplings of $(\mu_X^{\otimes2},\alpha_{X\times X})$ and $(\mu_Y^{\otimes2},\alpha_{Y\times Y})$ (\S\ref{subsubsecGWGlowerbounds}).}\nomeqref {0}\nompageref{2}
  \item [{$\begin{aligned}[t]\mathcal C^{G\times G}\bigl(&(\mu_X^{\otimes2},\alpha_X\times\alpha_X),\\[-2pt]&(\mu_Y^{\otimes2},\alpha_Y\times\alpha_Y)\bigr)\end{aligned}$}]\begingroup \parbox[t]{\linewidth}{$(G\times G)$--couplings of $(\mu_X^{\otimes2},\alpha_X\times\alpha_X)$ and $(\mu_Y^{\otimes2},\alpha_Y\times\alpha_Y)$ (\S\ref{subsubsecGWGlowerbounds}).}\nomeqref {0}\nompageref{2}
  \item [{$c_{\mathcal X,\mathcal Y,p}^G(x,y)$}]\begingroup $\inf_{\mu\in\mathcal C^G((\mu_X,\alpha_X),(\mu_Y,\alpha_Y))}\norm{d_X(x,\cdot)-d_Y(y,\cdot)}_{L^p(\mu)}$, for $x\in X$ and $y\in Y$ (\S\ref{subsubsecGWGlowerbounds}).\nomeqref {0}\nompageref{2}
  \item [{$\operatorname{FLB}_p^G,\ \operatorname{SLB}_p^G,\ \operatorname{TLB}_p^G$}]\begingroup First, second, and third $G$--lower bounds, respectively (\S\ref{subsubsecGWGlowerbounds}).\nomeqref {0}\nompageref{2}
  \item [{$\operatorname{SLB}_p^{G\times G}$}]\begingroup Second lower bound, using $(G\times G)$--couplings of $(\mu_X^{\otimes2},\alpha_X\times\alpha_X)$ and $(\mu_Y^{\otimes2},\alpha_Y\times\alpha_Y)$ (\S\ref{subsubsecGWGlowerbounds}).\nomeqref {0}\nompageref{2}
  \item [{$\operatorname{TLB}_p^{G\times G}$}]\begingroup Third lower bound, using $c_{\mathcal X,\mathcal Y,p}^G$ and $G$--couplings of $(\mu_X,\alpha_X)$ and $(\mu_Y,\alpha_Y)$ (\S\ref{subsubsecGWGlowerbounds}).\nomeqref {0}\nompageref{2}
  \item [{$\operatorname{PLB}_p^G(\alpha_1,\alpha_2)$}]\begingroup Profile lower bound for two actions on the same mm-space: $\tfrac14\sup_{g\in G}\lvert\rho_{\alpha_1,p}(g)-\rho_{\alpha_2,p}(g)\rvert$ (Proposition~\ref{propSameSpaceActions}).\nomeqref {0}\nompageref{2}
  \item [{$\mathcal U(a,b),\ \mathcal U^G(a,b)$}]\begingroup Matrices of couplings of $\mu_X$ and $\mu_Y$, and of $G$--couplings of $(\mu_X,\alpha_X)$ and $(\mu_Y,\alpha_Y)$, respectively (\S\ref{subsecfiniteGGW}).\nomeqref {0}\nompageref{2}
  \item [{$\Delta_{\mathcal X,\mathcal Y,p}^G\bigl((i,j),(k,\ell)\bigr)$}]\begingroup $\norm{d_X(\alpha_X(g,i),\alpha_X(g',k))-d_Y(\alpha_Y(g,j),\alpha_Y(g',\ell))}_{\ell^p(G\times G)}$, with the norm taken over $(g,g')\in G\times G$, for $i,k\in X$ and $j,\ell\in Y$ (\S\ref{subsecfiniteGGW}).\nomeqref {0}\nompageref{2}
  \item [{$Q^G(\mu)$}]\begingroup Quadratic objective on $\mathcal U(a,b)$ for $p=2$ (\S\ref{subsecnumericalscheme}).\nomeqref {0}\nompageref{2}
\end{thenomenclature}
\endgroup

\section{Introduction}

The Gromov--Wasserstein (GW) distance compares two metric measure spaces
without requiring either a common ambient space or a known correspondence
between their points. In M\'emoli's distortion formulation~\cite{Mem07,Mem11},
a coupling of the two measures is regarded as a probabilistic correspondence. Draw two
matched pairs $(x,y)$ and $(x',y')$ independently from this coupling and
compare $d_X(x,x')$ with $d_Y(y,y')$. The GW distance is one half of the
least $L^p$-distortion over all couplings; see~\cite{MemOverview14} for an
overview. This construction gives a geometry
on the space of metric measure spaces; Sturm's monograph~\cite{Stu23}
studies its geodesics and curvature. Related constructions compare heat
kernels~\cite{MemSpectral11}, weighted networks~\cite{ChoMem19}, and, more
generally, networks whose pairwise measurements take values in a metric
space $Z$~\cite{BaMeNeNi25,BaMeNeNi26}.

The GW framework has also generated a substantial literature on
applications, extensions, and statistical and computational properties.
Applications include cross-lingual alignment~\cite{AlvJaa18},
the comparison and alignment of biological data~\cite{DemEtAl22,GovEtAl23},
shape correspondence~\cite{SolPeyKimSra16}, averaging of kernel and
distance matrices~\cite{PeyCutSol16}, and graph matching and
embedding~\cite{XuEtAl19,chowdhury2021generalized}; a
GW-inspired variant, the Risk distance, compares supervised learning problems
by coupling their data distributions and matching their hypotheses~\cite{MemVosWil25}.
Fused GW incorporates pointwise
features~\cite{VayEtAl19,VayEtAl20} and has been applied to tissue-slice
alignment~\cite{ZeiEtAl22}, while unbalanced GW allows unequal total
masses~\cite{SejViaPey21}; their combination has been used to align
cortical surfaces~\cite{ThuEtAl22}. Statistical and computational
developments include sample complexity bounds for quadratic Euclidean
GW~\cite{ZhaEtAl24}, stability results and algorithms for entropic
regularization~\cite{RioGolKat24}, tests for equality of random graph
laws up to vertex relabeling~\cite{RioGolKatGraphs}, and methods for
testing and classification based on distance distributions and GW
lower bounds~\cite{WeiProTamMun24,SteRodOttMun26}. Structural work
also investigates conditions for the existence of optimal maps
and the structure of optimal couplings~\cite{DumLacVia25}.

Classical lower
bounds for GW use eccentricities and distance distributions~\cite{Mem07,Mem11}.
For instance, the second lower bound (SLB) compares the laws of $d_X(x,x')$
and $d_Y(y,y')$, where the two points in each space are sampled independently. The third lower bound (TLB) compares the distributions of distances
from individual base points, optimizing over couplings of those
base points.  When the spaces carry prescribed actions of a common group, these bounds
ignore the actions; the refinements we develop in
Section~\ref{subsecGlowerbounds} can distinguish inequivalent actions even
on the same underlying metric measure space.
The question underlying these refinements is: \emph{how much distortion is
unavoidable when a correspondence must respect the prescribed group actions?}

Our motivation comes from the equivariant Gromov--Hausdorff
distance of Lim and M\'emoli~\cite{LimMem26}, where one compares spaces
using correspondences invariant under the diagonal $G$--action. Here we
use the measure-theoretic analogue: couplings invariant under the
diagonal $G$--action.  Fix a topological group $G$. By a $G$--mm-space $(\mathcal{X},\alpha_X)$ we mean a metric measure
space $\mathcal{X}=(X,d_X,\mu_X)$ with a continuous $G$--action $\alpha_X:G\times X\to X$ preserving its probability measure;
the action need not be isometric. For a coupling $\mu$ between two such
spaces, we require that if $(x,y)$ has law $\mu$, then
$(\alpha_X(g,x),\alpha_Y(g,y))$ also has law $\mu$ for every $g\in G$.
Thus it is the \emph{matching} that must be invariant under the diagonal
action, not just its two marginals. Minimizing the usual GW distortion
over these couplings, with the same factor of one half, defines the
$G$--Equivariant Gromov--Wasserstein distance
(Definition~\ref{defGGWdistance}).

Even a two-point space illustrates the effect of the equivariance
constraint.  Give its two points
equal mass, let $C_2$ act trivially on one copy, and let its generator
exchange the points on the other. The identity matches all distances
exactly, so standard GW gives zero. Yet no map can intertwine the actions:
the image of either point would have to be fixed by the exchange.
A probabilistic correspondence can respect both actions, but it must match
each point of the first copy equally to both points of the second. This
forces positive distortion (Example~\ref{exdifferentactions}).

\paragraph{Main results.} Here we overview our main results.

\smallskip
\noindent
\emph{Metric and geometric properties.} For every $p\in[1,\infty]$, an optimal invariant coupling exists
(Theorem~\ref{thmattainmentGA-GW}), and the distance vanishes exactly when
a measure-preserving isometry intertwines the two actions
(Theorem~\ref{thmmetricityGA-GW}). Restricting both actions to a subgroup
can only decrease the distance (Proposition~\ref{proppullbackG-GW}); the
full distance is the supremum of the restricted distances over all finitely
generated subgroups (Proposition~\ref{propfinitelygeneratedG-GW}).
For fixed $G$, the resulting metric space of isomorphism classes is
geodesic (Theorem~\ref{thm:G-geodesic}). We also study completeness and separability, showing that these
properties depend on whether the actions are isometric and on the
acting group.

\smallskip
\noindent\emph{Symmetry sensitive lower bounds.}   For isometric actions, the natural
$G$--invariant versions of the classical first, second, and third
lower bounds coincide with their classical counterparts
(Proposition~\ref{propGchainineq}(a)).
We construct two stronger $G\times G$ lower bounds  $\operatorname{SLB}_p^{G\times G}$ and $\operatorname{TLB}_p^{G\times G}$  that can
distinguish actions on the same underlying metric measure space
(Proposition~\ref{propSameSpaceActions}): both are positive for the
trivial and flip actions in the two-point example, for every $p$
(Remark~\ref{remSameSpaceActionProfiles}(a)).

\smallskip
\noindent\emph{Haar averaging and finite computation.} When $G$ is compact, we can minimize
over all couplings by taking the Haar $L^p$-norm of the distortion over two
independent group elements: one acts on both entries of the matched pair
$(x,y)$, the other on both entries of $(x',y')$. Haar averaging any minimizing
coupling then gives an optimal invariant coupling
(Corollary~\ref{cor:compact-haar-ggw}).
This gives the matrix formulation used for finite spaces and finite groups
(Section~\ref{subsecfiniteGGW}).

For finite groups acting on finite
spaces and $1\le p<\infty$, we compute the lower bounds
$\operatorname{SLB}_p^{G\times G}$ and $\operatorname{TLB}_p^{G\times G}$
in polynomial time by solving linear transport problems
(Section~\ref{subsecfiniteboundcomputations}); for the equivariant GW distance
itself, we give a numerical scheme that produces a feasible upper bound at
$p=2$ (Section~\ref{subsecnumericalscheme}).

\medskip
\noindent
\emph{Numerical illustration.} On a synthetic collection of planar
curves with three prescribed $C_2$--actions, both refined lower bounds
correctly classify all sixty queries by action type, even when the
query's entire curve family is withheld. Standard GW, which does not
record the actions, attains the $1/3$ baseline
(Table~\ref{tabplanarCtworesults}).

\paragraph{Related work.} For a fixed group action, one can
seek invariant features that distinguish its orbits, as in the max filters
of Cahill, Iverson, Mixon and Packer~\cite{CahIveMixPac25}.
Here the actions are themselves part of the data: we seek a correspondence
between two spaces that respects how the same group acts on each.
Consider two shapes, each equipped with a
reflection. If a point on the first shape is matched to a point on the
second, we may want their reflected partners to be matched as well.
Preserving distances alone does not impose this condition. It appears
explicitly in the functional maps framework, where a correspondence can
be required to intertwine symmetry operators~\cite[Section~5.4]{OvsEtAl12},
and in the joint estimation of shape maps and symmetries~\cite{SunEtAl18}.

In the context of GW distances, Takeda and Akagi~\cite{TakAka25}
exploit cyclic symmetry to accelerate finite matching problems.
Their algorithms preserve coupling matrices that are invariant under
applying the same cyclic shift on both sides. Our question is different:
given two spaces equipped with prescribed actions of a fixed topological
group, how well can they be matched \emph{while respecting those actions}?
We develop a metric theory for this comparison and derive lower bounds
that retain information about the prescribed actions.

Zaev studies couplings invariant under the diagonal group action in the
Monge--Kantorovich problem and in the associated invariant Wasserstein
distance~\cite{Zae14,Zae15}. Moameni~\cite{Moa16} gives
conditions on the cost and the marginals under which an optimal plan for the
unrestricted Kantorovich problem can be chosen invariant.
The difference is in the cost. In invariant optimal transport one specifies
a cost for matching $x$ to $y$. In equivariant GW one asks instead how well
the distance between $x$ and $x'$ agrees with the distance between their
respective partners $y$ and $y'$. No distance from a point of one space to
a point of the other is needed.

\paragraph{Acknowledgments.}
Facundo M\'emoli acknowledges support from the National Science Foundation
through grants CCF-2523653 and DMS-2524362. Tom Needham acknowledges support from the National Science Foundation through grants DMS-2324962 and CIF-2526630.

In preparing this manuscript, the authors used OpenAI's ChatGPT and Codex
to explore calculations, identify possible gaps or ambiguities in proofs,
and revise the exposition. The authors take full responsibility for the
manuscript, including the correctness of all mathematical arguments.

\section{Background}
We recall the Gromov--Wasserstein distance, $G$--actions,
and Haar measure, then discuss $G$--Equivariant optimal transport and
Haar averaging.
\subsection{Gromov--Wasserstein distance}
\label{subsecGWbackground}
Fix $p\in[1,\infty]$. Throughout this paper, we use the
convention $1/\infty=0$. All metric spaces in this paper are assumed to be
Polish, meaning complete and separable. An \textit{isometry} between metric
spaces $(X,d_X)$ and $(Y,d_Y)$ is a surjective map $\psi:X\to Y$ satisfying
$d_Y\bigl(\psi(x),\psi(x')\bigr)=d_X(x,x')$ for all $x,x'\in X$.
For a metric space $(X,d_X)$, where
$d_X:X\times X\to[0,\infty)$, let $\mathcal{P}(X)$ denote the set of Borel
probability measures on $X$.
When $X$ is Polish, we equip $\mathcal P(X)$ with the weak topology.
For $\eta\in\mathcal{P}(X)$, its \textit{support}, denoted by $\operatorname{supp}(\eta)$, is the set of points $x\in X$ such that every open neighborhood of $x$ has positive $\eta$--measure.
For $p<\infty$ and $x_0\in X$, the \textit{$p$--th moment} of
$\eta\in\mathcal P(X)$ about $x_0$ is
\[
    \int_X d_X(x_0,x)^p\,\eta(dx).
\]
We say that $\eta$ has \textit{finite $p$--th moment} if the displayed integral
is finite for some $x_0\in X$; by the triangle inequality, it is then finite
for every $x_0\in X$. For $p<\infty$, let
$\mathcal P_p(X)$ be the set of
probability measures with finite $p$--th moment; let $\mathcal P_\infty(X)$
be the set of probability measures with bounded support. Equivalently, for every
$p\in[1,\infty]$, a probability measure $\eta$ on $X$ belongs to
$\mathcal P_p(X)$ if and only if $d_X$ belongs to
$L^p(\eta^{\otimes2})$.

Let $\mathcal M_p$ denote the collection of triples
$\mathcal X=(X,d_X,\mu_X)$ such that $(X,d_X)$ is Polish,
$\mu_X\in\mathcal P_p(X)$, and $\operatorname{supp}(\mu_X)=X$. We call
the elements of $\mathcal M_p$ \textit{metric measure spaces}, abbreviated
as \textit{mm-spaces}. Two mm-spaces
$\mathcal{X}=(X,d_X,\mu_X)$ and
$\mathcal{Y}=(Y,d_Y,\mu_Y)$ are \textit{isomorphic}, written
$\mathcal X\cong\mathcal Y$, if there exists an
isometry $\psi:X\to Y$ such that $\psi_{\#}\mu_X=\mu_Y$. A
\textit{coupling} of $\mu_X\in\mathcal{P}(X)$ and
$\mu_Y\in\mathcal{P}(Y)$ is a probability measure
$\mu\in\mathcal{P}(X\times Y)$ whose marginals are $\mu_X$ and $\mu_Y$:
\[
    (\pi_X)_{\#}\mu=\mu_X,\qquad (\pi_Y)_{\#}\mu=\mu_Y,
\]
where $\pi_X:X\times Y\to X$ and $\pi_Y:X\times Y\to Y$ are the coordinate projections. We denote the set of couplings between $\mu_X$ and $\mu_Y$ by $\mathcal{C}(\mu_X,\mu_Y)$.

Whenever $d_X$ and $d_Y$ occur in the same expression, we understand them as
functions on a common product space by pulling them back along the appropriate
coordinate projections. Thus, on $(X\times Y)\times(X\times Y)$,
\[
    (d_X-d_Y)\bigl((x,y),(x',y')\bigr)
    :=d_X(x,x')-d_Y(y,y').
\]

\begin{defn}[$p$--distortion and Gromov--Wasserstein distance]
\label{defGWdistance}
    Let $\mathcal{X}=(X,d_X,\mu_X)$ and
    $\mathcal{Y}=(Y,d_Y,\mu_Y)$ belong to $\mathcal{M}_p$. Define
    the \textit{$p$--distortion} of $\mu\in\mathcal{C}(\mu_X,\mu_Y)$ by
    \begin{equation}\label{eq:p-distortion}
        \operatorname{dis}_p(\mu)
        :=\norm{d_X-d_Y}_{L^p(\mu\otimes\mu)}.
    \end{equation}
    When $p=\infty$,
    \[
        \operatorname{dis}_\infty(\mu)
        =\operatorname*{ess\,sup}_{\mu\otimes\mu}|d_X-d_Y|
        =\sup_{(x,y),(x',y')\in\operatorname{supp}(\mu)}\left|d_X(x,x')-d_Y(y,y')\right|.
    \]
    The \textit{Gromov--Wasserstein distance} is
    \begin{equation}\label{eq:GW-distance}
        d_{\mathrm{GW},p}(\mathcal{X},\mathcal{Y}):=\frac{1}{2}\inf_{\mu\in\mathcal{C}(\mu_X,\mu_Y)}\operatorname{dis}_p(\mu).
    \end{equation}
\end{defn}

For every $\mu\in\mathcal C(\mu_X,\mu_Y)$, Minkowski's inequality and the
marginal identities give
\[
    \operatorname{dis}_p(\mu)
    \leq
    \norm{d_X}_{L^p(\mu_X\otimes\mu_X)}
    +\norm{d_Y}_{L^p(\mu_Y\otimes\mu_Y)}
    <\infty.
\]
Hence $d_{\mathrm{GW},p}(\mathcal X,\mathcal Y)$ is finite for all
$\mathcal X,\mathcal Y\in\mathcal M_p$.

\begin{thm}[GW attainment and metricity]\label{thmclassicalGWmetric}
    For every $p\in[1,\infty]$, the infimum defining $d_{\mathrm{GW},p}$ is attained, and $d_{\mathrm{GW},p}$ defines a metric on the isomorphism classes of $\mathcal{M}_p$.
\end{thm}
M\'emoli introduced the GW distance and established attainment and metricity
for compact mm-spaces for every
$p\in[1,\infty]$
\cite[Theorem~5.1(a) and Corollary~10.1]{Mem11}.
For a proof in this generality, see
\cite[Lemmas~1.7, 1.9, and~1.10]{Stu23}.

\subsection{\texorpdfstring{$G$--actions}{G-actions}, topological groups, and Haar measures}
\label{subsecgroupactions}

We next recall standard notions concerning $G$--actions, topological groups,
and Haar measure; see \cite{HofMor13,fol15}. Throughout this paper, all topological groups are assumed to be Hausdorff.
Let $G$ be a topological group with identity element $e_G$, and let $X$ be a
topological space. An \emph{action of $G$} (or \emph{$G$--action}) on $X$ is a continuous map
$\alpha_X:G\times X\to X$ satisfying
\[
    \alpha_X(e_G,x)=x,
    \qquad
    \alpha_X\bigl(g,\alpha_X(g',x)\bigr)=\alpha_X(gg',x)
\]
for all $g,g'\in G$ and $x\in X$. For every $g\in G$, the $G$--action map
$\alpha_X(g,\cdot)$ is bijective, with inverse
$\alpha_X(g^{-1},\cdot)$, and hence is a homeomorphism.

Fix a $G$--action $\alpha_X$ on $X$. For $x\in X$, the
\emph{$G$--orbit} of $x$ is the set
$[x]:=\{\alpha_X(g,x):g\in G\}$.
The $G$--orbits partition $X$.
We write $X/G:=\{[x]:x\in X\}$ for the set of $G$--orbits.
For this $G$--action, a map $f$ defined on $X$, a Borel probability measure
$\eta$ on $X$, and a subset $W\subseteq X$ are
called \emph{$G$--invariant}, respectively, if
\[
\begin{aligned}
    f\bigl(\alpha_X(g,x)\bigr)&=f(x)
        &&\text{for every }g\in G,\ x\in X,\\
    (\alpha_X(g,\cdot))_{\#}\eta&=\eta
        &&\text{for every }g\in G,\\
    \{\alpha_X(g,w):w\in W\}&=W
        &&\text{for every }g\in G.
\end{aligned}
\]
More generally, let $n\geq1$, and let $X_1,\ldots,X_n$ carry $G$--actions
$\alpha_{X_1},\ldots,\alpha_{X_n}$. Their \emph{diagonal $G$--action} on
$X_1\times\cdots\times X_n$ is the continuous map
\[
\begin{aligned}
    \alpha_{X_1\times\cdots\times X_n}:G\times
    (X_1\times\cdots\times X_n)
    &\longrightarrow X_1\times\cdots\times X_n,\\
    \bigl(g,(x_1,\ldots,x_n)\bigr)
    &\longmapsto
    \bigl(\alpha_{X_1}(g,x_1),\ldots,\alpha_{X_n}(g,x_n)\bigr).
\end{aligned}
\]
A Borel probability measure $\eta$ on $X_1\times\cdots\times X_n$ is
\emph{invariant under the diagonal $G$--action}
(or $G$--invariant if the $G$--actions are clear from the context) if
\[
    \bigl(\alpha_{X_1\times\cdots\times X_n}(g,\cdot)\bigr)_{\#}\eta
    =\eta
    \qquad\text{for every }g\in G.
\]

Let $G$ be a locally compact group. For $g\in G$ and $E\subseteq G$, write
$gE=\{gh:h\in E\}$ and $Eg=\{hg:h\in E\}$. A \emph{left Haar measure} on $G$ is a
nonzero Radon measure $\sigma$ which is left invariant, that is,
\[
    \sigma(gE)=\sigma(E)
\]
for every $g\in G$ and every Borel set $E\subseteq G$.
A \emph{right Haar
measure} is a nonzero Radon measure $\sigma$ which is right invariant, that is,
$\sigma(Eg)=\sigma(E)$ for every $g\in G$ and every Borel set
$E\subseteq G$.

\begin{thm}[Haar's theorem, {\cite[Theorems~2.10 and~2.20, Corollary~2.28]{fol15}}]
Every locally compact group admits a left Haar measure, which is unique up to
multiplication by a positive constant. If $G$ is compact, its Haar measure can
be uniquely normalized to a probability measure, denoted by $\sigma_G$.
Moreover, compact groups are unimodular, meaning that every left Haar
measure is also a right Haar measure. Thus, for every $g\in G$ and every
Borel set $E\subseteq G$,
\[
    \sigma_G(gE)=\sigma_G(Eg)=\sigma_G(E).
\]
\end{thm}
For a proof, see
\cite[Theorems~2.10 and~2.20, Corollary~2.28]{fol15}.

For a compact group $G$, the Haar probability measure $\sigma_G$
satisfies, for every $g'\in G$ and every $\sigma_G$--integrable function $f$,
\[
    \int_G f(g'g)\,\sigma_G(dg)
    =
    \int_G f(gg')\,\sigma_G(dg)
    =
    \int_G f(g^{-1})\,\sigma_G(dg)
    =
    \int_G f(g)\,\sigma_G(dg).
\]

\begingroup
\color{darkred}
\hypersetup{linkcolor=darkred,citecolor=darkred}
\begingroup
\color{black}
\hypersetup{linkcolor=black,citecolor=black}
\subsection{\texorpdfstring{$G$--Equivariant optimal transport}{G-Equivariant optimal transport}}
\label{subsecequivariantOT}
\label{subsecHaaraveraging}

Invariant couplings provide a common framework for the
$G$--Equivariant Gromov--Wasserstein distance and
its lower
bounds introduced below. This framework belongs to
equivariant optimal transport: Zaev studies invariant transport plans
\cite[Section~5]{Zae14} and the associated invariant Wasserstein
distance~\cite{Zae15}. We collect the needed facts here to
separate this standard transport mechanism from the metric constructions
that use it.

Throughout this subsection, $X$ and $Y$ are Polish spaces with continuous
actions $\alpha_X$ and $\alpha_Y$ of a topological group $G$, and
$\mu_X\in\mathcal P(X)$ and $\mu_Y\in\mathcal P(Y)$.

\begin{defn}[$G$--couplings and $G$--equivariant maps]\label{defGcouplings}
A \emph{$G$--coupling} of $(\mu_X,\alpha_X)$ and $(\mu_Y,\alpha_Y)$ is a
coupling $\mu\in\mathcal C(\mu_X,\mu_Y)$ invariant under the diagonal
$G$--action:
\[
    (\alpha_{X\times Y}(g,\cdot))_{\#}\mu=\mu
    \qquad\text{for every }g\in G.
\]
We denote their set by
$\mathcal C^G\bigl((\mu_X,\alpha_X),(\mu_Y,\alpha_Y)\bigr)$, or by
$\mathcal C^G(\mu_X,\mu_Y)$ when the actions are understood.
A map $\psi:X\to Y$ is \emph{$G$--equivariant} if
\[
    \psi\bigl(\alpha_X(g,x)\bigr)=\alpha_Y\bigl(g,\psi(x)\bigr)
    \qquad\text{for every }g\in G\text{ and }x\in X.
\]
\end{defn}

\begin{prop}\label{propG-couplings}
If $\mathcal C^G(\mu_X,\mu_Y)$ is nonempty, then both marginals are
$G$--invariant. Conversely, if both marginals are $G$--invariant, then
$\mu_X\otimes\mu_Y\in\mathcal C^G(\mu_X,\mu_Y)$,
and $\mathcal C^G(\mu_X,\mu_Y)$ is a nonempty compact convex subset of
$\mathcal C(\mu_X,\mu_Y)$ in the weak topology.
\end{prop}
\begin{proof}
Taking marginals of an invariant coupling proves the first implication.
Conversely, the product of two invariant marginals is invariant under the
diagonal action. The set $\mathcal C(\mu_X,\mu_Y)$ is weakly compact
\cite[Theorem~4.1]{villani08} and convex, and
\[
    \mathcal C^G(\mu_X,\mu_Y)
    =\bigcap_{g\in G}
      \left\{\mu\in\mathcal C(\mu_X,\mu_Y):
      (\alpha_{X\times Y}(g,\cdot))_{\#}\mu=\mu\right\}.
\]
Each set in this intersection is closed, since pushforward by the
continuous map $\alpha_{X\times Y}(g,\cdot)$ is weakly continuous, and
convex, since pushforward is linear. This proves the claim without any
compactness assumption on $G$.
\end{proof}

To prove the triangle inequality for
$G$--equivariant GW, we will need to glue two invariant couplings along a
common marginal. The following lifting lemma gives such a gluing by lifting
the diagonal coupling of that marginal (Lemma~\ref{lemgluing}).

\begin{lem}[$G$--equivariant lifting of couplings]\label{lemlifting}
Let $G$ be a topological group, and let $X,Y$ be Polish spaces with
continuous $G$--actions $\alpha_X,\alpha_Y$ and invariant Borel probability
measures $\mu_X,\mu_Y$, respectively. Let $Z,T$ be standard Borel spaces
on which $G$ acts by $\alpha_Z,\alpha_T$, respectively, such that, for
every fixed $g\in G$, the maps $\alpha_Z(g,\cdot)$ and
$\alpha_T(g,\cdot)$ are Borel automorphisms. Here the target actions are
allowed to be merely measurable in this fixed-$g$ sense, rather than
continuous as in the standing convention.

Let $f_X:X\to Z$ and $f_Y:Y\to T$ be $G$--equivariant Borel maps.
Every coupling
$\nu\in\mathcal C((f_X)_{\#}\mu_X,(f_Y)_{\#}\mu_Y)$ satisfying
\[
    \bigl(\alpha_Z(g,\cdot)\times\alpha_T(g,\cdot)\bigr)_{\#}\nu=\nu
    \qquad\text{for every }g\in G
\]
admits a coupling $\mu_\nu\in\mathcal C^G(\mu_X,\mu_Y)$ such that
\[
    (f_X,f_Y)_{\#}\mu_\nu=\nu.
\]
We call $\mu_\nu$ a \textit{lift} of $\nu$.

In particular, when the target actions are trivial, $G$--equivariance of
$f_X,f_Y$ means $G$--invariance, and every coupling of their pushforward
measures admits a $G$--invariant source lift. No compactness assumption on
$G$, moment conditions, or full-support assumptions are required.
\end{lem}
The proof is given in Appendix~\ref{pflemgluing}, immediately after
equivariant disintegration (Lemma~\ref{lemdisintegration}).
That result describes how conditional laws transform under each fixed
group element. Integrating the product of these conditional laws against
the invariant target coupling produces the invariant source lift.

Assume henceforth that both marginals are $G$--invariant. Given a
nonnegative Borel cost $c:X\times Y\to[0,\infty]$, the corresponding
equivariant transport problem is
\[
    \inf_{\mu\in\mathcal C^G(\mu_X,\mu_Y)}\norm{c}_{L^p(\mu)},
    \qquad p\in[1,\infty].
\]
For $p<\infty$, this is the $p$--th root of a linear transport problem
with cost $c^p$. For $p=\infty$, it is instead a bottleneck problem,
minimizing the essential supremum of $c$.

\paragraph{Invariant Wasserstein distance.}
For $p\in[1,\infty]$, a Polish metric space $(Z,d_Z)$, and
$\eta,\xi\in\mathcal P_p(Z)$, recall the Wasserstein distance of order $p$
between $\eta$ and $\xi$ \cite{villani08}:
\begin{equation}\label{eq:Wasserstein-distance}
    d_{\mathrm W,p}^{(Z,d_Z)}(\eta,\xi)
    :=\inf_{\mu\in\mathcal C(\eta,\xi)}
      \norm{d_Z}_{L^p(\mu)}.
\end{equation}
We abbreviate the superscript to $Z$ when its metric is clear. As a metric special case of invariant transport, fix one Polish metric
space $(Z,d_Z)$ with one continuous
action $\alpha_Z$, and two
$G$--invariant measures $\eta,\xi\in\mathcal P_p(Z)$; no full-support
assumption is required. For $p<\infty$, define
\begin{equation}\label{eq:invariant-Wasserstein-distance}
    d_{\mathrm W,p}^{Z,G}(\eta,\xi)
    :=\inf_{\mu\in\mathcal C^G((\eta,\alpha_Z),(\xi,\alpha_Z))}
      \left(\int_{Z\times Z}d_Z(z,z')^p\,\mu(dz\times dz')\right)^{1/p}.
\end{equation}
This is the invariant Wasserstein distance considered by Zaev~\cite{Zae15}.
At $p=\infty$, replace the integral expression by the
$\mu$--essential supremum of $d_Z$.
Dropping the invariance constraint gives the ordinary Wasserstein
distance, so $d_{\mathrm W,p}^{Z,G}(\eta,\xi)\geq
d_{\mathrm W,p}^{Z}(\eta,\xi)$ for every $p\in[1,\infty]$.
Here the ground metric and $G$--action are fixed while the invariant measures
vary; compactness of $G$ is not needed for these definitions.

When a transport cost is the distance
between two equivariant features, lifting lets us compute the transport
value directly from their distributions. In \S\ref{subsecGlowerbounds} we
use this observation to interpret three lower bounds for isometric actions
(Remark~\ref{remGfeaturelaws}).

\begin{cor}[Invariant Wasserstein distance between pushforward measures]
\label{corGwassersteinlifting}
Let $(Z,d_Z)$ be one Polish metric space with a continuous $G$--action
$\alpha_Z$, and let $f_X:X\to Z$ and $f_Y:Y\to Z$ be $G$--equivariant
Borel maps. The pushforward measures
$(f_X)_{\#}\mu_X$ and $(f_Y)_{\#}\mu_Y$ are $G$--invariant under $\alpha_Z$.
Fix $p\in[1,\infty]$ and assume
\[
    (f_X)_{\#}\mu_X,\ (f_Y)_{\#}\mu_Y\in\mathcal P_p(Z).
\]
Thus $(f_X)_{\#}\mu_X$ and
$(f_Y)_{\#}\mu_Y$ have finite $p$--th moments when $p<\infty$, and
bounded supports when $p=\infty$. No source moment assumptions are
needed, and the target action need not be isometric.

For $p<\infty$,
\[
    d_{\mathrm W,p}^{Z,G}
      \bigl((f_X)_{\#}\mu_X,(f_Y)_{\#}\mu_Y\bigr)
    =\inf_{\mu\in\mathcal C^G(\mu_X,\mu_Y)}
      \left(\int_{X\times Y}
        d_Z\bigl(f_X(x),f_Y(y)\bigr)^p\,\mu(dx\times dy)\right)^{1/p}.
\]
At $p=\infty$,
\[
    d_{\mathrm W,\infty}^{Z,G}
      \bigl((f_X)_{\#}\mu_X,(f_Y)_{\#}\mu_Y\bigr)
    =\inf_{\mu\in\mathcal C^G(\mu_X,\mu_Y)}
      \operatorname*{ess\,sup}_{(x,y)\sim\mu}
        d_Z\bigl(f_X(x),f_Y(y)\bigr).
\]
\end{cor}
\begin{proof}
This is an immediate consequence of Lemma~\ref{lemlifting}, not a
separate transport principle. Equivariance gives one inclusion in
\[
    (f_X,f_Y)_{\#}\mathcal C^G(\mu_X,\mu_Y)
    =\mathcal C^G\bigl((f_X)_{\#}\mu_X,(f_Y)_{\#}\mu_Y\bigr),
\]
and lifting gives the reverse inclusion. Pushforward preserves the
distance-cost integrals for finite $p$. At $p=\infty$, it preserves the
mass of every superlevel set of the distance cost, hence its essential
supremum. Taking infima proves both formulas.
\end{proof}

\paragraph[Haar averaging for compact groups.]{Haar averaging for compact groups.}
When $G$ is compact, averaging any coupling of two invariant
marginals over $G$ produces an invariant coupling with the same marginals.
This lets us move the invariance constraint from the coupling to the cost:
we optimize over all couplings, using a cost that accounts for the group
action. We first give the identity for a cost integrated against one
coupling, then derive its counterpart for a cost integrated against two
independent copies.

For $\eta\in\mathcal P(X)$, its
\emph{Haar average} is
\[
    \av^G(\eta):=(\alpha_X)_{\#}(\sigma_G\otimes\eta).
\]
In particular, applying this definition to the diagonal action gives
\[
    \av^G(\mu):=(\alpha_{X\times Y})_{\#}(\sigma_G\otimes\mu),
    \qquad \mu\in\mathcal C(\mu_X,\mu_Y).
\]
For a nonnegative Borel cost $c:X\times Y\to[0,\infty]$,
define its \emph{averaged cost} by
\[
    c_G(x,y):=\int_G
      c\bigl(\alpha_X(g,x),\alpha_Y(g,y)\bigr)\,\sigma_G(dg).
\]

\begin{lem}[Haar averaging]
\label{lemHaaraveragecouplings}
\label{lemHaarlinearaveraging}
For $\eta\in\mathcal P(X)$, the measure $\av^G(\eta)$ is $G$--invariant
and equals $\eta$ whenever $\eta$ is $G$--invariant. For every nonnegative
Borel function $f:X\to[0,\infty]$,
\begin{equation}\label{eq:Haar-linear-averaging}
    \int_X f(x)\,\av^G(\eta)(dx)
    =\int_G\int_X f\bigl(\alpha_X(g,x)\bigr)
      \,\eta(dx)\sigma_G(dg).
\end{equation}
On couplings, $\av^G$ fixes every $G$--coupling and satisfies
\[
    \av^G\bigl(\mathcal C(\mu_X,\mu_Y)\bigr)
    =\mathcal C^G(\mu_X,\mu_Y).
\]
Moreover, for every $\mu\in\mathcal C(\mu_X,\mu_Y)$,
\begin{equation}\label{eq:Haar-linear-cost}
    \int_{X\times Y}c\,d\av^G(\mu)
    =\int_{X\times Y}c_G\,d\mu,
\end{equation}
and hence
\begin{equation}\label{eq:Haar-linear-optimization}
    \inf_{\mu\in\mathcal C^G(\mu_X,\mu_Y)}\int_{X\times Y}c\,d\mu
    =\inf_{\mu\in\mathcal C(\mu_X,\mu_Y)}\int_{X\times Y}c_G\,d\mu.
\end{equation}
\end{lem}
\begin{proof}
The pushforward integration formula and Tonelli's theorem give
\eqref{eq:Haar-linear-averaging}. For every $g'\in G$ and bounded Borel
function $f:X\to\mathbb R$, left invariance of $\sigma_G$ gives
\begin{equation}\label{eq:Haar-average-invariance}
\begin{aligned}
    \int_X f\,d\bigl((\alpha_X(g',\cdot))_{\#}\av^G(\eta)\bigr)
    &=\int_G\int_X f\bigl(\alpha_X(g'g,x)\bigr)
      \,\eta(dx)\sigma_G(dg)\\
    &=\int_X f\,d\av^G(\eta).
\end{aligned}
\end{equation}
Thus $\av^G(\eta)$ is invariant.
If $\eta$ is already $G$--invariant, each
inner integral in \eqref{eq:Haar-linear-averaging} equals $\int_X f\,d\eta$,
so
\begin{equation}\label{eq:Haar-average-fixed}
    \av^G(\eta)=\eta.
\end{equation}

For $\mu\in\mathcal C(\mu_X,\mu_Y)$, the marginals of $\av^G(\mu)$ are
$\av^G(\mu_X)=\mu_X$ and $\av^G(\mu_Y)=\mu_Y$.
Equation~\eqref{eq:Haar-average-invariance}, applied to the diagonal
$G$--action on $X\times Y$, shows that
$\av^G(\mu)\in\mathcal C^G(\mu_X,\mu_Y)$.
Conversely, if $\mu\in\mathcal C^G(\mu_X,\mu_Y)$, then
\eqref{eq:Haar-average-fixed} gives $\av^G(\mu)=\mu$.
These two inclusions prove
$\av^G(\mathcal C(\mu_X,\mu_Y))=\mathcal C^G(\mu_X,\mu_Y)$.
Applying
\eqref{eq:Haar-linear-averaging} to the same action and to $c$ gives
\eqref{eq:Haar-linear-cost}. Taking infima and using the image identity
gives \eqref{eq:Haar-linear-optimization}.
\end{proof}
\endgroup

\endgroup
\begin{rem}[Consequences of Haar averaging]\label{remHaaraveragingconsequences}
For bounded continuous costs, the optimization identity
\eqref{eq:Haar-linear-optimization} follows from Zaev's invariant-transport
duality theorem~\cite[Theorem~5.6]{Zae14} and ordinary Kantorovich duality.
The direct proof given here also applies to nonnegative Borel costs. For $p<\infty$, apply the averaging identity to $c^p$ before taking
$p$--th roots. At $p=\infty$, apply the pushforward formula to superlevel
sets instead. The resulting cost is obtained by first taking the
essential supremum with respect to the Haar measure of
$c\bigl(\alpha_X(g,x),\alpha_Y(g,y)\bigr)$
over $g$, and then the essential supremum over $(x,y)$ with respect to
the coupling. For finite groups, the first operation is a maximum, as
used in the finite formulations in Section~4.

Let $G$ be compact and act continuously and isometrically on a Polish
metric space $(Z,d_Z)$ through $\alpha_Z$. Fix $p\in[1,\infty]$, and let
$\eta,\xi\in\mathcal P_p(Z)$ be $G$--invariant probability measures.
Haar averaging sends every coupling of $\eta,\xi$ to a $G$--invariant
coupling of the same measures. Moreover, since
$d_Z\bigl(\alpha_Z(g,z),\alpha_Z(g,z')\bigr)=d_Z(z,z')$,
averaging preserves the distribution of the distance cost, and hence its
$L^p$--norm, including the essential supremum when $p=\infty$.
Consequently,
\[
    d_{\mathrm W,p}^{Z,G}(\eta,\xi)
    =d_{\mathrm W,p}^{Z}(\eta,\xi),
    \qquad p\in[1,\infty].
\]
Without the isometric-action assumption, the invariant transport cost
can be strictly larger.
\end{rem}

Applying the same averaging identity separately to the two copies of
$X\times Y$,
integrating the two group variables independently with
respect to the Haar probability measure, gives
the following quadratic formula.
\par

\begin{cor}[Quadratic Haar averaging]\label{lemHaaraveragingcosts}
Let $C:(X\times Y)\times(X\times Y)\to[0,\infty]$ be a nonnegative Borel
cost, and define its \emph{averaged cost} by
\[
    C_{G\times G}\bigl((x,y),(x',y')\bigr)
    :=\int_{G\times G}
      C\Bigl(
        \bigl(\alpha_X(g,x),\alpha_Y(g,y)\bigr),
        \bigl(\alpha_X(g',x'),\alpha_Y(g',y')\bigr)
      \Bigr)\,\sigma_G(dg)\sigma_G(dg'),
\]
for $(x,y),(x',y')\in X\times Y$.
Then, for every $\mu\in\mathcal C(\mu_X,\mu_Y)$,
\[
    \int_{(X\times Y)^2}C\,d\bigl(\av^G(\mu)^{\otimes2}\bigr)
    =\int_{(X\times Y)^2}C_{G\times G}\,d\mu^{\otimes2},
\]
and consequently
\[
    \inf_{\mu\in\mathcal C^G(\mu_X,\mu_Y)}
      \int_{(X\times Y)^2}C\,d\mu^{\otimes2}
    =\inf_{\mu\in\mathcal C(\mu_X,\mu_Y)}
      \int_{(X\times Y)^2}C_{G\times G}\,d\mu^{\otimes2}.
\]
\end{cor}
\begin{proof}
Apply \eqref{eq:Haar-linear-averaging} in each of the two $X\times Y$
variables. Tonelli's theorem permits the two independent Haar integrals
to be interchanged with the integrals against $\mu^{\otimes2}$, giving
the first identity. The image identity in
Lemma~\ref{lemHaaraveragecouplings} then gives the equality of infima.
\end{proof}

In \S\ref{subsecGGWdistance} we apply
this identity to the distortion cost defining the $G$--equivariant
Gromov--Wasserstein distance.

\section{\texorpdfstring{$G$}{G}--Equivariant Gromov--Wasserstein distance}

In this section, we introduce a variant of the Gromov--Wasserstein distance
for mm-spaces with a continuous $G$--action of a fixed topological
group $G$ under which the measure is $G$--invariant, and develop its basic theory.

\subsection{Definition, metricity, and Haar averaging}
\label{subsecGGWdistance}
Using the invariant couplings from
Section~\ref{subsecequivariantOT}, we define the $G$--Equivariant
Gromov--Wasserstein distance between $G$--metric measure spaces
by restricting the optimization in~\eqref{eq:GW-distance} to $G$--couplings.

\begin{defn}[$G$--metric measure spaces]\label{defGmetricspaces}
    A \textit{$G$--metric measure space ($G$--mm-space)} is a pair
    $(\mathcal X,\alpha_X)$, where
    $\mathcal X=(X,d_X,\mu_X)\in\mathcal M_p$,
    $\alpha_X$ is a continuous $G$--action on $X$, and
    $\mu_X$ is $G$--invariant.
    The $G$--action is \textit{isometric} if $\alpha_X(g,\cdot)$ is an
    isometry for every $g\in G$.
    We denote the collection of all such spaces by
    $\mathcal{M}_p^G$, and its subcollection with isometric
    $G$--actions by $\mathcal{M}_{p,\mathrm{isom}}^G$.
\end{defn}

\begin{defn}[$G$--isomorphism]\label{defGisomorphism}
    Let $(\mathcal X,\alpha_X),(\mathcal Y,\alpha_Y)
    \in\mathcal{M}_p^G$. We say that these $G$--mm-spaces are
    \textit{$G$--isomorphic}, and write
    $(\mathcal X,\alpha_X)\cong^G(\mathcal Y,\alpha_Y)$, if there exists a $G$--equivariant
    measure-preserving isometry $\psi:X\to Y$: namely $\psi_{\#}\mu_X=\mu_Y$.
\end{defn}
If $(\mathcal X,\alpha_X)\cong^G(\mathcal Y,\alpha_Y)$, then $\alpha_X$ is
isometric if and only if $\alpha_Y$ is isometric. Hence
$\mathcal M_{p,\mathrm{isom}}^G$ is preserved under $G$--isomorphism.

\begin{defn}[{$G$--Equivariant Gromov--Wasserstein distance}]
\label{defGGWdistance}
    Let $(\mathcal X,\alpha_X)$ and $(\mathcal Y,\alpha_Y)$ be
    $G$--mm-spaces, where
    $\mathcal X=(X,d_X,\mu_X)$ and $\mathcal Y=(Y,d_Y,\mu_Y)$. Their
    \textit{$G$--Equivariant Gromov--Wasserstein
    ($G$--Equivariant GW) distance} is
    \[
        d_{\mathrm{GW},p}^{G}
        \bigl((\mathcal{X},\alpha_X),(\mathcal{Y},\alpha_Y)\bigr)
        :=\frac{1}{2}\inf_{\mu\in
        \mathcal{C}^G\bigl((\mu_X,\alpha_X),(\mu_Y,\alpha_Y)\bigr)}
        \operatorname{dis}_p(\mu).
    \]
\end{defn}
Since
\[
    \mathcal C^G\bigl((\mu_X,\alpha_X),(\mu_Y,\alpha_Y)\bigr)
    \subseteq\mathcal C(\mu_X,\mu_Y),
\]
the underlying mm-spaces satisfy
\[
    d_{\mathrm{GW},p}(\mathcal{X},\mathcal{Y})
    \leq d_{\mathrm{GW},p}^G
    \bigl((\mathcal{X},\alpha_X),(\mathcal{Y},\alpha_Y)\bigr).
\]
Note that for trivial $G$--actions the two coupling sets coincide, so equality
holds in that case.

\begin{thm}\label{thmattainmentGA-GW}
    For every $p\in[1,\infty]$ and every
    $(\mathcal X,\alpha_X),(\mathcal Y,\alpha_Y)
    \in\mathcal{M}_p^G$, there is a $G$--coupling attaining their
    $G$--Equivariant GW distance.
\end{thm}
\begin{proof}
    We adapt M\'emoli's attainment argument for compact mm-spaces
    \cite[proof of Corollary~10.1]{Mem11} to $G$--couplings.
    Proposition~\ref{propG-couplings} shows that
    $\mathcal C^G\bigl((\mu_X,\alpha_X),(\mu_Y,\alpha_Y)\bigr)$
    is nonempty and compact under the weak topology. For finite $p$,
    the Portmanteau theorem implies that the $p$--distortion is
    lower semicontinuous.
    For $p=\infty$, use
    \[
        \operatorname{dis}_\infty(\mu)
        =\sup_{\substack{q\in\mathbb N\\q\geq1}}
        \operatorname{dis}_q(\mu),
    \]
    so the same conclusion holds. Thus the $p$--distortion
    in~\eqref{eq:p-distortion} has a minimum on
    \[
        \mathcal C^G\bigl((\mu_X,\alpha_X),(\mu_Y,\alpha_Y)\bigr).
    \]
\end{proof}

\begin{example}[The same mm-space with different $G$--actions]
\label{exdifferentactions}
    The $G$--Equivariant GW distance can distinguish different $G$--actions on the same
    underlying mm-space: it may be positive even though the GW
    distance between the underlying mm-spaces is zero. To see this, consider the example where
    $G=C_2=\{e,a\}$ is the cyclic group of order $2$, where $e$ is the
    identity element and $a$ has order $2$.
    On $X=\{0,1\}$, consider the mm-space
    $\mathcal X=(X,d_X,\mu_X)$, where
    \[
        d_X(i,j)=|i-j|,\quad i,j\in X,
        \qquad
        \mu_X=\frac12(\delta_0+\delta_1).
    \]
    Equip $\mathcal X$ once with the trivial $G$--action
    $\alpha_{\mathrm{triv}}(a,i)=i$ and once with the $G$--action
    $\alpha_{\mathrm{flip}}(a,i)=1-i$, for $i\in X$.
    If $\mu$ is a $G$--coupling between
    $(\mu_X,\alpha_{\mathrm{triv}})$ and
    $(\mu_X,\alpha_{\mathrm{flip}})$, the invariance of $\mu$ under the
    diagonal $G$--action with $g=a$ gives
    \[
        \mu\bigl(\{(i,0)\}\bigr)=\mu\bigl(\{(i,1)\}\bigr),
        \qquad i\in X.
    \]
    For each $i\in X$, these two masses sum to $\mu_X(\{i\})=1/2$,
    so each is $1/4$. Hence the unique $G$--coupling is
    \[
        \mu=\mu_X\otimes\mu_X
        =\frac14\sum_{i,j\in X}\delta_{(i,j)}.
    \]
    Figure~\ref{fig:two-point-actions} shows the two $G$--mm-spaces.

    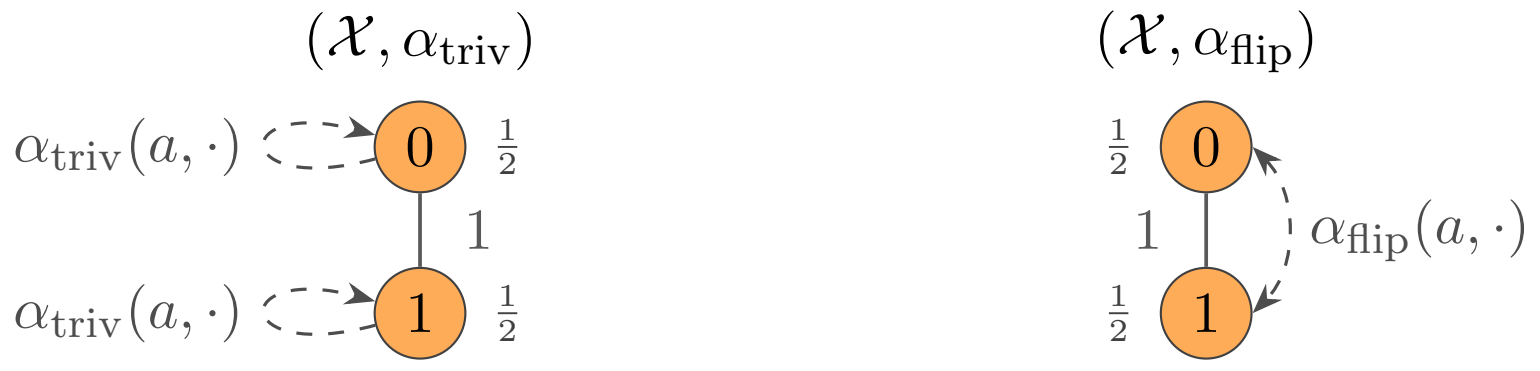
\begin{figure}[!ht]
        \centering
        \begingroup
        \newcommand{\twopointspacesonly}{}
        \newcommand{\twopointtrivactionlabel}{\alpha_{\mathrm{triv}}(a,\cdot)}
        \newcommand{\twopointflipactionlabel}{\alpha_{\mathrm{flip}}(a,\cdot)}
\providecommand{\twopointcouplinglabel}{Ordinary coupling}
\providecommand{\twopointtrivactionlabel}{a}
\providecommand{\twopointflipactionlabel}{a}
\begin{tikzpicture}[
    >=Stealth,
    font=\small,
    point/.style={circle,draw=black!75,fill=orange!65,
        minimum size=6mm,inner sep=0pt},
    matching/.style={line width=1.1pt},
    highlighted/.style={matching,blue!70!black},
    weight/.style={font=\small,fill=white,inner sep=1pt},
    mass/.style={font=\scriptsize,text=black!75,inner sep=.5pt},
    metric/.style={black!65,line width=.7pt},
    action/.style={->,dashed,black!70,semithick}
]
    \begin{scope}[xshift=3.55cm]
        \node at (0,2.05) {$({\mathcal X},\alpha_{\mathrm{triv}})$};
        \node[point] (t0) at (0,1.35) {$0$};
        \node[point] (t1) at (0,.25) {$1$};
        \node[mass,anchor=west] at ([xshift=4pt]t0.east) {$\tfrac12$};
        \node[mass,anchor=west] at ([xshift=4pt]t1.east) {$\tfrac12$};
        \draw[metric] (t0.south) -- node[right=4pt] {$1$} (t1.north);
        \draw[action] (t0) to[loop left,min distance=10mm,looseness=5]
            node[left] {$\twopointtrivactionlabel$} (t0);
        \draw[action] (t1) to[loop left,min distance=10mm,looseness=5]
            node[left] {$\twopointtrivactionlabel$} (t1);
    \end{scope}

    \begin{scope}[xshift=8.75cm]
        \node at (0,2.05) {$({\mathcal X},\alpha_{\mathrm{flip}})$};
        \node[point] (f0) at (0,1.35) {$0$};
        \node[point] (f1) at (0,.25) {$1$};
        \node[mass,anchor=east] at ([xshift=-4pt]f0.west) {$\tfrac12$};
        \node[mass,anchor=east] at ([xshift=-4pt]f1.west) {$\tfrac12$};
        \draw[metric] (f0.south) -- node[left=4pt] {$1$} (f1.north);
        \draw[action,<->] (f0.east) to[bend left=45]
            node[right] {$\twopointflipactionlabel$} (f1.east);
    \end{scope}

    \ifdefined\twopointspacesonly\else
    \draw[black!30] (1.25,-.35) -- (11.95,-.35);

    \begin{scope}[yshift=-2.65cm]
        \node at (1.05,1.65) {(a) \twopointcouplinglabel};
        \node[font=\scriptsize] at (0,1.13) {left copy};
        \node[font=\scriptsize] at (2.1,1.13) {right copy};
        \coordinate (a0) at (0,.65);
        \coordinate (a1) at (0,-.65);
        \coordinate (b0) at (2.1,.65);
        \coordinate (b1) at (2.1,-.65);
        \draw[metric] (a0) -- node[left=4pt] {$1$} (a1);
        \draw[metric] (b0) -- node[right=4pt] {$1$} (b1);
        \draw[highlighted] (a0) -- node[weight] {$\tfrac12$} (b0);
        \draw[matching,black!55] (a1) -- node[weight] {$\tfrac12$} (b1);
        \node[point] at (a0) {$0$};
        \node[point] at (a1) {$1$};
        \node[point] at (b0) {$0$};
        \node[point] at (b1) {$1$};
        \node at (1.05,-1.25) {zero distortion};
    \end{scope}

    \begin{scope}[xshift=5.1cm,yshift=-2.65cm]
        \node at (1.05,1.65) {(b) Image under $a$};
        \node[font=\scriptsize] at (0,1.13) {left copy};
        \node[font=\scriptsize] at (2.1,1.13) {right copy};
        \coordinate (a0) at (0,.65);
        \coordinate (a1) at (0,-.65);
        \coordinate (b0) at (2.1,.65);
        \coordinate (b1) at (2.1,-.65);
        \draw[metric] (a0) -- node[left=4pt] {$1$} (a1);
        \draw[metric] (b0) -- node[right=4pt] {$1$} (b1);
        \draw[highlighted] (a0) -- node[weight,pos=.3] {$\tfrac12$} (b1);
        \draw[matching,black!55] (a1) -- node[weight,pos=.3] {$\tfrac12$} (b0);
        \node[point] at (a0) {$0$};
        \node[point] at (a1) {$1$};
        \node[point] at (b0) {$0$};
        \node[point] at (b1) {$1$};
        \node at (1.05,-1.25) {zero distortion};
    \end{scope}

    \begin{scope}[xshift=10.2cm,yshift=-2.65cm]
        \node at (1.05,1.65) {(c) $G$--coupling};
        \node[font=\scriptsize] at (0,1.13) {left copy};
        \node[font=\scriptsize] at (2.1,1.13) {right copy};
        \coordinate (a0) at (0,.65);
        \coordinate (a1) at (0,-.65);
        \coordinate (b0) at (2.1,.65);
        \coordinate (b1) at (2.1,-.65);
        \draw[metric] (a0) -- node[left=4pt] {$1$} (a1);
        \draw[metric] (b0) -- node[right=4pt] {$1$} (b1);
        \draw[matching,black!45] (a1) -- node[weight,pos=.7] {$\tfrac14$} (b0);
        \draw[matching,black!45] (a1) -- node[weight] {$\tfrac14$} (b1);
        \draw[highlighted] (a0) -- node[weight] {$\tfrac14$} (b0);
        \draw[highlighted] (a0) -- node[weight,pos=.7] {$\tfrac14$} (b1);
        \node[point] at (a0) {$0$};
        \node[point] at (a1) {$1$};
        \node[point] at (b0) {$0$};
        \node[point] at (b1) {$1$};
        \node at (1.05,-1.25) {positive distortion};
    \end{scope}
    \fi
\end{tikzpicture}
\space
        \endgroup
        \caption{The two $G$--mm-spaces in
        Example~\ref{exdifferentactions}: the same mm-space on two
        points, with $d_X(0,1)=1$, equipped with the trivial and flip $G$--actions
        (dashed arrows); fractions beside the points are their masses.}
        \label{fig:two-point-actions}
    \end{figure}

    The set of $((i,j),(i',j'))\in(X\times X)\times(X\times X)$ for which
    $d_X(i,i')\neq d_X(j,j')$ has $(\mu\otimes\mu)$--measure $1/2$.
    Consequently,
    \[
        d_{\mathrm{GW},p}^G
        \bigl((\mathcal X,\alpha_{\mathrm{triv}}),
        (\mathcal X,\alpha_{\mathrm{flip}})\bigr)
        =2^{-1-1/p},
        \qquad p\in[1,\infty].
    \]
    Since the two copies have the same underlying mm-space,
    $d_{\mathrm{GW},p}(\mathcal X,\mathcal X)=0$. Thus the positive
    value of the $G$--Equivariant GW distance above detects the difference
    between their $G$--actions. Indeed,
    if $\psi$ were a $G$--equivariant map from the trivial $G$--action to the flip
    $G$--action, then, for every $i\in X$,
    \[
        \psi(i)
        =\psi\bigl(\alpha_{\mathrm{triv}}(a,i)\bigr)
        =\alpha_{\mathrm{flip}}\bigl(a,\psi(i)\bigr)
        =1-\psi(i).
    \]
    Hence $\psi(i)=1/2\notin\{0,1\}$, so no such map exists and the two
    $G$--mm-spaces are not $G$--isomorphic.
\end{example}

The following theorem characterizes when the $G$--Equivariant GW distance is zero.

\begin{thm}\label{thmmetricityGA-GW}
    For every $p\in[1,\infty]$, $d_{\mathrm{GW},p}^{G}$ is a finite
    pseudometric on $\mathcal{M}_p^G$.

    For every
    $(\mathcal X,\alpha_X),(\mathcal Y,\alpha_Y)
    \in\mathcal{M}_p^G$,
    \[
        d_{\mathrm{GW},p}^{G}
        \bigl((\mathcal{X},\alpha_X),(\mathcal{Y},\alpha_Y)\bigr)=0
        \quad\Longleftrightarrow\quad
        (\mathcal{X},\alpha_X)\cong^G(\mathcal{Y},\alpha_Y).
    \]
    Consequently, $d_{\mathrm{GW},p}^{G}$ induces metrics on
    \[
        \mathbb{M}_p^G
        :=\mathcal{M}_p^G/\!\cong^G
        \quad\text{and}\quad
        \mathbb{M}_{p,\mathrm{isom}}^G
        :=\mathcal{M}_{p,\mathrm{isom}}^G/\!\cong^G.
    \]
\end{thm}
The proof is given below, after
Lemma~\ref{lemgluing}.
To prove the triangle inequality, we use the following variant of the
standard gluing lemma \cite[Chapter~1, p.~11]{villani08}.
The mechanism is $G$--equivariant lifting
(Lemma~\ref{lemlifting}): lift the diagonal coupling of the shared marginal
along the two $G$--equivariant projections.
\begin{lem}[$G$--Invariant gluing lemma]\label{lemgluing}
    \leavevmode\par
    Let $(\mathcal X,\alpha_X)$, $(\mathcal Y,\alpha_Y)$, and
    $(\mathcal Z,\alpha_Z)$ belong to $\mathcal{M}_p^G$, where
    $\mathcal X=(X,d_X,\mu_X)$, $\mathcal Y=(Y,d_Y,\mu_Y)$, and
    $\mathcal Z=(Z,d_Z,\mu_Z)$. Let
    $\mu_{XY}\in
    \mathcal{C}^G\bigl((\mu_X,\alpha_X),(\mu_Y,\alpha_Y)\bigr)$
    and
    $\mu_{YZ}\in
    \mathcal{C}^G\bigl((\mu_Y,\alpha_Y),(\mu_Z,\alpha_Z)\bigr)$.
    Let $\pi_{XY}$, $\pi_{YZ}$, and $\pi_{XZ}$ denote the corresponding
    coordinate projections, and equip $X\times Y\times Z$ with the diagonal
    $G$--action.
    There exists
    $\mu_{XYZ}\in\mathcal{P}(X\times Y\times Z)$ such that
    \[
        \begin{gathered}
            (\pi_{XY})_{\#}\mu_{XYZ}=\mu_{XY},
            \qquad
            (\pi_{YZ})_{\#}\mu_{XYZ}=\mu_{YZ}, \\
            (\alpha_{X\times Y\times Z}(g,\cdot))_{\#}\mu_{XYZ}=\mu_{XYZ}
            \quad\text{for every }g\in G.
        \end{gathered}
    \]
    Consequently, $\mu_{XZ}:=(\pi_{XZ})_{\#}\mu_{XYZ}$ belongs to
    $\mathcal{C}^G\bigl((\mu_X,\alpha_X),(\mu_Z,\alpha_Z)\bigr)$.
\end{lem} The proof is given in Appendix~\ref{pflemgluing}.

\begin{proof}[Proof of Theorem~\ref{thmmetricityGA-GW}]
    Since $\mu_X\otimes\mu_Y$ is a $G$--coupling between
    $(\mu_X,\alpha_X)$ and $(\mu_Y,\alpha_Y)$ with finite distortion, the
    distance is finite; nonnegativity is immediate. The swapping map
    $X\times Y\to Y\times X$, $(x,y)\mapsto(y,x)$, sends every
    $G$--coupling between $(\mu_X,\alpha_X)$ and $(\mu_Y,\alpha_Y)$ to a
    $G$--coupling between $(\mu_Y,\alpha_Y)$ and $(\mu_X,\alpha_X)$ with the
    same distortion. Taking infima gives symmetry.

    For the triangle inequality, let
    $(\mathcal X,\alpha_X),(\mathcal Y,\alpha_Y),
    (\mathcal Z,\alpha_Z)\in\mathcal{M}_p^G$, and take arbitrary
    couplings
    \[
        \mu_{XY}\in
        \mathcal{C}^G\bigl((\mu_X,\alpha_X),(\mu_Y,\alpha_Y)\bigr),
        \qquad
        \mu_{YZ}\in
        \mathcal{C}^G\bigl((\mu_Y,\alpha_Y),(\mu_Z,\alpha_Z)\bigr).
    \]
    {\emergencystretch=2em
    Lemma~\ref{lemgluing} gives
    $\mu_{XYZ}\in\mathcal P(X\times Y\times Z)$ that is invariant under the
    diagonal $G$--action and whose $X\times Z$ marginal $\mu_{XZ}$ is a
    $G$--coupling of $(\mu_X,\alpha_X)$ and $(\mu_Z,\alpha_Z)$. Applying the
    Minkowski argument from M\'emoli's proof of the
    GW triangle inequality
    \cite[proof of Theorem~5.1(a), p.~475]{Mem11} to $\mu_{XYZ}$ gives the
    following estimate:\par}
    \[
        \operatorname{dis}_p(\mu_{XZ})
        \leq\operatorname{dis}_p(\mu_{XY})
        +\operatorname{dis}_p(\mu_{YZ}).
    \]
    Taking infima gives
    \[
        d_{\mathrm{GW},p}^{G}
        \bigl((\mathcal{X},\alpha_X),(\mathcal{Z},\alpha_Z)\bigr)
        \leq d_{\mathrm{GW},p}^{G}
        \bigl((\mathcal{X},\alpha_X),(\mathcal{Y},\alpha_Y)\bigr)
        +d_{\mathrm{GW},p}^{G}
        \bigl((\mathcal{Y},\alpha_Y),(\mathcal{Z},\alpha_Z)\bigr).
    \]

    It remains to prove that distance zero is equivalent to
    $G$--isomorphism. If
    $(\mathcal{X},\alpha_X)\cong^G(\mathcal{Y},\alpha_Y)$ through $\psi$,
    then the coupling $(\operatorname{id}_X,\psi)_{\#}\mu_X$ is
    invariant under the diagonal $G$--action and hence is a $G$--coupling by
    Definition~\ref{defGcouplings}; it has zero distortion.

    Conversely, suppose
    $d_{\mathrm{GW},p}^G
    \bigl((\mathcal{X},\alpha_X),(\mathcal{Y},\alpha_Y)\bigr)=0$, and let
    $\mu\in
    \mathcal C^G\bigl((\mu_X,\alpha_X),(\mu_Y,\alpha_Y)\bigr)$
    be an optimal coupling with zero distortion. M\'emoli gave the
    corresponding support argument for compact mm-spaces
    \cite[Lemma~10.4 and proof of Theorem~5.1(a), p.~474]{Mem11}. Sturm's
    extension to Polish mm-spaces with full support
    \cite[proof of Lemma~1.10]{Stu23} gives a
    measure-preserving isometry $\psi:X\to Y$ satisfying
    $\mu=(\operatorname{id}_X,\psi)_{\#}\mu_X$. Since $\mu_X$ has full
    support, $\operatorname{supp}(\mu)$ is the graph of $\psi$.
    For every $g\in G$, the map $\alpha_{X\times Y}(g,\cdot)$
    is a homeomorphism and $(\alpha_{X\times Y}(g,\cdot))_{\#}\mu=\mu$,
    so it preserves $\operatorname{graph}(\psi)$. Hence
    \[
        \psi\bigl(\alpha_X(g,x)\bigr)
        =
        \alpha_Y\bigl(g,\psi(x)\bigr)
    \]
    for every $g\in G$ and $x\in X$. Thus $\psi$ is $G$--equivariant, so
    $(\mathcal{X},\alpha_X)\cong^G(\mathcal{Y},\alpha_Y)$.
\end{proof}

\paragraph*{Removing the invariance constraint by Haar averaging.}
In Definition~\ref{defGGWdistance}, we minimize distortion over
$G$--invariant couplings to obtain the $G$--equivariant GW distance. When $G$
is compact, we can instead minimize over all couplings of the prescribed
marginals, provided we average the distortion cost over the group.

\begin{cor}\label{cor:compact-haar-ggw}
Let $G$ be compact, let $p\in[1,\infty]$, and let
$(\mathcal X,\alpha_X),(\mathcal Y,\alpha_Y)\in\mathcal M_p^G$.
The actions need not be isometric. Write $gx=\alpha_X(g,x)$ and
$gy=\alpha_Y(g,y)$. For $(x,y),(x',y')\in X\times Y$, set
\[
    \Delta_{\mathcal X,\mathcal Y,p}^G\bigl((x,y),(x',y')\bigr)
    :=\Bigl\lVert (g,g')\longmapsto d_X(gx,g'x')-d_Y(gy,g'y')
      \Bigr\rVert_{L^p(\sigma_G^{\otimes2})}.
\]
For every $\mu\in\mathcal C(\mu_X,\mu_Y)$,
\[
    \bigl\lVert\Delta_{\mathcal X,\mathcal Y,p}^G\bigr\rVert_{L^p(\mu^{\otimes2})}
    =\operatorname{dis}_p\bigl(\av^G(\mu)\bigr).
\]
Consequently,
\[
    d_{\mathrm{GW},p}^G\bigl((\mathcal X,\alpha_X),(\mathcal Y,\alpha_Y)\bigr)
    =\frac12\min_{\mu\in\mathcal C(\mu_X,\mu_Y)}
      \bigl\lVert\Delta_{\mathcal X,\mathcal Y,p}^G\bigr\rVert_{L^p(\mu^{\otimes2})}.
\]
If $\mu$ attains this minimum, then $\av^G(\mu)$ is an optimal $G$--coupling.
\end{cor}
\begin{proof}
For $p<\infty$, apply Corollary~\ref{lemHaaraveragingcosts} to the cost
$|d_X(x,x')-d_Y(y,y')|^p$ and take $p$--th roots. The same $g$ acts on
both coordinates of the matched pair $(x,y)$, and an independent $g'$ acts
on $(x',y')$. Although $\mu$ is unrestricted, the two pairs are still
sampled independently from the same coupling, according to $\mu^{\otimes2}$.

For $p=\infty$, apply Corollary~\ref{lemHaaraveragingcosts} to the
indicator of $|d_X(x,x')-d_Y(y,y')|>t$, for each $t\geq 0$.
For fixed $(x,y),(x',y')$, the group elements $(g,g')$ for which
$|d_X(gx,g'x')-d_Y(gy,g'y')|>t$ form an open set by continuity.
Since $\sigma_G^{\otimes2}$ has full support, this set has positive
measure exactly when it is nonempty. Thus the inner essential supremum
is the maximum over the compact space $G\times G$. The averaging identity
now says that the original superlevel set has positive
$\av^G(\mu)^{\otimes2}$--measure exactly when
$\{\Delta_{\mathcal X,\mathcal Y,\infty}^G>t\}$ has positive
$\mu^{\otimes2}$--measure. This gives the claimed equality with the
outer essential supremum taken over the two sampled pairs.

Finally, Haar averaging maps all couplings onto the $G$--couplings and
fixes each $G$--coupling (Lemma~\ref{lemHaaraveragecouplings}).
An optimal $G$--coupling exists by Theorem~\ref{thmattainmentGA-GW},
so the unrestricted minimum is attained. The identity for each $\mu$
then gives both the distance formula and the assertion about minimizers.
\end{proof}

\begin{rem}[$Z$--Gromov--Wasserstein interpretation]
\label{rem:zgw-interpretation}
Suppose $G$ is compact and metrizable, and fix $p\in[1,\infty]$.
Define the target space
\begin{equation}\label{eq:zgw-target}
    Z_{G,p}:=
    \begin{cases}
        L^p(G\times G,\sigma_G^{\otimes2};\mathbb{R}), & 1\le p<\infty,\\
        C(G\times G,\mathbb{R}), & p=\infty,
    \end{cases}
\end{equation}
with the $L^p$ norm in the first case and the supremum norm in the second.
Write $\mathcal N_p^{Z_{G,p}}$ for the collection of $Z_{G,p}$--valued
$p$--networks in the sense of~\cite{BaMeNeNi25,BaMeNeNi26}.
For a $G$--mm-space $(\mathcal X,\alpha_X)$ with
$\mathcal X=(X,d_X,\mu_X)$, define
\[
    \iota_G\colon\mathcal M_p^G\longrightarrow\mathcal N_p^{Z_{G,p}},
    \qquad (\mathcal X,\alpha_X)\longmapsto (X,\omega_X^G,\mu_X),
\]
where the kernel of this network is
\[
    \omega_X^G\colon X\times X\longrightarrow Z_{G,p},\qquad
    (x,x')\longmapsto
    \bigl[(g,g')\longmapsto d_X\bigl(\alpha_X(g,x),\alpha_X(g',x')\bigr)\bigr].
\]
Given a second $G$--mm-space $(\mathcal Y,\alpha_Y)$ with
$\mathcal Y=(Y,d_Y,\mu_Y)$, write
$\iota_G(\mathcal Y,\alpha_Y)=(Y,\omega_Y^G,\mu_Y)$.
The cost $\Delta_{\mathcal X,\mathcal Y,p}^G\bigl((x,y),(x',y')\bigr)$
in Corollary~\ref{cor:compact-haar-ggw} is the distance in $Z_{G,p}$
between $\omega_X^G(x,x')$ and $\omega_Y^G(y,y')$. Consequently,
\[
    d_{\mathrm{GW},p}^G\bigl((\mathcal X,\alpha_X),(\mathcal Y,\alpha_Y)\bigr)
    =\mathrm{GW}_p^{Z_{G,p}}\bigl(\iota_G(\mathcal X,\alpha_X),
                                   \iota_G(\mathcal Y,\alpha_Y)\bigr),
\]
where the right-hand side is the $Z_{G,p}$--Gromov--Wasserstein distance of
Bauer, M\'emoli, Needham and Nishino~\cite{BaMeNeNi25,BaMeNeNi26};
see Definitions~10--11 of the former.
Thus $\iota_G$ induces an isometric embedding of $\mathbb M_p^G$ into
the space of $Z_{G,p}$--valued $p$--networks modulo weak isomorphism.
\hypertarget{zgw-triangle-inequality}{}For compact metrizable $G$,
the triangle inequality for $d_{\mathrm{GW},p}^G$
therefore follows from the $Z_{G,p}$--GW triangle inequality
\cite[Theorem~29]{BaMeNeNi25}, whereas the gluing proof of
Theorem~\ref{thmmetricityGA-GW} applies to arbitrary topological groups.
\end{rem}

\subsection{Subgroups, quotient groups}
\label{subsecgroupsquotients}

Restricting both actions to a subgroup
$H\leq G$ imposes fewer conditions on a coupling, so the $H$--equivariant
distance cannot exceed the $G$--equivariant distance. Nevertheless, the full
distance is recovered by taking the supremum over all finitely generated
subgroups $H$ (Proposition~\ref{propfinitelygeneratedG-GW}). We also
distinguish two ways of taking quotients: dividing $G$ by the common kernel
of the actions leaves the distance unchanged, whereas passing to orbit spaces
leads to a comparison with the standard GW distance.

We first consider pullback along a continuous homomorphism; subgroup
restriction and passage to a quotient group will follow as special cases.
Let $G'$ be a topological group, not necessarily a subgroup of $G$, and let
$\phi:G'\to G$ be a continuous homomorphism. Give $\phi(G')$ the subspace
topology inherited from $G$. For
$(\mathcal X,\alpha_X)\in\mathcal M_p^G$, where
$\mathcal X=(X,d_X,\mu_X)$, define the pullback $G'$--action by
\[
    \alpha_X^\phi:G'\times X\longrightarrow X,
    \qquad
    \alpha_X^\phi(g',x):=\alpha_X\bigl(\phi(g'),x\bigr).
\]
Every subgroup $H\leq G$ is equipped with the subspace topology. If
$\iota_H^G:H\hookrightarrow G$ is the inclusion, write
\[
    \alpha_X|_H:=\alpha_X^{\iota_H^G},
    \qquad
    (\mathcal X,\alpha_X)|_H
    :=(\mathcal X,\alpha_X|_H).
\]

\begin{prop}\label{proppullbackG-GW}
    Let $G'$ be a topological group, let $\phi:G'\to G$ be a continuous
    homomorphism, and let
    $(\mathcal X,\alpha_X),(\mathcal Y,\alpha_Y)
    \in\mathcal{M}_p^G$. Then
    \[
        \mathcal C^{G'}
        \bigl((\mu_X,\alpha_X^\phi),(\mu_Y,\alpha_Y^\phi)\bigr)
        =
        \mathcal C^{\phi(G')}
        \bigl((\mu_X,\alpha_X|_{\phi(G')}),
        (\mu_Y,\alpha_Y|_{\phi(G')})\bigr)
    \]
    and
    \[
        d_{\mathrm{GW},p}^{G'}
        \bigl((\mathcal X,\alpha_X^\phi),
        (\mathcal Y,\alpha_Y^\phi)\bigr)
        =d_{\mathrm{GW},p}^{\phi(G')}
        \bigl((\mathcal X,\alpha_X)|_{\phi(G')},
        (\mathcal Y,\alpha_Y)|_{\phi(G')}\bigr)
        \leq d_{\mathrm{GW},p}^G
        \bigl((\mathcal X,\alpha_X),(\mathcal Y,\alpha_Y)\bigr).
    \]
    Equality with
    $d_{\mathrm{GW},p}^G
    \bigl((\mathcal X,\alpha_X),(\mathcal Y,\alpha_Y)\bigr)$ holds if
    $\phi$ is surjective.

    In particular, if $H\leq G$, then
    \begin{align*}
        d_{\mathrm{GW},p}(\mathcal{X},\mathcal{Y})
        &=d_{\mathrm{GW},p}^{\{e_G\}}
          \bigl((\mathcal X,\alpha_X)|_{\{e_G\}},
          (\mathcal Y,\alpha_Y)|_{\{e_G\}}\bigr)\\
        &\leq d_{\mathrm{GW},p}^H
          \bigl((\mathcal X,\alpha_X)|_H,
          (\mathcal Y,\alpha_Y)|_H\bigr)
        \leq d_{\mathrm{GW},p}^G
        \bigl((\mathcal X,\alpha_X),(\mathcal Y,\alpha_Y)\bigr).
    \end{align*}
    Hence the assignment
    $[(\mathcal X,\alpha_X)]\mapsto[(\mathcal X,\alpha_X)|_H]$
    defines a $1$--Lipschitz map from
    $\mathbb{M}_p^G$ to $\mathbb{M}_p^H$.
    The same assignment defines a $1$--Lipschitz map from
    $\mathbb{M}_{p,\mathrm{isom}}^G$ to
    $\mathbb{M}_{p,\mathrm{isom}}^H$.
\end{prop}
\begin{proof}
    Since $\phi$ and the original $G$--actions are continuous, the pullback
    $G'$--actions are continuous.
    For $\mu\in\mathcal C(\mu_X,\mu_Y)$, invariance under the diagonal
    pullback $G'$--action is equivalent to invariance under the diagonal
    $\phi(G')$--action. Thus the coupling sets, and hence the
    distances, are equal. Since $\phi(G')\leq G$, every $G$--coupling between
    $(\mu_X,\alpha_X)$ and $(\mu_Y,\alpha_Y)$ is a $\phi(G')$--coupling between
    $(\mu_X,\alpha_X|_{\phi(G')})$ and
    $(\mu_Y,\alpha_Y|_{\phi(G')})$, which gives the inequality. If $\phi$ is
    surjective, then $\phi(G')=G$, giving equality.

    The subgroup assertions follow by taking $G'=H$ and $\phi=\iota_H^G$.
    A $G$--isomorphism is also an $H$--isomorphism, so the restriction map is
    well defined on isomorphism classes; the distance inequality makes it
    $1$--Lipschitz.
\end{proof}

Thus reparametrizing both $G$--actions by a topological group automorphism of $G$ leaves the
distance unchanged.

For a $G$--action $\alpha_X$, define the \emph{kernel of the action} by
\[
    \ker(\alpha_X)
    :=\{g\in G:\alpha_X(g,x)=x\text{ for every }x\in X\}.
\]
This subgroup is normal, and it is closed because every orbit map
$g\mapsto\alpha_X(g,x)$ is continuous and $X$ is Hausdorff.

For a closed normal subgroup $N$ of $G$, the quotient group $G/N$ is equipped
with the quotient topology.

\begin{cor}\label{corcommonkernelG-GW}
    Let
    $(\mathcal X,\alpha_X)$ and $(\mathcal Y,\alpha_Y)$ belong to
    $\mathcal M_p^G$, where $\mathcal X=(X,d_X,\mu_X)$ and
    $\mathcal Y=(Y,d_Y,\mu_Y)$. Set
    $N:=\ker(\alpha_X)\cap\ker(\alpha_Y)$.
    Then $N$ is closed and normal in $G$, and the induced $G/N$--actions are
    \begin{align*}
        \overline\alpha_X:(G/N)\times X\longrightarrow X,
        &\qquad \overline\alpha_X(gN,x):=\alpha_X(g,x),\\
        \overline\alpha_Y:(G/N)\times Y\longrightarrow Y,
        &\qquad \overline\alpha_Y(gN,y):=\alpha_Y(g,y),
    \end{align*}
    for $g\in G$, $x\in X$, and $y\in Y$.
    With these descended $G/N$--actions,
    \[
        d_{\mathrm{GW},p}^{G/N}
        \bigl(
          (\mathcal X,\overline\alpha_X),
          (\mathcal Y,\overline\alpha_Y)
        \bigr)
        =d_{\mathrm{GW},p}^{G}
        \bigl((\mathcal X,\alpha_X),(\mathcal Y,\alpha_Y)\bigr).
    \]
\end{cor}
\begin{proof}
    The kernel of each $G$--action is closed and normal, so the same is true of $N$.
    If $gN=g'N$, then
    $g'=gn$ for some $n\in N$, and
    $\alpha_X(g',x)=\alpha_X\bigl(g,\alpha_X(n,x)\bigr)=\alpha_X(g,x)$
    for every $x\in X$, with the same argument for $Y$. Thus the formulas
    do not depend on the coset representative. The $G/N$--action identities follow
    from those of $\alpha_X$ and $\alpha_Y$.
    Define $q:G\to G/N$, $g\mapsto gN$.
    Since $q$ is continuous, surjective, and open, so are
    $q\times\operatorname{id}_X$ and $q\times\operatorname{id}_Y$.
    A subset of either target is therefore open if and only if its inverse
    image under the corresponding map is open. The factorizations
    $\alpha_X=\overline\alpha_X\circ(q\times\operatorname{id}_X)$ and
    $\alpha_Y=\overline\alpha_Y\circ(q\times\operatorname{id}_Y)$ therefore
    show that the induced $G/N$--actions are continuous. Pulling them back
    along $q$ recovers the original $G$--actions, so the equality follows from
    Proposition~\ref{proppullbackG-GW}.
\end{proof}

A group is \emph{finitely generated} if it is generated by a finite subset.

\begin{prop}\label{propfinitelygeneratedG-GW}
    Let $G$ be a topological group, let $p\in[1,\infty]$, and let
    $(\mathcal X,\alpha_X),(\mathcal Y,\alpha_Y)\in\mathcal M_p^G$, where
    $\mathcal X=(X,d_X,\mu_X)$ and $\mathcal Y=(Y,d_Y,\mu_Y)$.
    Then
    \[
        d_{\mathrm{GW},p}^G
        \bigl((\mathcal X,\alpha_X),(\mathcal Y,\alpha_Y)\bigr)
        =
        \sup_{\substack{H\leq G\\ H\ \mathrm{finitely\ generated}}}
        d_{\mathrm{GW},p}^H
        \bigl((\mathcal X,\alpha_X)|_H,
              (\mathcal Y,\alpha_Y)|_H\bigr).
    \]
    Consequently, if $H_1\leq H_2\leq\cdots$ and
    $\bigcup_n H_n=G$, then the sequence of restricted distances is
    nondecreasing and
    \[
        \lim_{n\to\infty}d_{\mathrm{GW},p}^{H_n}
        \bigl((\mathcal X,\alpha_X)|_{H_n},
              (\mathcal Y,\alpha_Y)|_{H_n}\bigr)
        =d_{\mathrm{GW},p}^G
        \bigl((\mathcal X,\alpha_X),(\mathcal Y,\alpha_Y)\bigr).
    \]
\end{prop}
\begin{proof}
    Proposition~\ref{proppullbackG-GW} shows that the supremum in the
    statement is at most
    \[
        d_{\mathrm{GW},p}^G
        \bigl((\mathcal X,\alpha_X),(\mathcal Y,\alpha_Y)\bigr).
    \]
    Conversely,
    \[
        \mathcal C^G
        \bigl((\mu_X,\alpha_X),(\mu_Y,\alpha_Y)\bigr)
        =
        \bigcap_{\substack{H\leq G\\H\ \mathrm{finitely\ generated}}}
        \mathcal C^H
        \bigl((\mu_X,\alpha_X|_H),(\mu_Y,\alpha_Y|_H)\bigr),
    \]
    because every element of $G$ belongs to a cyclic subgroup. For every
    finitely generated subgroup $H\leq G$, let $\mathcal A_H$ be the set of
    $H$--couplings $\mu$ between $(\mu_X,\alpha_X|_H)$ and
    $(\mu_Y,\alpha_Y|_H)$ for which
    $\frac12\operatorname{dis}_p(\mu)$ is at most the supremum in the
    statement.
    By Theorem~\ref{thmattainmentGA-GW} and lower semicontinuity of
    distortion, each $\mathcal A_H$ is nonempty and compact. Given finitely generated subgroups
    $H_1,\ldots,H_m$, let $H$ be the subgroup generated by
    $H_1\cup\cdots\cup H_m$. Then $H$ is finitely generated, and an
    optimal $H$--coupling between $(\mu_X,\alpha_X|_H)$ and
    $(\mu_Y,\alpha_Y|_H)$ belongs to
    $\mathcal A_{H_1}\cap\cdots\cap\mathcal A_{H_m}$. Thus these sets have
    the finite intersection property. Compactness of
    $\mathcal C(\mu_X,\mu_Y)$ shows that there exists a coupling
    \[
        \mu\in
        \bigcap_{\substack{H\leq G\\H\ \mathrm{finitely\ generated}}}
        \mathcal A_H.
    \]
    The preceding identity shows that $\mu$ is a $G$--coupling and that
    $\frac12\operatorname{dis}_p(\mu)$ is at most the supremum in the
    statement. This proves
    the reverse inequality and hence the supremum formula.

    If $\bigcup_n H_n=G$, every finitely generated subgroup of $G$ is
    contained in some $H_n$. The last assertion follows from the supremum
    formula and Proposition~\ref{proppullbackG-GW}.
\end{proof}

Suppose now that $G$ is compact and that
$(\mathcal X,\alpha_X)\in
\mathcal M_{p,\mathrm{isom}}^G$, where
$\mathcal X=(X,d_X,\mu_X)$.
Denote by $\pi_X^G:X\to X/G,\ x\mapsto[x]$ the orbit
projection map, and define the quotient distance and measure by
\[
    d_{X/G}([x],[x'])
    :=\min_{g\in G}d_X\bigl(x,\alpha_X(g,x')\bigr),
    \qquad x,x'\in X,
    \qquad
    \mu_{X/G}:=(\pi_X^G)_{\#}\mu_X.
\]
Since the $G$--action is isometric and its $G$--orbits are compact, $d_{X/G}$ is a
metric. The resulting quotient triple is denoted by
$(\mathcal X,\alpha_X)/G:=(X/G,d_{X/G},\mu_{X/G})$.

\begin{lem}[The quotient is an mm-space]\label{lemorbitquotientmmspace}
    Let $G$ be compact, let $p\in[1,\infty]$, and let
    $(\mathcal X,\alpha_X)\in\mathcal M_{p,\mathrm{isom}}^G$. Then
    $(X/G,d_{X/G})$ is Polish, $\mu_{X/G}$ has full support, and
    $\mu_{X/G}\in\mathcal P_p(X/G)$. Consequently,
    $(\mathcal X,\alpha_X)/G\in\mathcal M_p$.
\end{lem}
\begin{proof}
    The orbit projection is $1$--Lipschitz because
    $d_{X/G}([x],[x'])\leq d_X(x,x')$ for $x,x'\in X$.
    If $D\subseteq X$ is countable and dense, then $\pi_X^G(D)$ is therefore
    countable and dense in $X/G$, so $X/G$ is separable.

    To prove completeness, let $([x_n])_{n\in\mathbb N}$ be a Cauchy sequence
    in $X/G$. Choose a subsequence $([x_{n_k}])_{k\in\mathbb N}$ such that
    $d_{X/G}([x_{n_k}],[x_{n_{k+1}}])<2^{-k}$ for every $k$.
    We construct compatible representatives inductively. Choose
    $\tilde{x}_1\in[x_{n_1}]$. Once
    $\tilde{x}_k\in[x_{n_k}]$ is fixed, compactness of the
    orbit $[x_{n_{k+1}}]$ gives
    $\tilde{x}_{k+1}\in[x_{n_{k+1}}]$ such that
    \[
        d_X(\tilde{x}_k,\tilde{x}_{k+1})
        =d_{X/G}([x_{n_k}],[x_{n_{k+1}}])<2^{-k}.
    \]
    Hence $(\tilde{x}_k)$ is Cauchy in $X$ and converges to
    some $x_*\in X$. The $1$--Lipschitz estimate above gives
    $\lim_{k\to\infty}[x_{n_k}]
    =\lim_{k\to\infty}[\tilde{x}_k]=[x_*]$.
    Since $([x_n])_{n\in\mathbb N}$ is Cauchy,
    it also converges to
    $[x_*]$. Thus $X/G$ is complete and hence Polish.

    For $[x]\in X/G$ and $r>0$, the same estimate gives
    $(\pi_X^G)^{-1}\bigl(B_{X/G}([x],r)\bigr)\supseteq B_X(x,r)$.
    Since $\mu_X$ has full support,
    $\mu_{X/G}\bigl(B_{X/G}([x],r)\bigr)
    =\mu_X\!\left((\pi_X^G)^{-1}\bigl(B_{X/G}([x],r)\bigr)\right)>0$,
    so $\mu_{X/G}$ has full support.

    Finally, fix $x_0\in X$. If $p<\infty$, then
    \[
        \int_{X/G}d_{X/G}([x_0],\mathfrak{x})^p\,\mu_{X/G}(d\mathfrak{x})
        =\int_X d_{X/G}([x_0],[x])^p\,\mu_X(dx)
        \leq\int_X d_X(x_0,x)^p\,\mu_X(dx)<\infty.
    \]
    If $p=\infty$, the support of $\mu_X$ is bounded and its image under the
    $1$--Lipschitz map $\pi_X^G$ is bounded. Together with the full-support
    conclusion above, this shows that $\mu_{X/G}\in\mathcal P_p(X/G)$ in
    every case.
\end{proof}

Lim and M\'emoli prove the corresponding quotient comparison for the
$G$--Gromov--Hausdorff distance when $G$ is finite
\cite[Proposition~3.3]{LimMem26}. For the $G$--Equivariant GW distance, the
same inequality holds
with constant $1$ when $p=\infty$. For finite $p$, the estimate includes a
factor depending on the cardinality of the group.

\begin{prop}\label{proporbitquotientG-GW}
    Let $G$ be compact and let
    $(\mathcal X,\alpha_X),(\mathcal Y,\alpha_Y)\in
    \mathcal M_{\infty,\mathrm{isom}}^G$. Then
    \[
        d_{\mathrm{GW},\infty}
        \bigl((\mathcal X,\alpha_X)/G,(\mathcal Y,\alpha_Y)/G\bigr)
        \leq d_{\mathrm{GW},\infty}^G
        \bigl((\mathcal X,\alpha_X),(\mathcal Y,\alpha_Y)\bigr).
    \]
    If $G$ is finite, $p\in[1,\infty)$, and
    $(\mathcal X,\alpha_X),(\mathcal Y,\alpha_Y)\in
    \mathcal M_{p,\mathrm{isom}}^G$, then,
    with $N:=\ker(\alpha_X)\cap\ker(\alpha_Y)$,
    \begin{equation}\label{eq:finite-quotient-estimate}
        d_{\mathrm{GW},p}
        \bigl((\mathcal X,\alpha_X)/G,(\mathcal Y,\alpha_Y)/G\bigr)
        \leq |G/N|^{1/p}
        d_{\mathrm{GW},p}^G
        \bigl((\mathcal X,\alpha_X),(\mathcal Y,\alpha_Y)\bigr).
    \end{equation}
\end{prop}
\begin{proof}
    Let $\mu\in\mathcal C^G
    \bigl((\mu_X,\alpha_X),(\mu_Y,\alpha_Y)\bigr)$. Then
    \[
        (\pi_X^G\times\pi_Y^G)_{\#}\mu
        \in\mathcal C(\mu_{X/G},\mu_{Y/G}).
    \]
    For $x,x'\in X$ and $y,y'\in Y$,
    \[
        \left|d_{X/G}([x],[x'])-d_{Y/G}([y],[y'])\right|
        \leq \sup_{g\in G}\left|
          d_X\bigl(x,\alpha_X(g,x')\bigr)
          -d_Y\bigl(y,\alpha_Y(g,y')\bigr)\right|.
    \]
    For $p=\infty$, since $\mu$ is a $G$--coupling, its support is invariant
    under the diagonal $G$--action. Thus the right-hand side is at most
    $\operatorname{dis}_\infty(\mu)$ on
    $\operatorname{supp}(\mu)\times\operatorname{supp}(\mu)$, and hence
    \[
        \operatorname{dis}_\infty
        \bigl((\pi_X^G\times\pi_Y^G)_{\#}\mu\bigr)
        \leq\operatorname{dis}_\infty(\mu).
    \]

    For $1\leq p<\infty$, Corollary~\ref{corcommonkernelG-GW}
    allows us to replace $G$ by $G/N$: this leaves both the quotient mm-spaces and
    the $G$--Equivariant GW distance unchanged. We may therefore assume that $N$ is
    trivial. The pointwise inequality above gives
    \begin{align*}
        &\operatorname{dis}_p
        \bigl((\pi_X^G\times\pi_Y^G)_{\#}\mu\bigr)^p\\
        &\leq\sum_{g\in G}
        \int_{(X\times Y)\times(X\times Y)}
        \left|
          d_X\bigl(x,\alpha_X(g,x')\bigr)
          -d_Y\bigl(y,\alpha_Y(g,y')\bigr)
        \right|^p
        \,\mu(dx\times dy)\,\mu(dx'\times dy')\\
        &=|G|\operatorname{dis}_p(\mu)^p,
    \end{align*}
    where the equality follows from the invariance of $\mu$ under the
    diagonal $G$--action.
    Taking the infimum over $G$--couplings proves both assertions.
\end{proof}

The factor $|G/N|^{1/p}$ in \eqref{eq:finite-quotient-estimate} is optimal,
as the following example shows. The example also gives equality in the
$p=\infty$ estimate of Proposition~\ref{proporbitquotientG-GW}.

\begin{example}
\label{ex:sharp-quotient-estimate}
    Let $G$ be a finite group of order $m$, and set
    $X=Y:=\{0,1\}\times G$. Let $\mu_X=\mu_Y$ be the uniform
    probability measure on $\{0,1\}\times G$. Define $G$--actions on $X$ and $Y$ by
    \[
    \begin{aligned}
        \alpha_X:G\times X&\longrightarrow X,
        &\alpha_X(g',(i,g))&:=(i,g'g),\\
        \alpha_Y:G\times Y&\longrightarrow Y,
        &\alpha_Y(g',(i,g))&:=(i,g'g).
    \end{aligned}
    \]
    Define metrics $d_X:X\times X\to[0,\infty)$ and
    $d_Y:Y\times Y\to[0,\infty)$, for $i,j\in\{0,1\}$ and
    $g,g'\in G$, by
    \[
        d_X\bigl((i,g),(j,g')\bigr)
        :=\begin{cases}
            0,&(i,g)=(j,g'),\\
            1,&i\neq j\text{ and }g=g',\\
            2,&\text{otherwise},
        \end{cases}
        \qquad
        d_Y\bigl((i,g),(j,g')\bigr)
        :=2\mathbf 1_{\{(i,g)\neq(j,g')\}}.
    \]
    Set $\mathcal X:=(X,d_X,\mu_X)$ and
    $\mathcal Y:=(Y,d_Y,\mu_Y)$. Both $G$--actions are faithful and isometric;
    hence $\ker(\alpha_X)\cap\ker(\alpha_Y)=\{e_G\}$.

    For $p\in[1,\infty)$, we first claim that
    \[
        d_{\mathrm{GW},p}
        \bigl((\mathcal X,\alpha_X)/G,(\mathcal Y,\alpha_Y)/G\bigr)
        \geq 2^{-1-1/p},
        \qquad
        d_{\mathrm{GW},p}^G
        \bigl((\mathcal X,\alpha_X),(\mathcal Y,\alpha_Y)\bigr)
        \geq 2^{-1-1/p}m^{-1/p}.
    \]
    For the first inequality, let
    $\nu\in\mathcal C(\mu_{X/G},\mu_{Y/G})$ be arbitrary. Since
    $d_{Y/G}$ takes values in $\{0,2\}$,
    \[
        |d_{X/G}-d_{Y/G}|
        \geq\mathbf 1_{\{d_{X/G}=1\}}.
    \]
    Using the $X/G$--marginal of $\nu$ gives
    \[
        \operatorname{dis}_p(\nu)
        \geq
        \norm{\mathbf 1_{\{d_{X/G}=1\}}}_{L^p(\nu\otimes\nu)}
        =2^{-1/p}.
    \]
    For the second inequality, let
    $\mu\in\mathcal C^G((\mu_X,\alpha_X),(\mu_Y,\alpha_Y))$ be arbitrary.
    Since $d_Y$ takes values in $\{0,2\}$,
    \[
        |d_X-d_Y|\geq\mathbf 1_{\{d_X=1\}}.
    \]
    Every point of $X$ has exactly one point at $d_X$--distance $1$, so
    \[
        \operatorname{dis}_p(\mu)
        \geq
        \norm{\mathbf 1_{\{d_X=1\}}}_{L^p(\mu\otimes\mu)}
        =(2m)^{-1/p}.
    \]
    Taking infima proves the two claimed inequalities.
    For any set $Z$, define its \textit{diagonal map} by
    \begin{equation}\label{eq:diagonal-map}
        \operatorname{diag}_Z:Z\longrightarrow Z\times Z,
        \qquad z\longmapsto(z,z).
    \end{equation}
    For matching upper bounds, consider the couplings
    \[
        \begin{aligned}
            \nu_0&:=(\pi_X^G,\pi_Y^G)_{\#}\mu_X
            \in\mathcal C(\mu_{X/G},\mu_{Y/G}),\\
            \mu_0&:=(\operatorname{diag}_X)_{\#}\mu_X
            \in\mathcal C^G((\mu_X,\alpha_X),(\mu_Y,\alpha_Y))
        \end{aligned}
    \]
    They have respective $p$--distortions $2^{-1/p}$ and $(2m)^{-1/p}$,
    and therefore attain the two lower bounds. Consequently,
    \[
        d_{\mathrm{GW},p}
        \bigl((\mathcal X,\alpha_X)/G,(\mathcal Y,\alpha_Y)/G\bigr)
        =2^{-1-1/p},
        \qquad
        d_{\mathrm{GW},p}^G
        \bigl((\mathcal X,\alpha_X),(\mathcal Y,\alpha_Y)\bigr)
        =2^{-1-1/p}m^{-1/p}.
    \]
    For $p=\infty$, the same $L^\infty$ estimates give distortion at least
    $1$, while the two displayed couplings have $\infty$--distortion $1$.
    Thus both distances equal $1/2$, and the example attains both bounds
    in Proposition~\ref{proporbitquotientG-GW}.
\end{example}

\subsection[\texorpdfstring{Geometry and topology of the $G$--Equivariant
Gromov--Wasserstein space}{Geometry and topology of the G-Equivariant Gromov-Wasserstein space}]{Geometry and topology of the $G$--Equivariant\\
Gromov--Wasserstein space}

Sturm developed the geometry of the standard Gromov--Wasserstein space and
established geodesicity for Polish metric measure spaces
\cite[Theorem~3.1(i)]{Stu23}. We now investigate the corresponding geometry
and topology of $\mathbb{M}_p^G$ and its subspace
$\mathbb{M}_{p,\mathrm{isom}}^G$ consisting of spaces with isometric $G$--actions.

\subsubsection{Rescaling, contractibility, and geodesicity}

Following M\'emoli \cite[Definition~5.2]{Mem11}, define the $p$--diameter of
the underlying mm-space by
\[
    \operatorname{diam}_p(\mathcal{X})
    :=\norm{d_X}_{L^p(\mu_X\otimes\mu_X)}
\]
for $(\mathcal{X},\alpha_X)\in\mathcal{M}_p^G$, where
$\mathcal{X}=(X,d_X,\mu_X)$. For $p=\infty$,
$\operatorname{diam}_\infty(\mathcal{X})=\operatorname{diam}(X)$.
For $r>0$, set
\[
    r\mathcal{X}:=(X,r d_X,\mu_X),
    \qquad
    r(\mathcal{X},\alpha_X):=(r\mathcal{X},\alpha_X).
\]
Let $(\boldsymbol\ast,\alpha_\ast)$ be the one-point $G$--mm-space, where
$\boldsymbol\ast=(\{\ast\},0,\delta_\ast)$. For $r=0$, set
$0(\mathcal{X},\alpha_X):=(\boldsymbol\ast,\alpha_\ast)$.

\begin{lem}[Rescaling]\label{lem:G-rescaling}
    For every $(\mathcal{X},\alpha_X),(\mathcal{Y},\alpha_Y)
    \in\mathcal{M}_p^G$ and every $r,s\geq0$,
    \[
        d_{\mathrm{GW},p}^G
        \bigl(r(\mathcal{X},\alpha_X),r(\mathcal{Y},\alpha_Y)\bigr)
        =r\,d_{\mathrm{GW},p}^G
        \bigl((\mathcal X,\alpha_X),(\mathcal Y,\alpha_Y)\bigr),
    \]
    and
    \[
        d_{\mathrm{GW},p}^G
        \bigl(r(\mathcal{X},\alpha_X),s(\mathcal{X},\alpha_X)\bigr)
        =\frac{|r-s|}{2}\operatorname{diam}_p(\mathcal{X}).
    \]
    In particular,
    \[
        d_{\mathrm{GW},p}^G
        \bigl((\mathcal{X},\alpha_X),(\boldsymbol\ast,\alpha_\ast)\bigr)
        =\frac12\operatorname{diam}_p(\mathcal{X}).
    \]
\end{lem}

This is the GW rescaling argument: rescaling by nonzero factors does not
change the set of $G$--couplings. For $r,s>0$, the second identity follows
by using the diagonal map
defined in \eqref{eq:diagonal-map} to form the $G$--coupling
$(\operatorname{diag}_X)_{\#}\mu_X$ of $(\mu_X,\alpha_X)$ with itself and applying
M\'emoli's $p$--diameter estimate \cite[Theorem~5.1(f)]{Mem11}.
The cases with a zero factor follow from the unique coupling with the
one-point space. We omit the details.

\begin{cor}[Contractibility]\label{thm:G-contractible}
    For every $p\in[1,\infty]$, the spaces
    $\mathbb{M}_p^G$ and
    $\mathbb{M}_{p,\mathrm{isom}}^G$ are contractible.
\end{cor}

The map
\[
    H:\mathbb{M}_p^G\times[0,1]\longrightarrow\mathbb{M}_p^G,
    \qquad
    H([(\mathcal X,\alpha_X)],t):=[(1-t)(\mathcal X,\alpha_X)],
\]
is a continuous homotopy by Lemma~\ref{lem:G-rescaling}. It preserves the
subspace consisting of isometric $G$--actions, so its restriction to
$\mathbb{M}_{p,\mathrm{isom}}^G\times[0,1]$ is also a homotopy. Both
homotopies contract their respective spaces to the one-point class.

A metric space $(Z,d_Z)$ is \emph{geodesic} \cite{BBI01} if, for every $z_0,z_1\in Z$,
there exists a map $\gamma:[0,1]\to Z$ such that $\gamma(0)=z_0$,
$\gamma(1)=z_1$, and
$d_Z\bigl(\gamma(s),\gamma(t)\bigr)=|s-t|d_Z(z_0,z_1)$ for all
$s,t\in[0,1]$.

\begin{thm}\label{thm:G-geodesic}
For every $p\in[1,\infty]$, the metric spaces
$\bigl(\mathbb{M}_p^G,d_{\mathrm{GW},p}^G\bigr)$ and
$\bigl(\mathbb{M}_{p,\mathrm{isom}}^G,
d_{\mathrm{GW},p}^G\bigr)$ are geodesic.
\end{thm}

\begin{proof}
We use Sturm's interpolation \cite[Theorem~3.1(i)]{Stu23}.
Let $(\mathcal X_i,\alpha_i)\in\mathcal M_p^G$,
with $\mathcal X_i=(X_i,d_i,\mu_i)$, for $i=0,1$.
Choose an optimal $G$--coupling $\mu$ between
$(\mu_0,\alpha_0)$ and $(\mu_1,\alpha_1)$, and set
$S:=\operatorname{supp}\mu$. For $0<t<1$, put
\[
    d_t:=(1-t)d_0+t d_1,\qquad \mathcal X_t:=(S,d_t,\mu),
\]
with $\alpha_t(g,(x_0,x_1))
:=(\alpha_0(g,x_0),\alpha_1(g,x_1))$.
The set $S$ is closed and $G$--invariant. For $0<t<1$, $d_t$ is
bi-Lipschitz equivalent to the sum metric on $S$ and $\mu$ has finite $p$--th moment with respect to $d_t$
for $p<\infty$ and bounded support for $p=\infty$. The measure $\mu$ has full support and is
invariant under the continuous coordinatewise $G$--action, so
$(\mathcal X_t,\alpha_t)$ is a $G$--mm-space.

On $S$, set $F_0:=\pi_{X_0}$, $F_1:=\pi_{X_1}$, and
$F_t:=\operatorname{id}_S$ for $0<t<1$.
The maps are equivariant, so $(F_s,F_t)_{\#}\mu$ is a $G$--coupling,
giving, for $s,t\in[0,1]$,
\[
    d_{\mathrm{GW},p}^G
    \bigl((\mathcal X_s,\alpha_s),(\mathcal X_t,\alpha_t)\bigr)
    \leq\frac12|s-t|\operatorname{dis}_p(\mu).
\]
Optimality of $\mu$ and the triangle inequality force equality.
If the endpoint $G$--actions are isometric, so are the interpolated $G$--actions.
\end{proof}

For compact metrizable $G$,
let $Z_{G,p}$ be the target in~\eqref{eq:zgw-target}.
The embedding $\iota_G$ of Remark~\ref{rem:zgw-interpretation} sends the geodesic constructed in
Theorem~\ref{thm:G-geodesic} to the straight-line $Z_{G,p}$--GW interpolation
along the same optimal $G$--coupling~\cite[proof of Theorem~45]{BaMeNeNi25}.
Thus any two points in the image of $\iota_G$ can be joined by an ambient
geodesic lying in the image. Other ambient geodesics between the same
endpoints need not stay in the image.

\begin{example}[An ambient geodesic that leaves the image]
\label{ex:ambient-midpoint-outside}
Fix $p\in[1,\infty]$. As in Example~\ref{exdifferentactions}, equip the
uniform two-point space $\{0,1\}$, with $d(i,j)=|i-j|$, first with the
trivial $C_2$--action and then with the flip $ai=1-i$. The product
coupling is the unique $C_2$--invariant coupling, so every coupling has
the same Haar average. By Corollary~\ref{cor:compact-haar-ggw}, every
coupling is therefore optimal for the ambient network problem. In
particular, the identity matching $i\leftrightarrow i$ gives an ambient
geodesic by straight-line interpolation of the two kernels.

Let $\omega_{1/2}$ be its midpoint kernel. At the group coordinates
$(e,e)$ and $(e,a)$, respectively, we have
\[
    \omega_{1/2}(i,j)(e,e)=d(i,j),\qquad
    \omega_{1/2}(i,j)(e,a)=\tfrac12\bigl[d(i,j)+d(i,1-j)\bigr]=\tfrac12.
\]
For independent uniform $i,j$, the first coordinate takes the values $0$
and $1$ with equal probability; the second is constant. In contrast, for
any $C_2$--mm-space and independent samples $x,x'$ from $\mu_X$, the
distances $d_X(x,x')$ and $d_X(x,ax')$ have the same law, since $a$
preserves $\mu_X$. Weak network isomorphism preserves these coordinate
laws. Hence the midpoint is not in the image of $\iota_{C_2}$, although
both endpoints are.
\end{example}

\subsubsection{Completeness}

In this section, we study the completeness of $\mathbb{M}_p^G$ and
$\mathbb{M}_{p,\mathrm{isom}}^G$.

\begin{prop}\label{prop:finite-p-incomplete}
    Let $1\leq p<\infty$. Then
    neither $\bigl(\mathbb{M}_p^G,d_{\mathrm{GW},p}^G\bigr)$ nor
    $\bigl(\mathbb{M}_{p,\mathrm{isom}}^G,
    d_{\mathrm{GW},p}^G\bigr)$ is complete.
\end{prop}
For $1\leq p<\infty$, M\'emoli's simplices $\Delta_n$, equipped with the
uniform probability measure and distance $1$ between distinct points, form a
Cauchy sequence for $d_{\mathrm{GW},p}$
\cite[Claim~5.1]{Mem11}; see also the incompleteness conclusion in
\cite[Remark~5.18]{Mem11}. Sturm showed that the corresponding sequence with
$2^n$ points has no limit in $\mathcal M_p$
\cite[Example~2.2, Lemma~5.17, and Corollary~5.18]{Stu23}. Give every space
in this sequence the trivial $G$--action. Then
$d_{\mathrm{GW},p}^G=d_{\mathrm{GW},p}$ along the sequence, whereas any
limit with respect to the $G$--Equivariant GW distance would be a GW limit
because
$d_{\mathrm{GW},p}\leq d_{\mathrm{GW},p}^G$.

At $p=\infty$, the space
$\bigl(\mathbb{M}_\infty^G,d_{\mathrm{GW},\infty}^G\bigr)$ need not be
complete when the $G$--actions are not required to be isometric.

\begin{prop}[Incompleteness at $p=\infty$ without isometric $C_2$--actions]
\label{prop:infty-homeo-incomplete}
Let $C_2=\{e,a\}$, where $e$ is the identity element and $a$ has order $2$.
The space
$\bigl(\mathbb{M}_\infty^{C_2},
d_{\mathrm{GW},\infty}^{C_2}\bigr)$ is not complete. More precisely, for each
$n\in\mathbb N$, let $X_n:=\{0,1\}\times\{0,1\}$, let $\mu_{X_n}$ be the uniform
probability measure, define the metric $d_{X_n}$ by
\[
    d_{X_n}\bigl((i,j),(i',j')\bigr)
    :=|i-i'|+\frac1n|j-j'|,
\]
set $\mathcal X_n:=(X_n,d_{X_n},\mu_{X_n})$, and let $\alpha_{X_n}$ be the
$C_2$--action determined by
$\alpha_{X_n}(a,(i,j)):=(j,i)$. Then
$\bigl((\mathcal X_n,\alpha_{X_n})\bigr)_{n\in\mathbb N}$ is a Cauchy sequence with
respect to $d_{\mathrm{GW},\infty}^{C_2}$ but has no limit with respect to this
distance.
\end{prop}

See Appendix~\ref{pfcompletenessinfty} for the proof. However, completeness
is guaranteed after restricting to the space of isometric $G$--actions.

\begin{thm}[Completeness at $p=\infty$]
\label{thm:infty-complete}
    The space $\bigl(\mathbb{M}_{\infty,\mathrm{isom}}^G,
    d_{\mathrm{GW},\infty}^G\bigr)$ is complete.
\end{thm}

The proof of Theorem~\ref{thm:infty-complete} is also given in
Appendix~\ref{pfcompletenessinfty}. It adapts Sturm's projective limit
construction \cite[proof of Theorem~5.8]{Stu23} to $G$--invariant couplings.

\subsubsection{Separability}

For $1\leq p<\infty$, the classical Gromov--Wasserstein space is
separable; see Sturm \cite[Remark~1.13]{Stu23}.
Bauer, M\'emoli, Needham, and Nishino extend this conclusion to
$Z$--Gromov--Wasserstein spaces for complete separable metric targets $Z$
and finite $p$ \cite[Proposition~36]{BaMeNeNi25}; roughly the $Z$--Gromov--Wasserstein distance provide mechanisms for comparing kernels of the form $\omega:X \times X \to Z$, where $X$ is some space endowed with a probability measure; when $Z=\mathbb{R}$, this recovers the usual GW setup.
The endpoint $p=\infty$ requires separate treatment: as explained in
\cite[Remark~2.15]{BaMeNeNi26}, the nonlinear $L^\infty$-space of
$Z$--valued maps need not be separable, even when $Z$ has finitely many points.

\begin{prop}[Nonseparability at $p=\infty$]\label{prop:infty-nonseparable}
    The spaces $\mathbb{M}_\infty^G$ and
    $\mathbb{M}_{\infty,\mathrm{isom}}^G$ are nonseparable.
\end{prop}
For $t\in(0,1/2)$, equip
$(\{0,1\},|\cdot|,t\delta_0+(1-t)\delta_1)$ with the trivial $G$--action.
The distance $d_{\mathrm{GW},\infty}^G$ between classes corresponding to
distinct parameters is $1/2$. Hence each space contains an uncountable set
whose distinct elements are pairwise at distance $1/2$, so both spaces are
nonseparable.

We now turn to $1\leq p<\infty$.

\begin{thm}[Separability for compact groups at $1\leq p<\infty$]
\label{thm:compact-G-separable}
    Let $G$ be a compact metrizable group and let
    $1\leq p<\infty$. The subspace of $\mathbb{M}_p^G$ consisting of classes
    $[(\mathcal X,\alpha_X)]$, where $\mathcal X=(X,d_X,\mu_X)$ and there
    exist $n\in\mathbb N$ and
    $x_1,\ldots,x_n\in X$ satisfying
    \[
        X=\bigcup_{i=1}^n\{\alpha_X(g,x_i):g\in G\}
    \]
    is separable and dense with respect to $d_{\mathrm{GW},p}^G$.
    The same assertion holds with $\mathbb{M}_p^G$ replaced by
    $\mathbb{M}_{p,\mathrm{isom}}^G$.
    Consequently, $\mathbb{M}_p^G$ and
    $\mathbb{M}_{p,\mathrm{isom}}^G$ are separable.
\end{thm}

The detailed proof is given in Appendix~\ref{pfcompactGseparable}.

\noindent\textit{Proof sketch.}
We first show that the subspace of compact $G$--mm-spaces is dense in
$\mathbb M_p^G$. We then approximate each compact $G$--mm-space by one
built from finitely many whole $G$--orbits. Finally, we show that the
subspace of $G$--mm-spaces supported on finitely many $G$--orbits is
separable. Since this subspace is dense in $\mathbb M_p^G$,
$\mathbb M_p^G$ is separable. The same argument applies to
$\mathbb M_{p,\mathrm{isom}}^G$.
\par

For finite $G$, every finite union of $G$--orbits is finite, so
Theorem~\ref{thm:compact-G-separable} gives the following.
\begin{cor}[Density of finite $G$--mm-spaces]\label{cor:finite-G-dense}
    Let $G$ be finite and let $1\leq p<\infty$. Finite $G$--mm-spaces are
    dense in $\mathbb{M}_p^G$, and finite $G$--mm-spaces with isometric
    $G$--actions are dense in $\mathbb{M}_{p,\mathrm{isom}}^G$. In particular,
    both spaces are separable.
\end{cor}
The compactness assumption on $G$ in
Theorem~\ref{thm:compact-G-separable} cannot be dropped, as illustrated
by the following proposition.

\begin{prop}[Nonseparability for a noncompact group]
\label{prop:noncompact-G-nonseparable}
    Let $G:=\bigoplus_{n\in\mathbb N}C_2$ with the discrete topology,
    where $C_2$ is the cyclic group of order $2$. Then
    $\mathbb{M}_{p,\mathrm{isom}}^G$, and hence
    $\mathbb{M}_p^G$, is nonseparable for every
    $1\leq p<\infty$.
\end{prop}

\begin{proof}
Notice that the group $\operatorname{Hom}(G,C_2)$ of homomorphisms
from $G$ to $C_2$ is uncountable.
Let $X:=C_2$ be the underlying set of the group $C_2$, equipped with
the discrete metric $d_X$ and the uniform probability measure
$\mu_X$. Set $\mathcal X:=(X,d_X,\mu_X)$.
For every nontrivial $\chi\in\operatorname{Hom}(G,C_2)$, define
$\alpha_X^\chi:G\times X\to X$ by
$\alpha_X^\chi(g,x):=\chi(g)x$, $g\in G$, $x\in X$.
Then $(\mathcal X,\alpha_X^\chi)$ is an isometric $G$--mm-space.

Let $\chi,\chi'\in\operatorname{Hom}(G,C_2)$ be distinct and nontrivial.
The homomorphism $(\chi,\chi'):G\to C_2\times C_2$,
$g\mapsto(\chi(g),\chi'(g))$, is surjective.
Indeed, its image is a subgroup of $C_2\times C_2$, whose proper
subgroups are $\{(e,e)\}$, $C_2\times\{e\}$, $\{e\}\times C_2$,
and $\{(u,u):u\in C_2\}$, where $e$ is the identity of $C_2$.
The equalities $\chi(G)=\chi'(G)=C_2$ rule out the first three;
the diagonal subgroup would imply $\chi=\chi'$.
Hence its image is $C_2\times C_2$.
For any $(x,y),(x',y')\in X\times X$, the surjectivity of
$(\chi,\chi')$ ensures the existence of $g\in G$ such that
$(\chi(g),\chi'(g))=(x'x^{-1},y'y^{-1})$.
Thus the diagonal $G$--action of $\alpha_X^\chi$ and $\alpha_X^{\chi'}$
sends $(x,y)$ to $(x',y')$:
$(\alpha_X^\chi(g,x),\alpha_X^{\chi'}(g,y))=(x',y')$.
Every $G$--coupling is invariant under this diagonal $G$--action, so it
assigns equal mass to all four points of $X\times X$, hence mass
$1/4$ to each (compare Example~\ref{exdifferentactions}).
Therefore the only
$G$--coupling between $(\mu_X,\alpha_X^\chi)$ and
$(\mu_X,\alpha_X^{\chi'})$ is $\mu_X\otimes\mu_X$. Hence
\[
    \operatorname{dis}_p(\mu_X\otimes\mu_X)^p
    =\frac1{16}\sum_{x,x',y,y'\in X}
      \bigl|d_X(x,x')-d_X(y,y')\bigr|^p
    =\frac12,
\]
and
\[
    d_{\mathrm{GW},p}^G
    \bigl((\mathcal X,\alpha_X^\chi),(\mathcal X,\alpha_X^{\chi'})\bigr)
    =2^{-1-1/p}.
\]
Thus the isometric $G$--mm-spaces $(\mathcal X,\alpha_X^\chi)$ indexed by the
nontrivial elements of $\operatorname{Hom}(G,C_2)$ form an uncountable
uniformly separated family in $\mathbb M_{p,\mathrm{isom}}^G$.
\end{proof}

\subsection{Lower bounds for the $G$--Equivariant
Gromov--Wasserstein distance}
\label{subsecGlowerbounds}
\label{subsubsecGWGlowerbounds}
In this section, we introduce lower bounds for the $G$--Equivariant GW
distance that are sensitive to $G$--actions.
We use the Wasserstein notation introduced in
Section~\ref{subsecequivariantOT}, equation~\eqref{eq:Wasserstein-distance}.

We use the trivial-target-action special case of
Lemma~\ref{lemlifting} from Section~\ref{subsecequivariantOT}.
Taking all source and target actions to be trivial
recovers the standard lifting lemma of couplings. For real-valued maps, this lemma
is stated by Chowdhury and M\'emoli
\cite[Lemma~3.2]{ChoMem19}, who credit
Schmitzer and Schn\"orr \cite[Proposition~4.5]{SchSchn13} for the discrete
case. For Borel maps into a common Polish space, see
\cite[Lemma~51]{BaMeNeNi25}.
The proof of Lemma~\ref{lemlifting} is given in
Appendix~\ref{pflemgluing}.

We first recall the lower bounds for the standard GW distance based on
distance distributions~\cite{Mem07,Mem11}.
Let $\mathcal X=(X,d_X,\mu_X)$ and
$\mathcal Y=(Y,d_Y,\mu_Y)$ be mm-spaces. For $x\in X$, the local distance
distribution and $p$--eccentricity of $\mathcal X$ are
\[
    dh_X(x):=(d_X(x,\cdot))_{\#}\mu_X,
    \qquad
    s_{X,p}(x):=\norm{d_X(x,\cdot)}_{L^p(\mu_X)}.
\]
Define $dh_Y$ and $s_{Y,p}$ analogously.
M\'emoli introduced the \emph{first lower bound} (FLB),
\emph{second lower bound} (SLB), and \emph{third lower bound} (TLB) in
\cite[Sections~6.1--6.3]{Mem07}; see also
\cite[Definitions~6.1--6.3]{Mem11}.
In our notation, their coupling formulations are:
\begin{align*}
    \operatorname{FLB}_p(\mathcal{X},\mathcal{Y})
    &:=\frac12\inf_{\mu\in\mathcal C(\mu_X,\mu_Y)}
       \norm{s_{X,p}-s_{Y,p}}_{L^p(\mu)},\\[.5ex]
    \operatorname{SLB}_p(\mathcal{X},\mathcal{Y})
    &:=\frac12\inf_{\gamma\in\mathcal C(\mu_X^{\otimes2},\mu_Y^{\otimes2})}
       \norm{d_X-d_Y}_{L^p(\gamma)},\\[.5ex]
    \operatorname{TLB}_p(\mathcal{X},\mathcal{Y})
    &:=\frac12\inf_{\nu\in\mathcal C(\mu_X,\mu_Y)}
       \norm{d_{\mathrm W,p}^{\mathbb R}
         \bigl(dh_X(\cdot),dh_Y(\cdot)\bigr)}_{L^p(\nu)}.
\end{align*}
The standard lifting lemma of couplings \cite[Lemma~3.2]{ChoMem19},
obtained by applying Lemma~\ref{lemlifting}
with trivial $G$--actions on both source and target
spaces, gives, for every $x\in X$ and $y\in Y$,
\begin{equation}\label{eq:classical-pointed-cost}
    d_{\mathrm W,p}^{\mathbb R}\bigl(dh_X(x),dh_Y(y)\bigr)
    =\inf_{\mu\in\mathcal C(\mu_X,\mu_Y)}
      \norm{d_X(x,\cdot)-d_Y(y,\cdot)}_{L^p(\mu)}.
\end{equation}

Viewed as maps into $\mathcal P(\mathbb R)$ with its weak topology,
$dh_X$ and $dh_Y$ are Borel. Identity~\eqref{eq:classical-pointed-cost}
and the reverse triangle inequality imply that the cost defining
$\operatorname{TLB}_p$ is Borel measurable, so its $L^p(\nu)$--norm is
well defined for every $\nu\in\mathcal C(\mu_X,\mu_Y)$.

For compact mm-spaces, M\'emoli proved that each of these bounds is at most
the GW distance and that $\operatorname{FLB}_p\leq\operatorname{TLB}_p$
for every $p\in[1,\infty]$
\cite[Propositions~6.1--6.3 and Remark~6.5]{Mem11}.
Later, M\'emoli and Needham proved
$\operatorname{SLB}_p\leq\operatorname{TLB}_p$ for compact mm-spaces
\cite[Proposition~2.8]{MeNe22}.

Let $(\mathcal X,\alpha_X)$ and $(\mathcal Y,\alpha_Y)$ be $G$--mm-spaces.
The $G\times G$--action $\alpha_X\times\alpha_X$ on $X\times X$ is defined by
\[
    (\alpha_X\times\alpha_X)\bigl((g,g'),(x,x')\bigr)
    :=\bigl(\alpha_X(g,x),\alpha_X(g',x')\bigr),
\]
and $\alpha_Y\times\alpha_Y$ on $Y\times Y$ is defined analogously.
Define
$\mathcal C^G\bigl(
  (\mu_X^{\otimes2},\alpha_{X\times X}),
  (\mu_Y^{\otimes2},\alpha_{Y\times Y})\bigr)$ to be the set of all
couplings $\gamma$ of $\mu_X^{\otimes2}$ and $\mu_Y^{\otimes2}$ satisfying
\[
\bigl(
\alpha_X(g,\mathord\cdot)\times\alpha_X(g,\mathord\cdot)
\times\alpha_Y(g,\mathord\cdot)\times\alpha_Y(g,\mathord\cdot)
\bigr)_{\#}\gamma=\gamma
\quad\text{for every }g\in G,
\]
and define $\mathcal C^{G\times G}\bigl(
  (\mu_X^{\otimes2},\alpha_X\times\alpha_X),
  (\mu_Y^{\otimes2},\alpha_Y\times\alpha_Y)\bigr)$
to be the set of all such couplings satisfying
\[
\bigl(
\alpha_X(g,\mathord\cdot)\times\alpha_X(g',\mathord\cdot)
\times\alpha_Y(g,\mathord\cdot)\times\alpha_Y(g',\mathord\cdot)
\bigr)_{\#}\gamma=\gamma
\quad\text{for every }g,g'\in G.
\]

Restricting the infimum in~\eqref{eq:classical-pointed-cost} to
$G$--couplings, define, for $x\in X$ and $y\in Y$,
\[
    c_{\mathcal{X},\mathcal{Y},p}^G(x,y)
    :=\inf_{\mu\in\mathcal C^G\bigl(
      (\mu_X,\alpha_X),(\mu_Y,\alpha_Y)\bigr)}
      \norm{d_X(x,\cdot)-d_Y(y,\cdot)}_{L^p(\mu)}.
\]

For all $x,\widetilde x\in X$ and $y,\widetilde y\in Y$, the reverse
triangle inequality in $L^p$ gives
\[
\left|c_{\mathcal{X},\mathcal{Y},p}^G(x,y)
-c_{\mathcal{X},\mathcal{Y},p}^G(\widetilde x,\widetilde y)\right|
\leq d_X(x,\widetilde{x})+d_Y(y,\widetilde{y}).
\]
Thus $c_{\mathcal{X},\mathcal{Y},p}^G$ is continuous.

\begin{defn}[$G$--lower bounds and $G\times G$--lower bounds]
\label{defGlowerbounds}
For the $G$--mm-spaces $(\mathcal X,\alpha_X)$ and
$(\mathcal Y,\alpha_Y)$ above, define the $G$--lower bounds as
\begin{align*}
    \operatorname{FLB}_p^G\bigl(
      (\mathcal{X},\alpha_X),(\mathcal{Y},\alpha_Y)\bigr)
    &:=\frac12\inf_{\mu\in\mathcal C^G\bigl(
      (\mu_X,\alpha_X),(\mu_Y,\alpha_Y)\bigr)}
       \norm{s_{X,p}-s_{Y,p}}_{L^p(\mu)},\\
    \operatorname{SLB}_p^G\bigl(
      (\mathcal{X},\alpha_X),(\mathcal{Y},\alpha_Y)\bigr)
    &:=\frac12
       \inf_{\gamma\in\mathcal C^G\bigl(
         (\mu_X^{\otimes2},\alpha_{X\times X}),
         (\mu_Y^{\otimes2},\alpha_{Y\times Y})\bigr)}
       \norm{d_X-d_Y}_{L^p(\gamma)},\\
    \operatorname{TLB}_p^G\bigl(
      (\mathcal{X},\alpha_X),(\mathcal{Y},\alpha_Y)\bigr)
    &:=\frac12\inf_{\nu\in\mathcal C^G\bigl(
      (\mu_X,\alpha_X),(\mu_Y,\alpha_Y)\bigr)}
       \norm{d_{\mathrm W,p}^{\mathbb R}
       \bigl(dh_X(\cdot),dh_Y(\cdot)\bigr)}_{L^p(\nu)};
\end{align*}
and the second and third $G\times G$--lower bounds as
\begin{align*}
    \operatorname{SLB}_p^{G\times G}\bigl(
      (\mathcal{X},\alpha_X),(\mathcal{Y},\alpha_Y)\bigr)
    &:=\frac12
       \inf_{\gamma\in\mathcal C^{G\times G}\bigl(
         (\mu_X^{\otimes2},\alpha_X\times\alpha_X),
         (\mu_Y^{\otimes2},\alpha_Y\times\alpha_Y)\bigr)}
       \norm{d_X-d_Y}_{L^p(\gamma)},\\
    \operatorname{TLB}_p^{G\times G}\bigl(
      (\mathcal{X},\alpha_X),(\mathcal{Y},\alpha_Y)\bigr)
    &:=\frac12\inf_{\nu\in\mathcal C^G\bigl(
      (\mu_X,\alpha_X),(\mu_Y,\alpha_Y)\bigr)}
       \norm{c_{\mathcal{X},\mathcal{Y},p}^G}_{L^p(\nu)}.
\end{align*}
\end{defn}

\begin{rem}[Invariant-transport interpretation]
\label{remGtransportstructure}
The five bounds in Definition~\ref{defGlowerbounds} use the framework of
Section~\ref{subsecequivariantOT} on either the original spaces or their
squares. The bounds $\operatorname{FLB}_p^G$ and
$\operatorname{TLB}_p^G$ optimize over invariant couplings of
$\mu_X,\mu_Y$, using eccentricity and local distance-distribution costs,
respectively. The bounds $\operatorname{SLB}_p^G$ and
$\operatorname{SLB}_p^{G\times G}$ instead couple
$\mu_X^{\otimes2}$ with $\mu_Y^{\otimes2}$. For the former, one group
element acts on all four point coordinates; for the latter, the first and
second coordinates are acted on independently, with the same group element
acting on corresponding coordinates in both spaces.

Both third lower bounds have a nested transport structure. For
$\operatorname{TLB}_p^G$, the inner problem is ordinary Wasserstein
transport between local distance distributions. For
$\operatorname{TLB}_p^{G\times G}$, it is the invariant transport problem
defining $c_{\mathcal X,\mathcal Y,p}^G$. In both cases, the resulting
cost enters an outer invariant transport problem between $\mu_X,\mu_Y$.

For finite $p$, each transport minimization is equivalent to a linear
transport problem with the cost raised to the $p$--th power; at
$p=\infty$, it is a bottleneck problem. In particular, the two second
lower bounds optimize over arbitrary invariant couplings of the squared
marginals, rather than the product of a coupling with itself required by the
quadratic GW objective.
\end{rem}

Because
$\mathcal C^G\bigl((\mu_X,\alpha_X),(\mu_Y,\alpha_Y)\bigr)
\subseteq\mathcal C(\mu_X,\mu_Y)$ and
$\mathcal C^G\bigl(
  (\mu_X^{\otimes2},\alpha_{X\times X}),
  (\mu_Y^{\otimes2},\alpha_{Y\times Y})\bigr)
\subseteq\mathcal C(\mu_X^{\otimes2},\mu_Y^{\otimes2})$, we have
\[
    \operatorname{FLB}_p\leq\operatorname{FLB}_p^G,
    \qquad
    \operatorname{SLB}_p\leq\operatorname{SLB}_p^G,
    \qquad
    \operatorname{TLB}_p\leq\operatorname{TLB}_p^G
\]
between $(\mathcal X,\alpha_X)$ and $(\mathcal Y,\alpha_Y)$.

\begin{prop}\label{propGchainineqgeneral}
The following hierarchy between lower bounds and the $G$--Equivariant GW
distance holds between any two $G$--mm-spaces $(\mathcal X,\alpha_X)$ and
$(\mathcal Y,\alpha_Y)$:
\[
    \operatorname{FLB}_p^G
    \leq\operatorname{TLB}_p^G
    \leq\operatorname{TLB}_p^{G\times G}
    \leq d_{\mathrm{GW},p}^G,
    \qquad
    \operatorname{SLB}_p^G
    \leq\operatorname{SLB}_p^{G\times G}
    \leq d_{\mathrm{GW},p}^G.
\]
\end{prop}
\begin{proof}
Every $\gamma\in\mathcal C^{G\times G}\bigl(
  (\mu_X^{\otimes2},\alpha_X\times\alpha_X),
  (\mu_Y^{\otimes2},\alpha_Y\times\alpha_Y)\bigr)$ is invariant under the
diagonal $G$--action, so
$\operatorname{SLB}_p^G\bigl(
  (\mathcal X,\alpha_X),(\mathcal Y,\alpha_Y)\bigr)
\leq\operatorname{SLB}_p^{G\times G}\bigl(
  (\mathcal X,\alpha_X),(\mathcal Y,\alpha_Y)\bigr)$.

The standard pointwise estimate for eccentricities~\cite{Mem07,Mem11}
gives, after taking $L^p$--norms and infima over $G$--couplings,
$\operatorname{FLB}_p^G\bigl(
  (\mathcal X,\alpha_X),(\mathcal Y,\alpha_Y)\bigr)
\leq\operatorname{TLB}_p^G\bigl(
  (\mathcal X,\alpha_X),(\mathcal Y,\alpha_Y)\bigr)$.

Restricting the infimum in~\eqref{eq:classical-pointed-cost} to
$G$--couplings increases the cost, so
\[
\operatorname{TLB}_p^G\bigl(
  (\mathcal X,\alpha_X),(\mathcal Y,\alpha_Y)\bigr)
\leq\operatorname{TLB}_p^{G\times G}\bigl(
  (\mathcal X,\alpha_X),(\mathcal Y,\alpha_Y)\bigr).
\]

Fix $\nu\in\mathcal C^G\bigl(
(\mu_X,\alpha_X),(\mu_Y,\alpha_Y)\bigr)$.
Then
$c_{\mathcal X,\mathcal Y,p}^G(x,y)
\leq\norm{d_X(x,\cdot)-d_Y(y,\cdot)}_{L^p(\nu)}$
for every $x\in X$ and $y\in Y$.
Hence,
\[
    \operatorname{TLB}_p^{G\times G}\bigl(
      (\mathcal X,\alpha_X),(\mathcal Y,\alpha_Y)\bigr)
    \leq\frac12\norm{c_{\mathcal X,\mathcal Y,p}^G}_{L^p(\nu)}
    \leq\frac12\operatorname{dis}_p(\nu).
\]
Moreover, define
$\operatorname{perm}:(X\times Y)\times(X\times Y)\to (X\times X)\times(Y\times Y)$ by
$\operatorname{perm}((x,y),(x',y')):=((x,x'),(y,y'))$. Then
$\operatorname{perm}_{\#}(\nu\otimes\nu)$ is a $G\times G$--coupling between
$(\mu_X^{\otimes2},\alpha_X\times\alpha_X)$ and
$(\mu_Y^{\otimes2},\alpha_Y\times\alpha_Y)$ with cost
$\operatorname{dis}_p(\nu)$. Taking the infimum over
$\nu\in\mathcal C^G\bigl((\mu_X,\alpha_X),(\mu_Y,\alpha_Y)\bigr)$ gives
\begin{align*}
    \operatorname{TLB}_p^{G\times G}\bigl(
      (\mathcal X,\alpha_X),(\mathcal Y,\alpha_Y)\bigr)
    &\leq d_{\mathrm{GW},p}^G\bigl(
      (\mathcal X,\alpha_X),(\mathcal Y,\alpha_Y)\bigr),\\
    \operatorname{SLB}_p^{G\times G}\bigl(
      (\mathcal X,\alpha_X),(\mathcal Y,\alpha_Y)\bigr)
    &\leq d_{\mathrm{GW},p}^G\bigl(
      (\mathcal X,\alpha_X),(\mathcal Y,\alpha_Y)\bigr).\qedhere
\end{align*}
\end{proof}

Unlike the classical comparison, neither
$\operatorname{SLB}_p^G\leq\operatorname{TLB}_p^G$ nor
$\operatorname{SLB}_p^{G\times G}\leq\operatorname{TLB}_p^{G\times G}$ holds in general,
as the following example shows.

\begin{example}
\label{exGtworeverse}
Let $p=1$ and let $G=C_2=\{e,a\}$ be the cyclic group of order $2$,
with the identity $e$. Define $\mathcal X:=(X,d_X,\mu_X)$,
$\mathcal Y:=(Y,d_Y,\mu_Y)\in\mathcal M_p$, where $X=Y=\{1,2,3\}$,
$\mu_X=\mu_Y=\frac13\sum_{i=1}^3\delta_i$, and the metrics are specified
by the distance matrices of $X$ and $Y$, defined by
\[
    D_X:=(d_X(i,j))_{1\leq i,j\leq3}
    =\begin{pmatrix}0&1&3\\1&0&2\\3&2&0\end{pmatrix},
    \qquad
    D_Y:=(d_Y(i,j))_{1\leq i,j\leq3}
    =\begin{pmatrix}0&3&1\\3&0&2\\1&2&0\end{pmatrix}.
\]
Define the $G$--actions $\alpha_X=\alpha_Y$ so that
$\alpha_X(a,\cdot)$ interchanges $1$ with $2$ and fixes $3$.
These $G$--actions preserve the corresponding measures, so
$(\mathcal X,\alpha_X),(\mathcal Y,\alpha_Y)\in\mathcal M_p^G$.

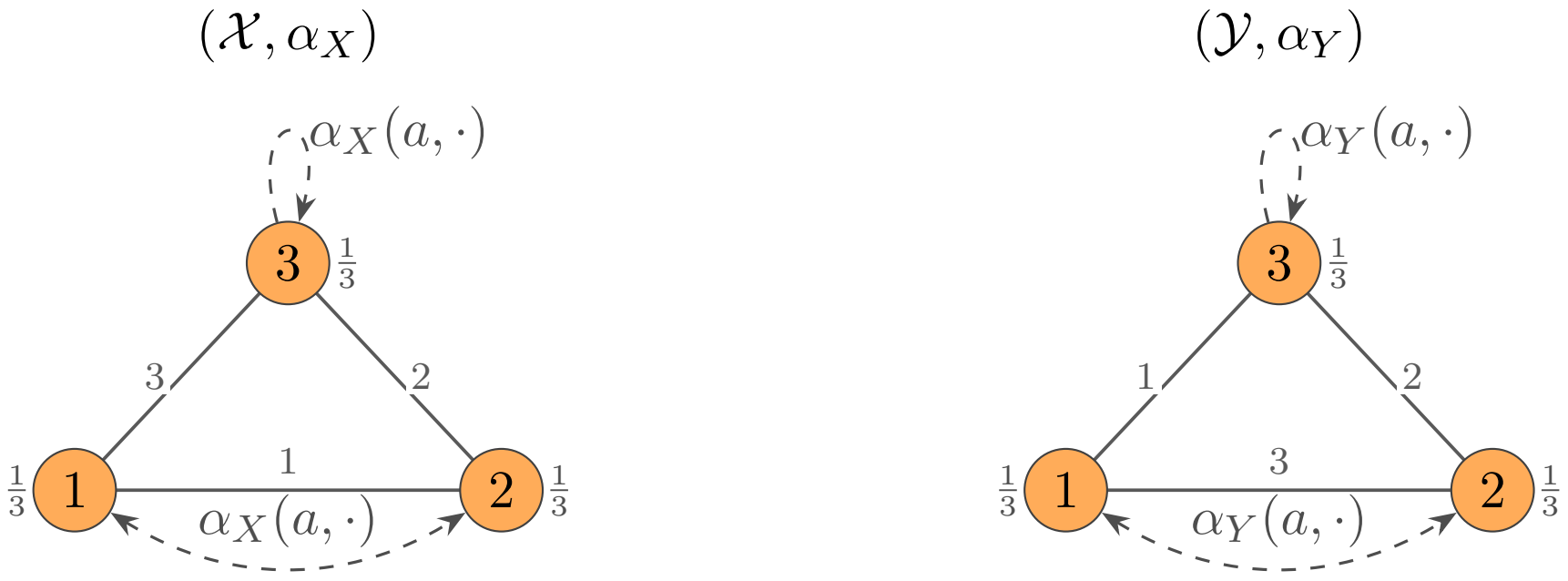
\begin{figure}[!ht]
    \centering
    \vspace{-10pt}
    \begingroup
    \newcommand{\threepointXactionlabel}{\alpha_X(a,\cdot)}
    \newcommand{\threepointYactionlabel}{\alpha_Y(a,\cdot)}
    \newcommand{\threepointbottomlabelanchor}{south}
    \newcommand{\threepointomitcomparisons}{}
\providecommand{\threepointXactionlabel}{a}
\providecommand{\threepointYactionlabel}{a}
\providecommand{\threepointbottomlabelanchor}{north}
\begin{tikzpicture}[
    >=Stealth,
    font=\small,
    point/.style={circle,draw=black!75,fill=orange!65,
        minimum size=6mm,inner sep=0pt},
    metric/.style={black!65,line width=.7pt},
    action/.style={<->,dashed,black!70,semithick},
    fixed/.style={->,dashed,black!70,semithick},
    labelbox/.style={font=\scriptsize,fill=white,inner sep=1pt},
    mass/.style={font=\scriptsize,text=black!70}
]
    \begin{scope}
        \node at (1.55,3.3) {$(\mathcal X,\alpha_X)$};
        \coordinate (x1c) at (0,0);
        \coordinate (x2c) at (3.1,0);
        \coordinate (x3c) at (1.55,1.65);
        \draw[metric] (x1c) -- node[labelbox,above=2pt] {$1$} (x2c);
        \draw[metric] (x1c) -- node[labelbox,left=2pt] {$3$} (x3c);
        \draw[metric] (x2c) -- node[labelbox,right=2pt] {$2$} (x3c);
        \node[point] (x1) at (x1c) {$1$};
        \node[point] (x2) at (x2c) {$2$};
        \node[point] (x3) at (x3c) {$3$};
        \draw[action] (x1) to[bend right=32]
            node[anchor=\threepointbottomlabelanchor] {$\threepointXactionlabel$} (x2);
        \draw[fixed] (x3) to[loop above,min distance=9mm,looseness=5]
            node[right] {$\threepointXactionlabel$} (x3);
        \node[mass] at (-.42,0) {$\tfrac13$};
        \node[mass] at (3.52,0) {$\tfrac13$};
        \node[mass] at (1.98,1.65) {$\tfrac13$};
        \ifdefined\threepointomitcomparisons\else
            \node[font=\scriptsize] at (1.55,-1.05)
                {$d_X(1,3)=3\neq2=d_X(2,3)$};
        \fi
    \end{scope}

    \begin{scope}[xshift=7.2cm]
        \node at (1.55,3.3) {$(\mathcal Y,\alpha_Y)$};
        \coordinate (y1c) at (0,0);
        \coordinate (y2c) at (3.1,0);
        \coordinate (y3c) at (1.55,1.65);
        \draw[metric] (y1c) -- node[labelbox,above=2pt] {$3$} (y2c);
        \draw[metric] (y1c) -- node[labelbox,left=2pt] {$1$} (y3c);
        \draw[metric] (y2c) -- node[labelbox,right=2pt] {$2$} (y3c);
        \node[point] (y1) at (y1c) {$1$};
        \node[point] (y2) at (y2c) {$2$};
        \node[point] (y3) at (y3c) {$3$};
        \draw[action] (y1) to[bend right=32]
            node[anchor=\threepointbottomlabelanchor] {$\threepointYactionlabel$} (y2);
        \draw[fixed] (y3) to[loop above,min distance=9mm,looseness=5]
            node[right] {$\threepointYactionlabel$} (y3);
        \node[mass] at (-.42,0) {$\tfrac13$};
        \node[mass] at (3.52,0) {$\tfrac13$};
        \node[mass] at (1.98,1.65) {$\tfrac13$};
        \ifdefined\threepointomitcomparisons\else
            \node[font=\scriptsize] at (1.55,-1.05)
                {$d_Y(1,3)=1\neq2=d_Y(2,3)$};
        \fi
    \end{scope}
\end{tikzpicture}
\space
    \endgroup
    \caption{The two $G$--mm-spaces in Example~\ref{exGtworeverse}. Every
    point has mass $1/3$. Gray edges and their labels record the metrics;
    dashed arrows show that $a$ interchanges $1$ with $2$ and fixes $3$.}
    \label{fig:three-point-actions}
    \vspace{-10pt}
\end{figure}

One has
\begin{align*}
    \operatorname{TLB}_1^G\bigl(
      (\mathcal X,\alpha_X),(\mathcal Y,\alpha_Y)\bigr)
    &=\frac19
    <\frac29
    =\operatorname{SLB}_1^G\bigl(
      (\mathcal X,\alpha_X),(\mathcal Y,\alpha_Y)\bigr),\\
    \operatorname{TLB}_1^{G\times G}\bigl(
      (\mathcal X,\alpha_X),(\mathcal Y,\alpha_Y)\bigr)
    &=\frac7{18}
    <\frac49
    =\operatorname{SLB}_1^{G\times G}\bigl(
      (\mathcal X,\alpha_X),(\mathcal Y,\alpha_Y)\bigr).
\end{align*}
The detailed computations are given in
Appendix~\ref{pfGtworeverse}.
\end{example}

\vspace{-4pt}
{\emergencystretch=2em
Notice that the $G$--actions in Example~\ref{exGtworeverse} are not isometric
because $a$ interchanges $1$ with $2$ and fixes $3$, whereas
$d_X(1,3)=3\neq2=d_X(2,3)$ and $d_Y(1,3)=1\neq2=d_Y(2,3)$.
If the $G$--actions are isometric, then $dh_X$ and $s_{X,p}$ are $G$--invariant,
and diagonal $G$--invariance of every
$\mu\in\mathcal C^G\bigl((\mu_X,\alpha_X),(\mu_Y,\alpha_Y)\bigr)$ gives,
for every $g\in G$, $x\in X$, and $y\in Y$,
\begin{equation}\label{eq:diagonal-symmetry-cG}
    c_{\mathcal{X},\mathcal{Y},p}^G
    \bigl(\alpha_X(g,x),\alpha_Y(g,y)\bigr)
    =c_{\mathcal{X},\mathcal{Y},p}^G(x,y).
\end{equation}
The following proposition shows that
$\operatorname{SLB}_p^{G\times G}\leq\operatorname{TLB}_p^{G\times G}$
on $\mathcal M_{p,\mathrm{isom}}^G$.
\par}

\vspace{-4pt}
\begin{prop}\label{propGchainineq}
Let $(\mathcal{X},\alpha_X),(\mathcal{Y},\alpha_Y)\in
\mathcal{M}_{p,\mathrm{isom}}^G$. Then
\begin{enumerate}
\item[(a)] For every $\ast\in\{\mathrm F,\mathrm S,\mathrm T\}$,
$\ast\mathrm{LB}_p(\mathcal X,\mathcal Y)
    =\ast\mathrm{LB}_p^G\bigl(
      (\mathcal X,\alpha_X),(\mathcal Y,\alpha_Y)\bigr)$.
\item[(b)] The following hierarchy holds between $(\mathcal X,\alpha_X)$
and $(\mathcal Y,\alpha_Y)$:
\[
    \operatorname{FLB}_p^G
    \leq\operatorname{TLB}_p^G
    \leq\operatorname{TLB}_p^{G\times G}
    \leq d_{\mathrm{GW},p}^G,
    \qquad
    \operatorname{SLB}_p^G
    \leq\operatorname{SLB}_p^{G\times G}
    \leq\operatorname{TLB}_p^{G\times G}
    \leq d_{\mathrm{GW},p}^G.
\]
\end{enumerate}
\end{prop}
The proof is given below, after
Lemma~\ref{lem:measurable-pointed-G-selection}.

\begin{rem}[Feature-law interpretation for isometric actions]
\label{remGfeaturelaws}
Under the hypotheses of Proposition~\ref{propGchainineq}, give the scalar
feature space $\mathbb R$ the trivial $G$--action. For $1\leq p<\infty$,
use the Polish metric space
$(\mathcal P_p(\mathbb R),d_{\mathrm W,p}^{\mathbb R})$ for the
distance-distribution features, again with the trivial $G$--action.
Both $dh$--maps are
$1$--Lipschitz: couple the distances from two points using the same
integration variable in $X$ or $Y$. In particular, their pushforwards are
Borel probabilities on $\mathcal P_p(\mathbb R)$.

For every $x\in X$, we have
$d_{\mathrm W,p}^{\mathbb R}(dh_X(x),\delta_0)=s_{X,p}(x)$.
Together with $d_X\in L^p(\mu_X^{\otimes2})$, this verifies the required moments of the feature
laws below, and likewise for $Y$.

Isometry makes these features invariant, hence equivariant into their
targets with trivial actions. Corollary~\ref{corGwassersteinlifting} gives
\[
\begin{aligned}
    \operatorname{FLB}_p^G
    &=\frac12 d_{\mathrm W,p}^{\mathbb R,G}
      \bigl((s_{X,p})_{\#}\mu_X,(s_{Y,p})_{\#}\mu_Y\bigr),\\
    \operatorname{SLB}_p^G
    &=\frac12 d_{\mathrm W,p}^{\mathbb R,G}
      \bigl((d_X)_{\#}\mu_X^{\otimes2},
            (d_Y)_{\#}\mu_Y^{\otimes2}\bigr),\\
    \operatorname{TLB}_p^G
    &=\frac12 d_{\mathrm W,p}^{\mathcal P_p(\mathbb R),G}
      \bigl((dh_X)_{\#}\mu_X,(dh_Y)_{\#}\mu_Y\bigr).
\end{aligned}
\]
The same identities hold for $p=\infty$, with the target in the third
formula restricted to a Polish space.\footnote{At
$p=\infty$, replace $\mathcal P_p(\mathbb R)$ in the third formula by
$S_\infty:=\overline{\{\delta_0\}\cup dh_X(X)\cup dh_Y(Y)}$, with closure
in the complete space $(\mathcal P_\infty(\mathbb R),d_{\mathrm W,\infty}^{\mathbb R})$,
inherited metric, and trivial action. The $dh$--maps are also
$1$--Lipschitz at this endpoint, so their images are separable and
$S_\infty$ is Polish. Boundedness of $X,Y$ gives bounded supports for
the feature laws. The restriction avoids the nonseparability of
the whole $\infty$--Wasserstein space
$(\mathcal P_\infty(\mathbb R),d_{\mathrm W,\infty}^{\mathbb R})$.}
For the second formula, the squared source spaces carry the diagonal
$G$--actions. Every coupling of these feature laws is invariant because
the target actions are trivial. Thus invariant and ordinary Wasserstein
distances coincide here: the superscript $G$ can be omitted on all three
right-hand sides. These formulas apply to the isometric-action setting;
they do not assert corresponding identities for arbitrary actions or
the $G\times G$ bounds without suitable equivariant features.
\end{rem}

\begin{rem}[Lower bounds for the embedded networks]
\label{rem:embedded-network-lower-bounds}
Let $G$ be compact and metrizable, and fix $p\in[1,\infty]$. For the
networks $\iota_G(\mathcal X,\alpha_X)$ and $\iota_G(\mathcal Y,\alpha_Y)$ (see Remark \ref{rem:zgw-interpretation}),
the second lower bound of~\cite[Theorem~50]{BaMeNeNi25} is exactly
$\operatorname{SLB}_p^{G\times G}$. Indeed, Haar averaging over $G\times G$
turns the latter into an optimization over all couplings of the squared
marginals with cost $\Delta_{\mathcal X,\mathcal Y,p}^G$, the distance
between the two kernel values in the space $Z_{G,p}$ defined
in~\eqref{eq:zgw-target}. At $p=\infty$, the group
norm in this cost is the maximum over $G\times G$.

If both actions are isometric, the outgoing first bound with base point
the zero function and the outgoing third bound recover
$\operatorname{FLB}_p^G$ and $\operatorname{TLB}_p^{G\times G}$,
respectively. Indeed, $d_X(gx,hx')=d_X(x,g^{-1}hx')$, and likewise for
$Y$. Since $g^{-1}h$ is Haar distributed for independent Haar $g,h$,
the network eccentricity at $x$ is $s_{X,p}(x)$, and the Wasserstein
distance between the two local kernel laws at $x,y$ is
$c_{\mathcal X,\mathcal Y,p}^G(x,y)$ by Lemma~\ref{lemHaaraveragecouplings}.
The outer coupling can be Haar averaged without changing either cost.

In Example~\ref{exGtworeverse}, the equivariant third bound is strictly
smaller than the third bound of the embedded networks. Indeed,\footnote{For
any Polish target $Z$ and $1\leq p\leq\infty$, the second and outgoing
third network bounds satisfy $\operatorname{SLB}_p^Z\leq\operatorname{TLB}_p^Z$.
Both bounds are given in~\cite[Theorem~50]{BaMeNeNi25}, although their
comparison is not stated there. To see it, mix optimal couplings of the
outgoing kernel laws over any coupling of the base points. This gives a
coupling of the global kernel laws whose $p$--th power cost is the
average of the local $p$--th power costs. At $p=\infty$, any almost-sure
upper bound on the local costs also bounds the cost of the mixture.
See~\cite[Theorem~4.8]{villani08} for the transport inequality under mixtures.}
\[
  \operatorname{TLB}_1^{G\times G}=\tfrac{7}{18}
  <\tfrac49=\operatorname{SLB}_1^{G\times G}
  =\operatorname{SLB}_1^{Z_{G,1}}\leq \operatorname{TLB}_1^{Z_{G,1}}.
\]
\end{rem}

To prove
$\operatorname{SLB}_p^{G\times G}\leq\operatorname{TLB}_p^{G\times G}$,
we need to choose an optimal coupling for each pointed cost and then
integrate those couplings. This calls for a \emph{measurable selection}:
a choice of one optimizer at each pair $(x,y)$ that depends measurably
on the pair. The lemma below uses the Arsenin--Kunugui selection
theorem~\cite[Theorem~18.18]{Kec95} and additionally ensures that the
choice is constant along diagonal $G$--orbits.

\begin{lem}[Measurable selection for $G$--couplings]
\label{lem:measurable-pointed-G-selection}
\emergencystretch=2em
Let $G$ be a topological group and let $p\in[1,\infty]$.
Let $S,X,Y$ be Polish spaces with continuous $G$--actions
$\alpha_S:G\times S\to S$, $\alpha_X:G\times X\to X$, and
$\alpha_Y:G\times Y\to Y$.
Let $\mu_X\in\mathcal P(X)$ and $\mu_Y\in\mathcal P(Y)$ be
$G$--invariant under $\alpha_X$ and $\alpha_Y$, respectively.
Suppose that $c:S\times X\times Y\to[0,\infty)$ is continuous and
\[
    c\bigl(\alpha_S(g,s),\alpha_X(g,x),\alpha_Y(g,y)\bigr)
    =c(s,x,y)
\]
for every $g\in G$, $s\in S$, $x\in X$, and $y\in Y$.
Assume that, for every $s\in S$, there is a $G$--coupling
$\mu\in\mathcal C^G(\mu_X,\mu_Y)$ of $(\mu_X,\alpha_X)$ and
$(\mu_Y,\alpha_Y)$ such that
$\norm{c(s,\cdot,\cdot)}_{L^p(\mu)}<\infty$.
Then there is a Borel map $S\to\mathcal C^G(\mu_X,\mu_Y)$,
$s\mapsto\mu_s$, where the range has the weak topology, such that
\[
    \norm{c(s,\cdot,\cdot)}_{L^p(\mu_s)}
    =\min_{\mu\in\mathcal C^G(\mu_X,\mu_Y)}
      \norm{c(s,\cdot,\cdot)}_{L^p(\mu)}
\]
for every $s\in S$, and $\mu_{\alpha_S(g,s)}=\mu_s$ for every
$g\in G$ and $s\in S$.
\end{lem}

The proof is given in Appendix~\ref{pfmeasurablepointedGselection}.
For $(\mathcal X,\alpha_X),(\mathcal Y,\alpha_Y)
\in\mathcal M_{p,\mathrm{isom}}^G$, take $S=X\times Y$ with the
$G$--action $\alpha_S(g,(x,y))=(\alpha_X(g,x),\alpha_Y(g,y))$,
$g\in G$, $x\in X$, $y\in Y$, and
\[
    c\bigl((x,y),x',y'\bigr)
    :=\left|d_X(x,x')-d_Y(y,y')\right|,
    \qquad x,x'\in X,\ y,y'\in Y.
\]
Isometry gives the required $G$--invariance. The conditions
$\mu_X\in\mathcal P_p(X)$ and $\mu_Y\in\mathcal P_p(Y)$ imply
$\norm{c((x,y),\cdot,\cdot)}_{L^p(\mu)}<\infty$ for every
$\mu\in\mathcal C^G(\mu_X,\mu_Y)$.
The lemma therefore yields a Borel family
$(x,y)\mapsto\mu_{x,y}$ satisfying
$\norm{d_X(x,\cdot)-d_Y(y,\cdot)}_{L^p(\mu_{x,y})}
=c_{\mathcal X,\mathcal Y,p}^G(x,y)$ and
$\mu_{\alpha_X(g,x),\alpha_Y(g,y)}=\mu_{x,y}$, as used below.
\par

\begin{proof}[Proof of Proposition \ref{propGchainineq}]
\emergencystretch=2em
Since the $G$--actions are isometric and $\mu_X,\mu_Y$ are
$G$--invariant, for every
$g\in G$ and $x,x'\in X$,
\[
    s_{X,p}\bigl(\alpha_X(g,x)\bigr)=s_{X,p}(x),
    \quad
    dh_X\bigl(\alpha_X(g,x)\bigr)=dh_X(x),
    \quad
    d_X\bigl(\alpha_X(g,x),\alpha_X(g,x')\bigr)=d_X(x,x').
\]
The first identity follows from isometry and the
$G$--invariance of $\mu_X$ in the defining $L^p(\mu_X)$ norm.
For the second,
$dh_X\bigl(\alpha_X(g,x)\bigr)
=\bigl(d_X(\alpha_X(g,x),\cdot)\bigr)_{\#}\mu_X
=(d_X(x,\cdot))_{\#}
  (\alpha_X(g^{-1},\cdot))_{\#}\mu_X
=dh_X(x)$.
Thus $s_{X,p}$ and $dh_X$ are
$G$--invariant on $X$, while $d_X:X\times X\to\mathbb R$ is $G$--invariant
under the diagonal $G$--action
$\alpha_{X\times X}(g,(x,x'))=\allowbreak(\alpha_X(g,x),\alpha_X(g,x'))$,
and likewise for $Y$.
Apply
the trivial-target-action special case of Lemma~\ref{lemlifting} to these three pairs of invariant maps,
using $\mathcal P_p(\mathbb R)$ for the $dh$--maps when
$p<\infty$, and the Polish space $S_\infty$ specified in the footnote to
Remark~\ref{remGfeaturelaws} when $p=\infty$.
Every coupling of the corresponding pushforward measures
then admits an invariant source lift, giving
the three equalities in part~(a).

Proposition~\ref{propGchainineqgeneral} gives the inequalities in part~(b)
except for
$\operatorname{SLB}_p^{G\times G}\bigl(
  (\mathcal X,\alpha_X),(\mathcal Y,\alpha_Y)\bigr)
\leq\allowbreak\operatorname{TLB}_p^{G\times G}\bigl(
  (\mathcal X,\alpha_X),(\mathcal Y,\alpha_Y)\bigr)$.

Let $(x,y)\mapsto\mu_{x,y}$ be the Borel map given by
Lemma~\ref{lem:measurable-pointed-G-selection}. For any $\nu\in\mathcal C^G\bigl(
  (\mu_X,\alpha_X),(\mu_Y,\alpha_Y)\bigr)$, define
\[
    \kappa_\nu(dx\times dy\times dx'\times dy')
    :=\nu(dx\times dy)\mu_{x,y}(dx'\times dy').
\]

In other words, for every nonnegative Borel function
$f:(X\times Y)^2\to[0,\infty]$,
\[
    \int_{(X\times Y)^2}f\,d\kappa_\nu
    =\int_{X\times Y}\left[
      \int_{X\times Y}f(x,y,x',y')\,\mu_{x,y}(dx'\times dy')
      \right]\nu(dx\times dy).
\]
Recall the map
$\operatorname{perm}:(X\times Y)\times(X\times Y)
\to(X\times X)\times(Y\times Y)$ given by
$((x,y),(x',y'))\mapsto((x,x'),(y,y'))$.
Now set $\gamma_\nu:=\operatorname{perm}_{\#}\kappa_\nu$.
\par
Since $\nu$ and every $\mu_{x,y}$ couple $\mu_X$ and $\mu_Y$, the
marginals of $\gamma_\nu$ on $X\times X$ and $Y\times Y$ are
$\mu_X^{\otimes2}$ and $\mu_Y^{\otimes2}$, respectively.
The invariance of each $\mu_{x,y}$ under the diagonal $G$--action, the
invariance of $\nu$ under the diagonal $G$--action, and the identity
$\mu_{\alpha_X(g,x),\alpha_Y(g,y)}=\mu_{x,y}$ show that $\kappa_\nu$ is
invariant under the $G\times G$--action for which $(g,g')$ sends $(x,y,x',y')$ to
$\bigl(\alpha_X(g,x),\alpha_Y(g,y),
\alpha_X(g',x'),\alpha_Y(g',y')\bigr)$.
Thus $\gamma_\nu$ is a $G\times G$--coupling between
$(\mu_X^{\otimes2},\alpha_X\times\alpha_X)$ and
$(\mu_Y^{\otimes2},\alpha_Y\times\alpha_Y)$.
We claim that
\mbox{$\norm{d_X-d_Y}_{L^p(\gamma_\nu)}
=\norm{c_{\mathcal X,\mathcal Y,p}^G}_{L^p(\nu)}$}.

\smallskip
\noindent\textbf{\boldmath The case $1\leq p<\infty$.}
The
Fubini--Tonelli theorem and
Lemma~\ref{lem:measurable-pointed-G-selection} give
\begin{align*}
    \norm{d_X-d_Y}_{L^p(\gamma_\nu)}
    &\mathrel{=}\Biggl(\int_{X\times X\times Y\times Y}
      \left|d_X(x,x')-d_Y(y,y')\right|^p
      \,\gamma_\nu(dx\times dx'\times dy\times dy')\Biggr)^{1/p}\\
    &=\Biggl(\int_{X\times Y}\int_{X\times Y}
      \left|d_X(x,x')-d_Y(y,y')\right|^p
      \,\mu_{x,y}(dx'\times dy')\,\nu(dx\times dy)
      \Biggr)^{1/p}\\
    &=\Biggl(\int_{X\times Y}
      c_{\mathcal X,\mathcal Y,p}^G(x,y)^p\,\nu(dx\times dy)\Biggr)^{1/p}\\
    &=\norm{c_{\mathcal X,\mathcal Y,p}^G}_{L^p(\nu)}.
\end{align*}

\smallskip
\noindent\textbf{\boldmath The case $p=\infty$.}
Because $(x,y)\mapsto\mu_{x,y}$ is a Borel map, for each
$t\geq0$ the function
\[
\begin{aligned}
    q_t:X\times Y
    &\mathrel{\longrightarrow}\mathbb{R}_{\geq0},\\
    (x,y)
    &\mathrel{\longmapsto}
    \mu_{x,y}\Bigl(\bigl\{(x',y')\in X\times Y:
      \left|d_X(x,x')-d_Y(y,y')\right|>t\bigr\}\Bigr)
\end{aligned}
\]
is Borel measurable.

For every $t\geq0$, the definitions of $\kappa_\nu$ and $\gamma_\nu$ give
\[
    \gamma_\nu\!\left(
      \left\{((x,x'),(y,y')):
      \left|d_X(x,x')-d_Y(y,y')\right|>t\right\}\right)
    =\int_{X\times Y}q_t(x,y)\,\nu(dx\times dy).
\]
By the definition of the essential supremum,
$\norm{d_X-d_Y}_{L^\infty(\gamma_\nu)}\leq t$ if and only if
$\gamma_\nu(\{|d_X-d_Y|>t\})=0$.
By the nonnegativity of $q_t$, this is equivalent
to $q_t(x,y)=0$ for $\nu$--almost every $(x,y)$.
On the other hand, by Lemma~\ref{lem:measurable-pointed-G-selection}, for every
$(x,y)\in X\times Y$,
$q_t(x,y)=0$ if and only if
\mbox{$c_{\mathcal X,\mathcal Y,\infty}^G(x,y)\leq t$}.
Consequently, for every $t\geq0$,
$\norm{d_X-d_Y}_{L^\infty(\gamma_\nu)}\leq t$ if and only if
$\norm{c_{\mathcal X,\mathcal Y,\infty}^G}_{L^\infty(\nu)}\leq t$.
Since this holds for every $t\geq0$, we obtain
\mbox{$\norm{d_X-d_Y}_{L^\infty(\gamma_\nu)}
=\norm{c_{\mathcal X,\mathcal Y,\infty}^G}_{L^\infty(\nu)}$}.

Thus \mbox{$\norm{d_X-d_Y}_{L^p(\gamma_\nu)}
=\norm{c_{\mathcal X,\mathcal Y,p}^G}_{L^p(\nu)}$}
holds in both cases.
Taking the infimum over
$\nu\in\mathcal C^G\bigl(
(\mu_X,\alpha_X),(\mu_Y,\alpha_Y)\bigr)$ gives
$\operatorname{SLB}_p^{G\times G}\bigl(
  (\mathcal X,\alpha_X),(\mathcal Y,\alpha_Y)\bigr)
\leq\allowbreak\operatorname{TLB}_p^{G\times G}\bigl(
  (\mathcal X,\alpha_X),(\mathcal Y,\alpha_Y)\bigr)$.
\end{proof}

Let $(\mathcal X,\alpha_X)$ and $(\mathcal Y,\alpha_Y)$ be $G$--mm-spaces
with trivial $G$--actions. These $G$--actions are isometric, and every
coupling of $\mu_X$ and $\mu_Y$ is a $G$--coupling of
$(\mu_X,\alpha_X)$ and $(\mu_Y,\alpha_Y)$.
Thus, $d_{\mathrm{GW},p}^G=d_{\mathrm{GW},p}$, and the $G$-- and
$G\times G$--lower bounds between
$(\mathcal X,\alpha_X)$ and $(\mathcal Y,\alpha_Y)$ coincide with the
corresponding classical lower bounds between $\mathcal X$ and $\mathcal Y$.
Proposition~\ref{propGchainineq} then gives
\[
    \max\{\operatorname{FLB}_p(\mathcal X,\mathcal Y),
           \operatorname{SLB}_p(\mathcal X,\mathcal Y)\}
    \leq\operatorname{TLB}_p(\mathcal X,\mathcal Y)
    \leq d_{\mathrm{GW},p}(\mathcal X,\mathcal Y)
\]
for all $\mathcal X,\mathcal Y\in\mathcal M_p$ and $p\in[1,\infty]$,
which is the classical hierarchy of the standard lower bounds and the GW
distance~\cite{Mem11,MeNe22}.

Proposition~\ref{propGchainineq} shows that, for isometric $G$--actions,
the $G$--lower bounds agree with the classical
GW bounds and therefore depend only on the underlying mm-spaces.
The following example gives two $G$--mm-spaces that are not
$G$--isomorphic, although they have the same underlying mm-space and
isometric $G$--actions. Both $G\times G$--lower bounds between them are strictly
positive, while all $G$--lower bounds vanish.
For this pair, the $G\times G$--lower bounds certify a positive $G$--Equivariant
GW distance even when the GW distance is zero.

\begin{example}\label{exGeightpointactions}
    Let $p\in[1,\infty]$ and let $G=C_2=\{e,a\}$ be the cyclic group of
    order $2$, with the identity $e$. Define
    $\mathcal X:=(X,d_X,\mu_X)\in\mathcal M_p$, where
    $X=\{1,\ldots,8\}$, $\mu_X$ is the uniform probability measure,
    and $d_X$ assigns distance $1$ to the pairs $\{1,2\}$ and $\{3,4\}$,
    and distance $2$ to every other pair of distinct points.
    Let $\mathcal Y=(Y,d_Y,\mu_Y)$ be another copy of $\mathcal X$.
    Define the $G$--actions $\alpha_X$ and $\alpha_Y$ as follows:
    $\alpha_X(a,\cdot)$ interchanges $1$ with $2$, $3$ with $4$,
    $5$ with $6$, and $7$ with $8$;
    $\alpha_Y(a,\cdot)$ interchanges $1$ with $3$ and $2$ with $4$,
    and fixes $5,6,7,8$.
    The $G$--actions are isometric, and $\mu_X,\mu_Y$ are
    $G$--invariant under $\alpha_X,\alpha_Y$, respectively, so
    $(\mathcal X,\alpha_X),(\mathcal Y,\alpha_Y)
    \in\mathcal M_{p,\mathrm{isom}}^G$.

    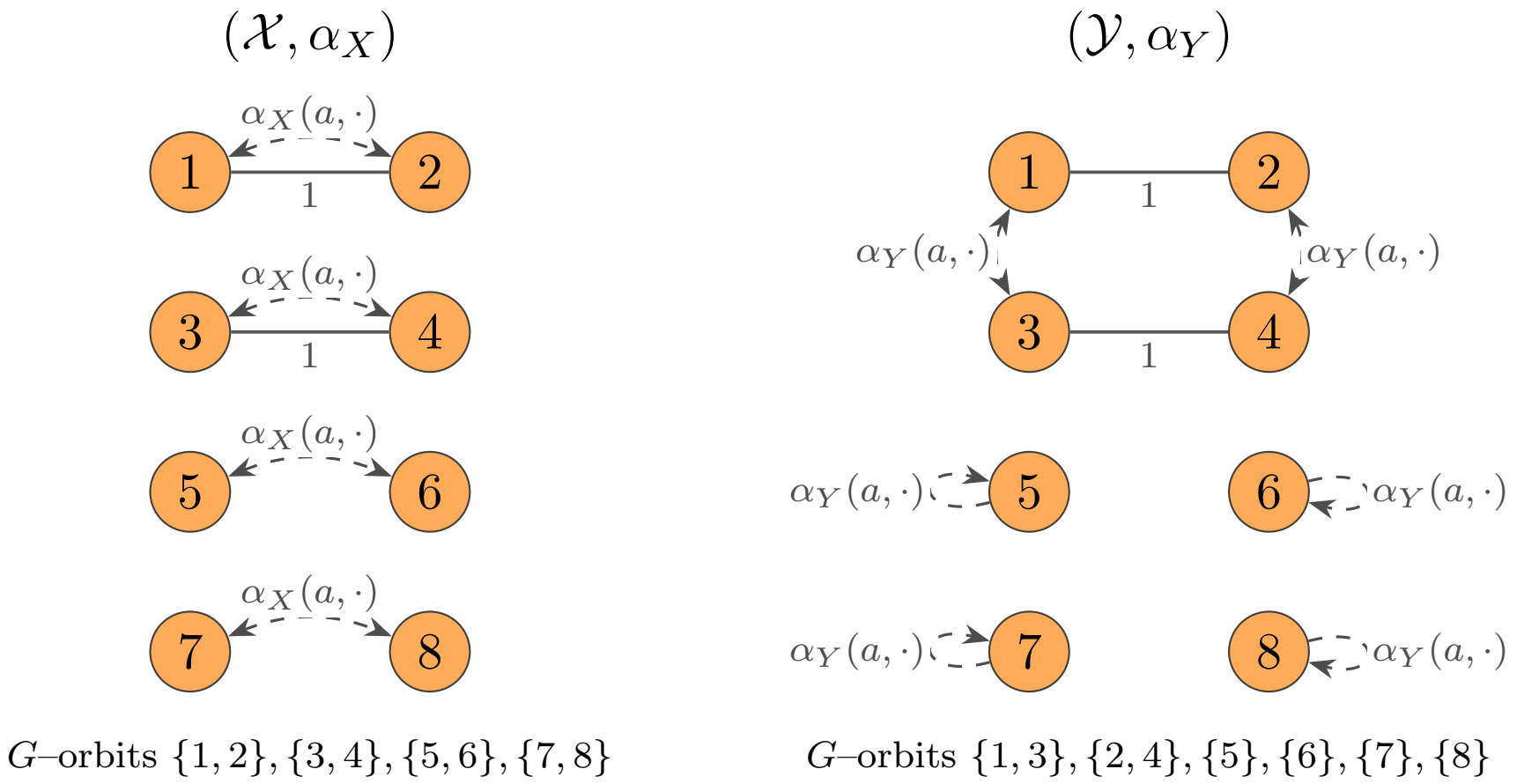
\begin{figure}[H]
        \centering
\begingroup
\newcommand{\eightpointmetricpanel}{%
    \foreach \n/\x/\y in {
        1/0/1.8,2/1.8/1.8,
        3/0/.6,4/1.8/.6,
        5/0/-.6,6/1.8/-.6,
        7/0/-1.8,8/1.8/-1.8}{%
        \node[point] (p\n) at (\x,\y) {$\n$};
    }
    \draw[metric] (p1) -- node[metriclabel,below=1pt] {$1$} (p2);
    \draw[metric] (p3) -- node[metriclabel,below=1pt] {$1$} (p4);
}
\begin{tikzpicture}[
    >=Stealth,
    font=\small,
    point/.style={circle,draw=black!75,fill=orange!65,text=black,
        minimum size=6mm,inner sep=0pt},
    metric/.style={black!65,line width=.7pt},
    metriclabel/.style={font=\scriptsize,text=black!70,
        fill=white,inner sep=1pt},
    action/.style={<->,dashed,black!70,semithick},
    fixed/.style={->,dashed,black!70,semithick},
    actionlabel/.style={font=\scriptsize,text=black!70,
        fill=white,inner sep=1pt}
]
    \begin{scope}
        \node[text=black] at (.9,2.82) {$(\mathcal X,\alpha_X)$};
        \eightpointmetricpanel
        \draw[action] (p1) to[bend left=22]
            node[actionlabel,above] {$\alpha_X(a,\cdot)$} (p2);
        \draw[action] (p3) to[bend left=22]
            node[actionlabel,above] {$\alpha_X(a,\cdot)$} (p4);
        \draw[action] (p5) to[bend left=22]
            node[actionlabel,above] {$\alpha_X(a,\cdot)$} (p6);
        \draw[action] (p7) to[bend left=22]
            node[actionlabel,above] {$\alpha_X(a,\cdot)$} (p8);
        \node[font=\scriptsize,text=black] at (.9,-2.6)
            {$G$--orbits $\{1,2\},\{3,4\},\{5,6\},\{7,8\}$};
    \end{scope}
    \begin{scope}[xshift=6.3cm]
        \node[text=black] at (.9,2.82) {$(\mathcal Y,\alpha_Y)$};
        \eightpointmetricpanel
        \draw[action] (p1) to[bend right=28]
            node[actionlabel,left] {$\alpha_Y(a,\cdot)$} (p3);
        \draw[action] (p2) to[bend left=28]
            node[actionlabel,right] {$\alpha_Y(a,\cdot)$} (p4);
        \draw[fixed] (p5) to[loop left,min distance=6mm,looseness=4]
            node[actionlabel,left] {$\alpha_Y(a,\cdot)$} (p5);
        \draw[fixed] (p6) to[loop right,min distance=6mm,looseness=4]
            node[actionlabel,right] {$\alpha_Y(a,\cdot)$} (p6);
        \draw[fixed] (p7) to[loop left,min distance=6mm,looseness=4]
            node[actionlabel,left] {$\alpha_Y(a,\cdot)$} (p7);
        \draw[fixed] (p8) to[loop right,min distance=6mm,looseness=4]
            node[actionlabel,right] {$\alpha_Y(a,\cdot)$} (p8);
        \node[font=\scriptsize,text=black] at (.9,-2.6)
            {$G$--orbits $\{1,3\},\{2,4\},\{5\},\{6\},\{7\},\{8\}$};
    \end{scope}
\end{tikzpicture}
\endgroup
\space
        \caption{The two $G$--actions in Example~\ref{exGeightpointactions}.
        Each point has mass $1/8$. Gray edges record distances of $1$;
        all other nonzero distances equal $2$, and those metric edges
        are omitted. Dashed arrows indicate the $G$--actions.
        Point positions are schematic.}
        \label{fig:eight-point-actions}
    \end{figure}

    Specifically,
    \[
        \operatorname{SLB}_p(\mathcal X,\mathcal Y)
        =\operatorname{SLB}_p^G\bigl(
          (\mathcal X,\alpha_X),(\mathcal Y,\alpha_Y)\bigr)
        =\operatorname{TLB}_p(\mathcal X,\mathcal Y)
        =\operatorname{TLB}_p^G\bigl(
          (\mathcal X,\alpha_X),(\mathcal Y,\alpha_Y)\bigr)=0,
    \]
    whereas
    \[
        0<\frac12\left(\frac1{32}\right)^{1/p}
        \leq\operatorname{SLB}_p^{G\times G}\bigl(
          (\mathcal X,\alpha_X),(\mathcal Y,\alpha_Y)\bigr)
        \leq\operatorname{TLB}_p^{G\times G}\bigl(
          (\mathcal X,\alpha_X),(\mathcal Y,\alpha_Y)\bigr).
    \]
    The computation is given in Appendix~\ref{pfGeightpointactions}.
\end{example}

The preceding example establishes positivity of both
$G\times G$--lower bounds by explicit computation. We now give a sufficient
criterion expressed through scalar profiles of the $G$--actions.
Lim and M\'emoli consider a related
question for the $G$--Gromov--Hausdorff distance
\cite[Remark~3.3(4)]{LimMem26}.

Let $G$ be a topological group and let $\mathcal X=(X,d_X,\mu_X)$ be a
compact mm-space with a continuous, measure-preserving action $\alpha$ of
$G$. The action need not be isometric. For $p\in[1,\infty]$, define the
\emph{scalar profile} $\rho_{\alpha,p}:G\to[0,\infty)$ of $\alpha$ by
\[
    \rho_{\alpha,p}(g)
    :=\norm{d_X\circ(\operatorname{id}_X\times\alpha(g,\cdot))-d_X}_{L^p(\mu_X^{\otimes2})},
    \qquad g\in G.
\]
This measures how much pairwise distances change when $g$ acts on the
second point alone.

Now let $\alpha_1,\alpha_2$ be two such actions on $\mathcal X$.
Their \emph{profile lower bound} is
\[
    \operatorname{PLB}_p^G(\alpha_1,\alpha_2)
    :=\frac14\sup_{g\in G}
      |\rho_{\alpha_1,p}(g)-\rho_{\alpha_2,p}(g)|.
\]
\Needspace{12\baselineskip}
\begin{prop}\label{propSameSpaceActions}
For every $p\in[1,\infty]$, the two actions satisfy
\begin{equation}\label{eq:same-space-action-lower}
    \operatorname{PLB}_p^G(\alpha_1,\alpha_2)
    \leq\min\!\left\{\operatorname{SLB}_p^{G\times G},
                      \operatorname{TLB}_p^{G\times G}\right\},
\end{equation}
where both bounds on the right are evaluated between
$(\mathcal X,\alpha_1)$ and $(\mathcal X,\alpha_2)$.
\end{prop}
The proof is given in Appendix~\ref{pfSameSpaceActions}.

For each $p\in[1,\infty]$, both $G\times G$--lower bounds between
$(\mathcal X,\alpha_1)$ and $(\mathcal X,\alpha_2)$ are strictly positive if
$\rho_{\alpha_1,p}(g)\ne\rho_{\alpha_2,p}(g)$ for some $g\in G$,
although the standard GW distance between the underlying mm-spaces is zero.

\begin{rem}[Illustration and limitations of the profile criterion]
\label{remSameSpaceActionProfiles}
\leavevmode
\begin{enumerate}
\item[(a)] \textit{Detection for every $p$.}
Returning to Example~\ref{exdifferentactions}, consider the two-point
mm-space with distance one and uniform probability measure, equipped
respectively with the trivial and flip $C_2$--actions. Observe that $d_X\circ(\operatorname{id}_X\times\alpha_{\mathrm{triv}}(a,\cdot))-d_X=0$ and $|d_X\circ(\operatorname{id}_X\times\alpha_{\mathrm{flip}}(a,\cdot))-d_X|=1$ on $X\times X$.
Consequently, for every $p\in[1,\infty]$,
\[
    \rho_{\alpha_{\mathrm{triv}},p}(a)=0,
    \qquad
    \rho_{\alpha_{\mathrm{flip}},p}(a)=1.
\]
Thus $\operatorname{PLB}_p^{C_2}(\alpha_{\mathrm{triv}},\alpha_{\mathrm{flip}})=1/4$.
Proposition~\ref{propSameSpaceActions} therefore supplies the lower bound
$1/4$ for both $C_2\times C_2$--lower bounds and hence gives
\[
    \frac14
    \leq d_{\mathrm{GW},p}^{C_2}
    \bigl((\mathcal X,\alpha_{\mathrm{triv}}),
          (\mathcal X,\alpha_{\mathrm{flip}})\bigr)
    =2^{-1-1/p},
\]
where the exact value was established in Example~\ref{exdifferentactions}.
Thus, the lower bound obtained from the two scalar profiles distinguishes these $C_2$--actions for every
$p$, although the underlying mm-spaces coincide and their standard GW
distance is zero. This parallels the action-displacement comparison in
Lim and M\'emoli~\cite[Remark~3.3(4)]{LimMem26}, which distinguishes
antipodal and trivial actions on the same sphere.

\item[(b)] \textit{Loss of information for every $p$.}
The profile criterion is sufficient, but not necessary, for both
$G\times G$--lower bounds to be strictly positive. Identify the two copies
of the eight-point space in Example~\ref{exGeightpointactions}.
The functions $|d_X(x,\alpha_X(a,x'))-d_X(x,x')|$ and
$|d_X(x,\alpha_Y(a,x'))-d_X(x,x')|$ are each equal to one on eight
ordered pairs $(x,x')\in X\times X$, two on eight ordered pairs, and zero
on the remaining forty-eight. The table in Appendix~\ref{pfGeightpointactions}
lists the pairs for each function and each value.
Each pair has probability $1/64$. Consequently, for every
$p\in[1,\infty]$,
\[
    \rho_{\alpha_X,p}(a)=\rho_{\alpha_Y,p}(a)=
    \begin{cases}
        \left(\dfrac{1+2^p}{8}\right)^{1/p},&1\leq p<\infty,\\
        2,&p=\infty.
    \end{cases}
\]
Both profiles also vanish at the identity, and hence, for every
$p\in[1,\infty]$,
\[
    \operatorname{PLB}_p^{C_2}(\alpha_X,\alpha_Y)=0.
\]
Nevertheless, Example~\ref{exGeightpointactions} gives, for every
$p\in[1,\infty]$,
\[
    0<\frac12\left(\frac1{32}\right)^{1/p}
    \leq\operatorname{SLB}_p^{C_2\times C_2}\bigl(
      (\mathcal X,\alpha_X),(\mathcal Y,\alpha_Y)\bigr)
    \leq\operatorname{TLB}_p^{C_2\times C_2}\bigl(
      (\mathcal X,\alpha_X),(\mathcal Y,\alpha_Y)\bigr).
\]
Thus a vanishing lower bound obtained from the two scalar profiles does
not imply that either stronger lower bound, or the $C_2$--Equivariant GW
distance, vanishes. The two functions above take each value on the same number of
ordered pairs, so their $L^p$--norms agree for every $p\in[1,\infty]$.

\end{enumerate}
\end{rem}
\par

\noindent\textbf{Remark ($G$--Sturm distance).}
An ambient-space counterpart of the distance studied in this section is
suggested by Sturm's $L^p$--transportation distance~\cite[Section~2.2]{Stu23}
and the common-ambient-space formulation of the $G$--Gromov--Hausdorff
distance in~\cite[Proposition~3.2]{LimMem26}.
For $p\in[1,\infty]$ and
$(\mathcal X,\alpha_X),(\mathcal Y,\alpha_Y)\in\mathcal M_p^G$, with
$\mathcal X=(X,d_X,\mu_X)$ and $\mathcal Y=(Y,d_Y,\mu_Y)$, define
\[
\begin{aligned}
    &d_{\mathrm{St},p}^{G}
      \bigl((\mathcal X,\alpha_X),(\mathcal Y,\alpha_Y)\bigr)
:=\inf_{Z,\iota_X,\iota_Y}
      d_{\mathrm W,p}^{Z,G}
      \bigl((\iota_X)_{\#}\mu_X,(\iota_Y)_{\#}\mu_Y\bigr),
\end{aligned}
\]
where the infimum ranges over Polish metric spaces $(Z,d_Z)$ carrying a
continuous $G$--action $\alpha_Z$ and $G$--equivariant isometric embeddings
$\iota_X:X\to Z$, $\iota_Y:Y\to Z$.
The inner distance is the invariant Wasserstein distance from
Section~\ref{subsecequivariantOT}; at $p=\infty$ it uses the essential
supremum. The ambient action is not required to be isometric, so this
definition accommodates general continuous actions. Requiring an
isometric ambient action, as in the cited $G$--GH construction, would
force the actions on $X$ and $Y$ to be isometric as well.

The $G$--Sturm distance is an upper bound for the $G$--Equivariant GW
distance: $d_{\mathrm{GW},p}^G\leq d_{\mathrm{St},p}^G$ for every
$p\in[1,\infty]$. This follows from $G$--equivariant lifting
(Lemma~\ref{lemlifting}), the triangle inequality in the common ambient
space, and Minkowski's inequality; at $p=\infty$, the same argument uses
essential suprema. For trivial $G$, the two constructions reduce to the
standard GW distance and Sturm's transportation distance, respectively.
They do not coincide in general for $p<\infty$, already in this trivial-group
case~\cite[Remarks~5.14 and~5.17]{Mem11}; the nonequivariant versions do
coincide at $p=\infty$~\cite[Theorem~5.1(g)]{Mem11}.
A study of the metric, geometric, and topological properties of this
ambient-space construction would be natural, but lies outside the scope
of the present paper, which focuses on the coupling-distortion distance
$d_{\mathrm{GW},p}^G$.
\par

\section{Finite formulations and numerical experiments}

We give finite formulations of the $G$--Equivariant GW
distance and its lower bounds, describe a numerical method, and present
experiments on planar curves.

\subsection{\texorpdfstring{Finite groups and the matrix formulation of $G$--equivariant GW}{Finite groups and the matrix formulation of G-equivariant GW}}
\label{subsecfiniteaveraging}\label{subsecfiniteGGW}

For the finite formulations below, let $G$ be a finite group, fix
$p\in[1,\infty]$, and let $(\mathcal X,\alpha_X)$ and
$(\mathcal Y,\alpha_Y)$ be finite $G$--mm-spaces. The actions need not
be isometric. Write $X=\{1,\ldots,m\}$ and $Y=\{1,\ldots,n\}$, with
mass vectors $a:=(\mu_X(\{i\}))_{i=1}^m$ and $b:=(\mu_Y(\{j\}))_{j=1}^n$.
A coupling of $\mu_X$ and $\mu_Y$ is identified with its mass matrix in
\[
    \mathcal U(a,b)
    :=\left\{\mu\in[0,\infty)^{m\times n}:
       \sum_{j=1}^n\mu_{i,j}=a_i\ \text{for all }i\in X,\quad
       \sum_{i=1}^m\mu_{i,j}=b_j\ \text{for all }j\in Y\right\}.
\]
The polytope of $G$--invariant couplings is
\[
    \mathcal U^G(a,b)
    :=\left\{\mu\in\mathcal U(a,b):
       \mu_{i,j}=\mu_{\alpha_X(g,i),\,\alpha_Y(g,j)}
       \ \text{for all }g\in G,\ i\in X,\ j\in Y\right\}.
\]
For any $M\in\mathbb R^{m\times n}$, Haar averaging takes the matrix form
\[
    [\av^G(M)]_{i,j}
    =\frac1{|G|}\sum_{g\in G}M_{\alpha_X(g,i),\,\alpha_Y(g,j)},
    \qquad i\in X,\ j\in Y.
\]
By Lemma~\ref{lemHaaraveragecouplings},
$\av^G(\mathcal U(a,b))=\mathcal U^G(a,b)$.

We use normalized $\ell^p$--norms on finite sets $S$: for $p<\infty$,
$\norm{f}_{\ell^p(S)}=(|S|^{-1}\sum_{s\in S}|f(s)|^p)^{1/p}$,
and $\norm{f}_{\ell^\infty(S)}=\max_{s\in S}|f(s)|$.
For finite $G$, Haar probability is uniform. Thus the averaged distortion
cost in Corollary~\ref{cor:compact-haar-ggw} has the following entries:
for $i,k\in X$, $j,\ell\in Y$, and $1\leq p<\infty$,
\[
    \Delta_{\mathcal X,\mathcal Y,p}^G\bigl((i,j),(k,\ell)\bigr)
    =\left(\frac{1}{|G|^2}\sum_{g,g'\in G}
      \left|d_X\bigl(\alpha_X(g,i),\alpha_X(g',k)\bigr)
           -d_Y\bigl(\alpha_Y(g,j),\alpha_Y(g',\ell)\bigr)\right|^p
      \right)^{1/p}.
\]
For $p=\infty$, take the maximum of the same absolute difference over
$(g,g')\in G\times G$.

With these cost entries, the distance is
\[
    d_{\mathrm{GW},p}^G\bigl(
      (\mathcal X,\alpha_X),(\mathcal Y,\alpha_Y)\bigr)
    =\frac12\min_{\mu\in\mathcal U(a,b)}
      \norm{\Delta_{\mathcal X,\mathcal Y,p}^G}_{L^p(\mu\otimes\mu)}.
\]
If $\mu$ attains this minimum, then $\av^G(\mu)$ is an optimal
$G$--coupling. For $p<\infty$, the objective reads explicitly
\begin{equation}\label{eq:finite-ggw-objective}
    d_{\mathrm{GW},p}^G\bigl(
      (\mathcal X,\alpha_X),(\mathcal Y,\alpha_Y)\bigr)
    =\frac12\left(
      \min_{\mu\in\mathcal U(a,b)}
      \sum_{i,k=1}^m\sum_{j,\ell=1}^n
      \Delta_{\mathcal X,\mathcal Y,p}^G\bigl((i,j),(k,\ell)\bigr)^p
      \mu_{i,j}\mu_{k,\ell}\right)^{1/p}.
\end{equation}
\par

\subsection{Optimization problems for the lower bounds}
\label{subsecfiniteboundcomputations}

For $i,k\in X$ and $j,\ell\in Y$, set
$(a\otimes a)_{i,k}:=a_i a_k$ and
$(b\otimes b)_{j,\ell}:=b_j b_\ell$.
We write $\mathcal U(a\otimes a,b\otimes b)$ for the nonnegative
$m^2\times n^2$ matrices $\gamma=(\gamma_{(i,k),(j,\ell)})$, whose rows are
indexed by $(i,k)\in X\times X$ and columns by $(j,\ell)\in Y\times Y$,
satisfying
\[
\begin{aligned}
    \sum_{j,\ell=1}^n\gamma_{(i,k),(j,\ell)}
    &=a_i a_k &&\text{for every }i,k\in X,\\
    \sum_{i,k=1}^m\gamma_{(i,k),(j,\ell)}
    &=b_j b_\ell &&\text{for every }j,\ell\in Y.
\end{aligned}
\]

\begin{prop}\label{propfiniteG2lowerbounds}
For every $p\in[1,\infty]$, the following identities hold, with the second
valid for every $i\in X$ and $j\in Y$:
\[
\begin{aligned}
    \operatorname{SLB}_p^{G\times G}\bigl(
      (\mathcal X,\alpha_X),(\mathcal Y,\alpha_Y)\bigr)
    &=\frac12\min_{\gamma\in\mathcal U(a\otimes a,b\otimes b)}
      \norm{
      \Delta_{\mathcal X,\mathcal Y,p}^G
      }_{L^p(\gamma)},\\
    c_{\mathcal X,\mathcal Y,p}^G(i,j)
    &=\min_{\mu\in\mathcal U(a,b)}
      \norm{
      \norm{
      d_X\bigl(i,\alpha_X(\mathord\cdot,\mathord\cdot)\bigr)
      -d_Y\bigl(j,\alpha_Y(\mathord\cdot,\mathord\cdot)\bigr)}_{\ell^p(G)}
      }_{L^p(\mu)},\\
    \operatorname{TLB}_p^{G\times G}\bigl(
      (\mathcal X,\alpha_X),(\mathcal Y,\alpha_Y)\bigr)
    &=\frac12\min_{\nu\in\mathcal U(a,b)}
      \norm{
      \norm{c_{\mathcal X,\mathcal Y,p}^G
      \bigl(\alpha_X(\mathord\cdot,\mathord\cdot),\alpha_Y(\mathord\cdot,\mathord\cdot)\bigr)}_{\ell^p(G)}
      }_{L^p(\nu)}.
\end{aligned}
\]
\end{prop}
The proof follows the notation clarification below.

In each nested norm, the inner $\ell^p(G)$--norm is taken over a
common group variable $g$, acting simultaneously on the $X$-- and
$Y$--coordinates; the outer $L^p$--norm is taken over the pair of point
variables with respect to the indicated coupling.

\begin{proof}
Apply
Lemma~\ref{lemHaaraveragecouplings} directly to the three coupling
problems in the definitions: first with the $G\times G$--actions
$\alpha_X\times\alpha_X$ and $\alpha_Y\times\alpha_Y$ on $X\times X$ and
$Y\times Y$, respectively, and then with the diagonal $G$--action on $X\times Y$ for
the remaining two coupling problems. When $p=\infty$, replace the finite averages by
maxima; the same argument applies because normalized counting measure has
full support.
\end{proof}

For $p<\infty$, these identities become the following; the middle formula is
valid for every $i\in X$ and $j\in Y$:
\[
\begin{aligned}
    \operatorname{SLB}_p^{G\times G}\bigl(
      (\mathcal X,\alpha_X),(\mathcal Y,\alpha_Y)\bigr)
    &=\frac12\left(
      \min_{\gamma\in\mathcal U(a\otimes a,b\otimes b)}
      \sum_{i,k=1}^m\sum_{j,\ell=1}^n
      \Delta_{\mathcal X,\mathcal Y,p}^G\bigl((i,j),(k,\ell)\bigr)^p
      \gamma_{(i,k),(j,\ell)}\right)^{1/p},\\
    c_{\mathcal X,\mathcal Y,p}^G(i,j)^p
    &=\min_{\mu\in\mathcal U(a,b)}
      \frac1{|G|}\sum_{g\in G}\sum_{k=1}^m\sum_{\ell=1}^n
      \left|d_X\bigl(i,\alpha_X(g,k)\bigr)
      -d_Y\bigl(j,\alpha_Y(g,\ell)\bigr)\right|^p
      \mu_{k,\ell},\\
    \operatorname{TLB}_p^{G\times G}\bigl(
      (\mathcal X,\alpha_X),(\mathcal Y,\alpha_Y)\bigr)
    &=\frac12\left(
      \min_{\nu\in\mathcal U(a,b)}
      \frac1{|G|}\sum_{g\in G}\sum_{i=1}^m\sum_{j=1}^n
      c_{\mathcal X,\mathcal Y,p}^G
      \bigl(\alpha_X(g,i),\alpha_Y(g,j)\bigr)^p
      \nu_{i,j}\right)^{1/p}.
\end{aligned}
\]
For $p<\infty$, $\operatorname{SLB}_p^{G\times G}$ can be computed by
solving one linear transport problem on an $m^2\times n^2$ matrix, with $m^2n^2$
variables and $m^2+n^2$ marginal constraints. Direct construction of its
cost matrix takes $O(|G|^2m^2n^2)$ operations.
$\operatorname{TLB}_p^{G\times G}$ can be computed by solving the $m\times n$ transport problems defining $c_{\mathcal X,\mathcal Y,p}^G(i,j)$ and one outer transport problem, each on an
$m\times n$ matrix with $m\times n$ variables and $m+n$ marginal constraints.
Constructing all the cost matrices of these problems takes $O(|G|m^2n^2)$ operations;
the outer cost matrix takes a further $O(|G|mn)$ operations.

Orlin's uncapacitated minimum cost flow algorithm~\cite{Orl93} gives the
bounds on the total computation time
\[
\begin{aligned}
    \operatorname{SLB}_p^{G\times G}:\quad&
    O\!\Bigl(|G|^2m^2n^2+(m^2+n^2)\log(m^2+n^2)
    \cdot\bigl[m^2n^2+(m^2+n^2)\log(m^2+n^2)\bigr]\Bigr),\\
    \operatorname{TLB}_p^{G\times G}:\quad&
    O\!\Bigl(|G|m^2n^2+(mn+1)(m+n)\log(m+n)
    \cdot\bigl[mn+(m+n)\log(m+n)\bigr]\Bigr).
\end{aligned}
\]
These bounds include cost construction. The distance matrices and $G$--action
permutations are given, and arithmetic operations, comparisons, and
evaluations of $t\mapsto |t|^p$
are counted at unit cost; these are not bit-complexity bounds.
If $m=n$ and both measures are uniform, each transport problem reduces to
an assignment problem. A cubic assignment algorithm~\cite{Tom71} gives
the simpler total bounds $O(|G|^2m^4+m^6)$ for
$\operatorname{SLB}_p^{G\times G}$ and $O(|G|m^4+m^5)$ for
$\operatorname{TLB}_p^{G\times G}$.

\subsection{A numerical scheme for $G$--Equivariant GW at $p=2$}
\label{subsecnumericalscheme}

We now set $p=2$. Let
\[
    D_X:=\bigl(d_X(i,k)\bigr)_{1\leq i,k\leq m},
    \qquad
    D_Y:=\bigl(d_Y(j,\ell)\bigr)_{1\leq j,\ell\leq n},
\]
and let $\odot$ denote entrywise multiplication. Let
$\mathbf1_m\in\mathbb R^m$ and $\mathbf1_n\in\mathbb R^n$ be vectors with
all entries equal to $1$. For $\mu\in\mathcal U(a,b)$, define
\[
    Q^G(\mu):=
    \sum_{i,k=1}^m\sum_{j,\ell=1}^n
    \Delta_{\mathcal X,\mathcal Y,2}^G\bigl((i,j),(k,\ell)\bigr)^2
    \mu_{i,j}\mu_{k,\ell}.
\]
No $G$--invariance constraint is imposed on $\mu$. Setting $p=2$
in~\eqref{eq:finite-ggw-objective} gives
\[
    d_{\mathrm{GW},2}^G\bigl(
      (\mathcal X,\alpha_X),(\mathcal Y,\alpha_Y)\bigr)
    =\frac12\min_{\mu\in\mathcal U(a,b)}Q^G(\mu)^{1/2}.
\]

The averaging operator is self-adjoint with respect
to the Frobenius inner product. Using the matrix formula for squared loss
in \cite[Proposition~1]{PeyCutSol16} (see also
\cite[Section~3.4]{SchSchn13} for the expansion with permutation couplings) and the
symmetry of the cost under $(i,j)\leftrightarrow(k,\ell)$, differentiation gives
\[
    \frac12\nabla Q^G(\mu)=\av^G\left(
      \bigl((D_X\odot D_X)a\bigr)\mathbf1_n^\top
      +\mathbf1_m\bigl((D_Y\odot D_Y)b\bigr)^\top
      -2D_X\av^G(\mu)D_Y^\top
      \right).
\]
After the first two terms have been precomputed, the right-hand side costs
$O(m^2n+mn^2+|G|mn)$ operations when the two averages are evaluated
directly.

We minimize $Q^G$ over $\mathcal U(a,b)$ by the Frank--Wolfe
conditional-gradient method \cite{FraWol56}. From the current coupling
$\mu$, each iteration solves a linear transport problem exactly to obtain
$\widehat\mu$, then minimizes
$Q^G\bigl((1-\lambda)\mu+\lambda\widehat\mu\bigr)$ over
$\lambda\in[0,1]$. If $m=n$ and both marginals are uniform, as in the
experiments below, the linear transport problem reduces to linear
assignment. We write $\langle A,B\rangle_F:=\sum_{i,j}A_{i,j}B_{i,j}$.

\begin{algorithm}[H]
\small
\caption{Frank--Wolfe iteration for $G$--Equivariant GW at $p=2$}
\label{algfiniteGGW}
\begin{algorithmic}[1]
\Require $D_X,D_Y,a,b,G,\alpha_X,\alpha_Y$,
         $\mu^{(0)}\in\mathcal U(a,b)$, iteration limit $T\geq1$,
         gap tolerance $\tau\geq0$, and step tolerance $\varepsilon_{\mathrm{step}}\geq0$
\State $\mu\gets\mu^{(0)}$
\For{$t=0,\ldots,T-1$}
    \State $C\gets\nabla Q^G(\mu)$
    \State $\widehat\mu\in\operatorname*{argmin}_{\nu\in\mathcal U(a,b)}
        \langle C,\nu\rangle_F$
    \If{$\langle C,\mu-\widehat\mu\rangle_F\leq\tau$}
        \State \textbf{break}
    \EndIf
    \State choose
           $\lambda\in\operatorname*{argmin}_{s\in[0,1]}
           Q^G\bigl(\mu+s(\widehat\mu-\mu)\bigr)$
    \If{$\lambda\leq\varepsilon_{\mathrm{step}}$}
        \State \textbf{break}
    \EndIf
    \State $\mu\gets\mu+\lambda(\widehat\mu-\mu)$
\EndFor
\State \Return $\mu$ and $\frac12Q^G(\mu)^{1/2}$
\end{algorithmic}
\end{algorithm}

The line search minimizes a quadratic polynomial on $[0,1]$.
In the experiments, we use $T=45$, $\tau=10^{-10}$, and $\varepsilon_{\mathrm{step}}=10^{-14}$.
We run Algorithm~\ref{algfiniteGGW} from each of the initial couplings
described in Section~\ref{subsecnumericalexperiments} and retain the result
with the smallest objective value. Every iterate belongs to $\mathcal U(a,b)$. By
Corollary~\ref{cor:compact-haar-ggw},
the returned value is an upper bound for
$d_{\mathrm{GW},2}^G\bigl(
(\mathcal X,\alpha_X),(\mathcal Y,\alpha_Y)\bigr)$. The line search makes the
objective values nonincreasing. Since the quadratic problem is generally
nonconvex, the scheme need not find a global minimizer.

\Needspace{11\baselineskip}
\subsection{\texorpdfstring{Numerical illustration on planar curves with different $C_2$--actions}{Numerical experiments on planar curves with different C2-actions}}
\label{subsecnumericalexperiments}
\label{subsubsecplanaractions}

\begin{figure}[H]
    \centering
    \includegraphics[width=\linewidth]{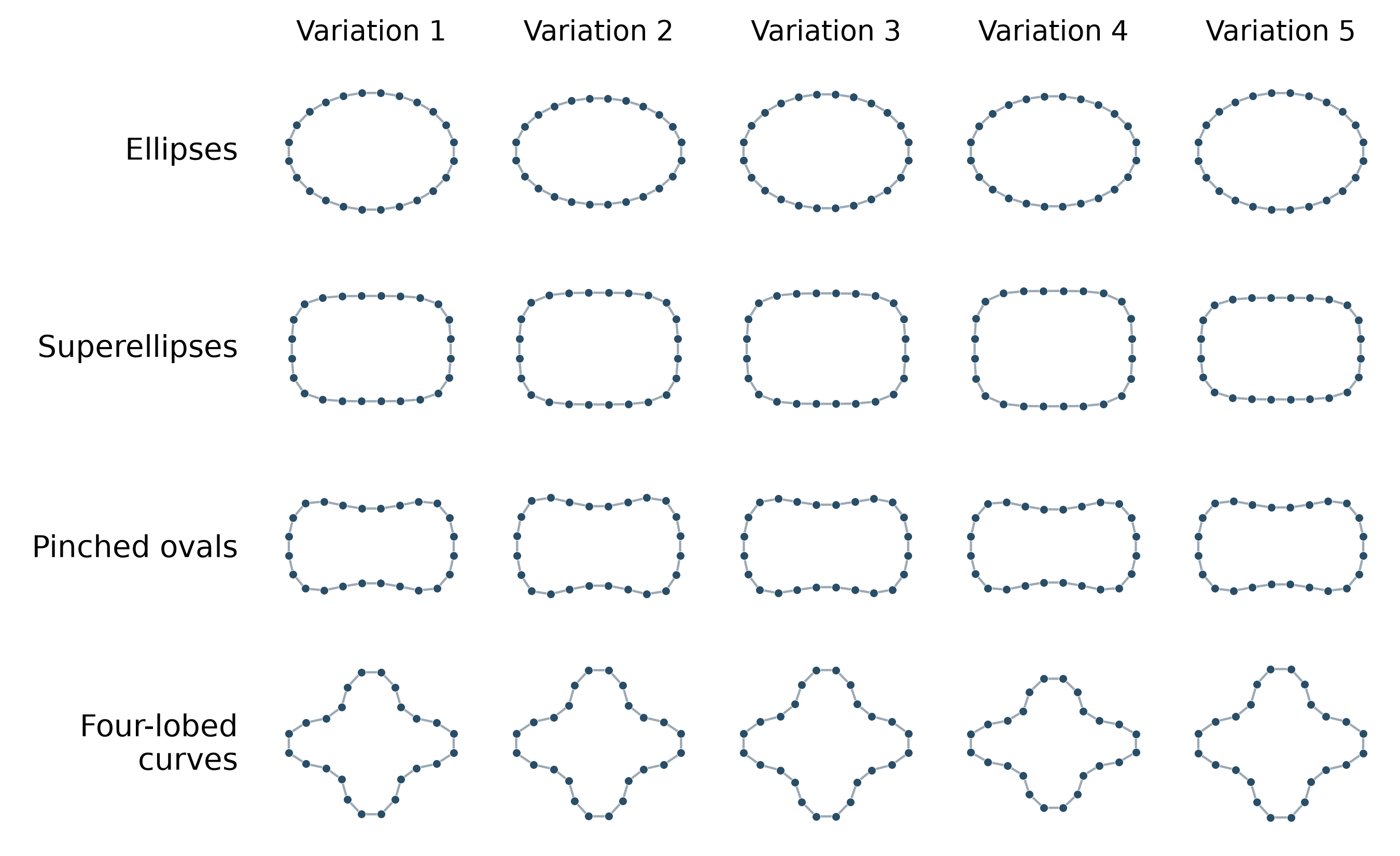}
    \caption{Twenty curves, grouped by family. Lines connect consecutive sample points around each curve.}
    \label{figplanarCtwosamples}
\end{figure}

\begin{figure}[H]
    \centering
    \includegraphics[width=0.95\linewidth]{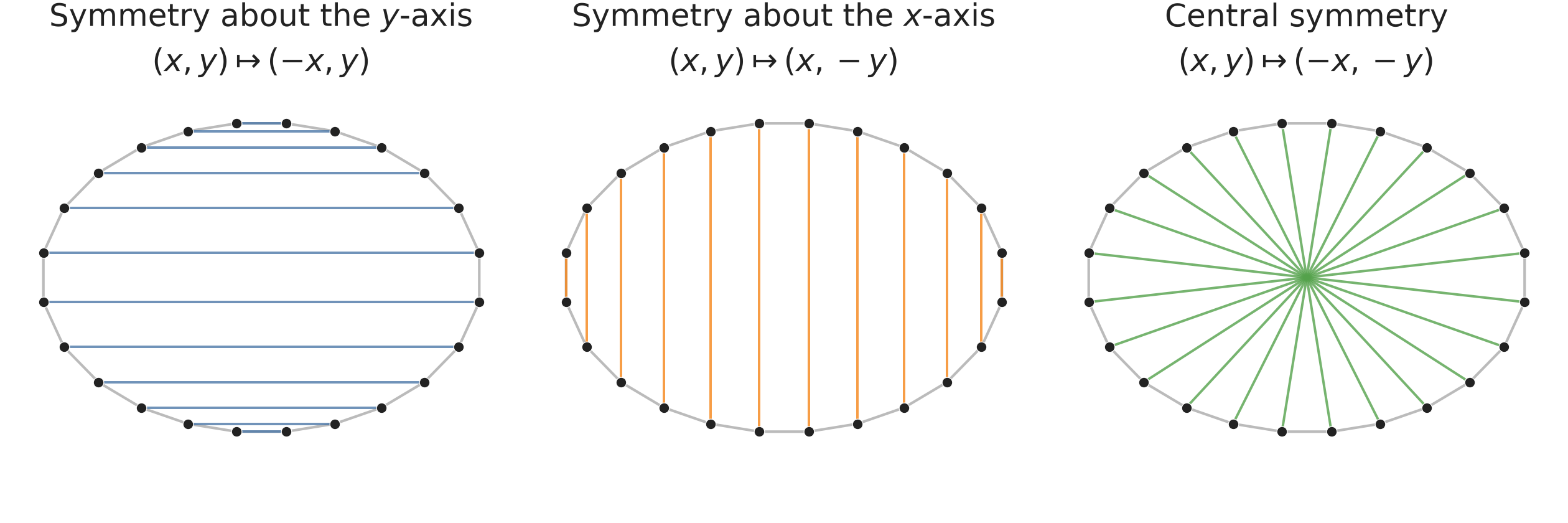}
    \caption{The three $C_2$--actions on one ellipse. Segments join
    paired points.}
    \label{figplanarCtwoactions}
\end{figure}

We use $G=C_2=\{e,a\}$ and $p=2$. The dataset has twenty planar curves: five
variants each of ellipses, superellipses, pinched ovals, and four-lobed
curves (Figure~\ref{figplanarCtwosamples}). Each curve has twenty-four
points, obtained by reflecting six samples in the first quadrant with
approximately equal spacing in arc length. We use uniform measures and
normalize the Euclidean distances on each curve by its largest pairwise
distance, so that its diameter is one. The generator $a$ acts by symmetry about
the $y$--axis, the $x$--axis, or the origin
(Figure~\ref{figplanarCtwoactions}). These $C_2$--actions are
isometric, and each curve's uniform measure is $C_2$--invariant.
The construction gives sixty $C_2$--mm-spaces.

\begingroup
\hypersetup{urlcolor=blue}
\noindent\textbf{Code and data availability.}
The code, synthetic data, saved results, and reproduction instructions for
this experiment are stored in snapshot \texttt{v1.0.0} at
\url{https://github.com/ndag/G-equiv-GW-numerics}.
\par
\endgroup

We compare all $\binom{60}{2}=1770$ pairs of distinct spaces. The five lower bounds
in Proposition~\ref{propGchainineq}, with the finite formulas in
Proposition~\ref{propfiniteG2lowerbounds}, use sorting for scalar Wasserstein
problems and exact linear assignment otherwise.
We compute feasible upper bounds for $C_2$--Equivariant GW using
Algorithm~\ref{algfiniteGGW} and the averaged-cost formulation in~\eqref{eq:finite-ggw-objective}.
Each linear subproblem is an ordinary
assignment between the twenty-four points of the two curves. We use twelve
initial couplings: a matching of sorted distance rows, the product coupling,
and ten random permutation couplings generated with seed $20260828$.
These initializations do not depend on the chosen $C_2$--actions. Each start uses
at most forty-five iterations with gap tolerance $10^{-10}$ and step
tolerance $10^{-14}$. We retain the smallest averaged-cost objective and
return the unaveraged coupling. Standard GW uses the standard distance cost
and the same initialization rule, independently of the Equivariant GW
computation. All reported GW values are feasible upper bounds.
In the saved run, the $C_2$--equivariant GW upper bounds violated the triangle
inequality by up to $0.0174$, and for 58 of the 1,770 pairs the standard GW
upper bound exceeded its equivariant counterpart by more than $10^{-10}$.

\begin{figure}[H]
    \centering
    \includegraphics[width=\linewidth]{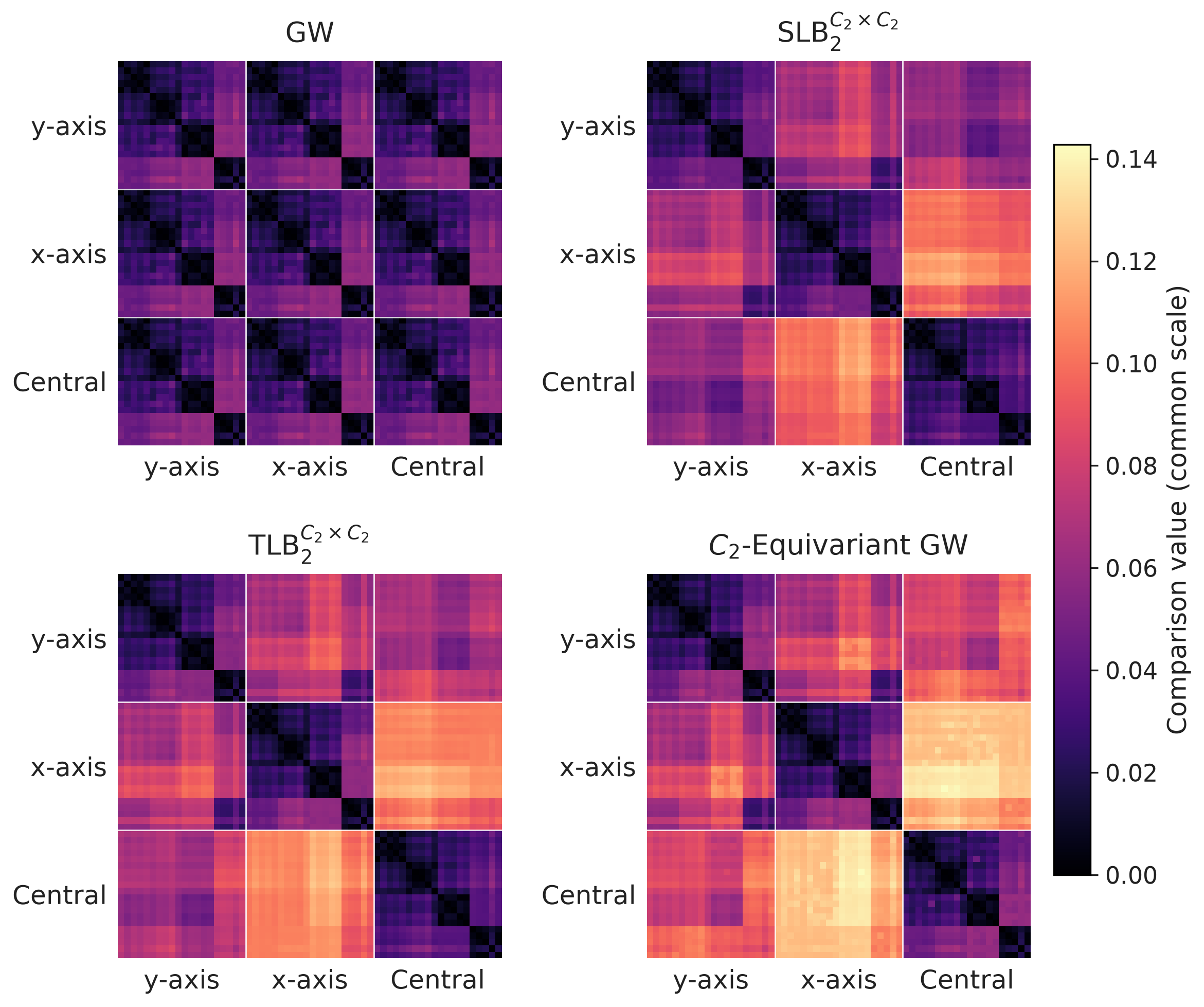}
    \caption{Pairwise comparisons on a common color scale. Each $C_2$--action
    block uses the same sequence of twenty curves. GW panels show
    upper bounds.}
    \label{figplanarCtwomatrices}
\end{figure}

\noindent\textbf{Quantitative findings.}
 Each of the sixty $C_2$--mm-spaces is used in turn as a query. For each query and each  of the three prescribed $C_2$--action  labels, we average the three smallest admissible dissimilarities to reference spaces with that label and predict the  label with the smallest mean. Exact
ties are resolved in the fixed order: symmetry about the $y$--axis, symmetry
about the $x$--axis, and central symmetry.  We report results under two exclusion protocols.  The first excludes all reference spaces based on the  same sampled curve as the  query, leaving nineteen  reference spaces per $C_2$--action  label. The second excludes all  reference spaces from the query's curve  family, leaving fifteen  reference spaces per  label.

Table~\ref*{tabplanarCtworesults} reports the resulting accuracies and the
lower/upper bracketing ratios.  For each of the five bounds
$\operatorname{FLB}_2^{C_2}$,
$\operatorname{SLB}_2^{C_2}$,
$\operatorname{TLB}_2^{C_2}$,
$\operatorname{SLB}_2^{C_2\times C_2}$, and
$\operatorname{TLB}_2^{C_2\times C_2}$,
let $L_{ij}$ be the value of that bound between spaces $i$ and $j$.
The reported ratio
is
\[
    \operatorname*{median}_{i<j}
    \frac{L_{ij}}{U_{ij}},
\]
where $U$ is the saved matrix of feasible upper bounds for $C_2$--Equivariant GW.

\begin{table}[H]
    \centering
    \small
    \setlength{\tabcolsep}{5pt}
    \begin{tabular}{@{}lccc@{}}
        \toprule
        Method
        & \shortstack{Same curve excluded\\accuracy}
        & \shortstack{Same family excluded\\accuracy}
        & \shortstack{Median\\$L/U$} \\
        \midrule
        GW feasible upper bound                   & $33.3\%$ & $33.3\%$ & -- \\
$\operatorname{FLB}_2^{C_2}$ & $33.3\%$ & $33.3\%$ & $0.250$ \\
$\operatorname{SLB}_2^{C_2}$ & $33.3\%$ & $33.3\%$ & $0.293$ \\
$\operatorname{TLB}_2^{C_2}$ & $33.3\%$ & $33.3\%$ & $0.341$ \\
$\operatorname{SLB}_2^{C_2\times C_2}$ & $100\%$ & $100\%$ & $0.815$ \\
$\operatorname{TLB}_2^{C_2\times C_2}$ & $100\%$ & $100\%$ & $0.885$ \\
        $C_2$--Equivariant GW feasible upper bound             & $100\%$  & $100\%$  & -- \\
        \bottomrule
    \end{tabular}
    \caption{ Classification accuracy under the  classification rule described above and lower/upper bracketing ratios for the
    saved planar $C_2$ run. The median ratios use all $1770$ unordered pairs.}
    \label{tabplanarCtworesults}
\end{table}

\begingroup
For each query and each class, we applied the classification rule above
separately to the $\operatorname{TLB}_2^{C_2\times C_2}$ lower bounds and
the $C_2$--Equivariant GW feasible upper bounds. The mean of the three
smallest entries is monotone in each entry, so the resulting scores bound
the corresponding class score computed from the exact distances. For all
sixty queries under both exclusion protocols, the correct class's upper
score lies below every competing class's lower score. The minimum
difference between a competing class's lower score and the correct class's
upper score is approximately $0.02099$ when the same curve is excluded and
$0.01211$ when the same family is excluded. We used an absolute tolerance
of $10^{-10}$ for the pairwise lower/upper comparisons and required each
score difference to exceed this tolerance. These checks give numerical
certificates of correct classification using the exact distances for all
sixty queries under both protocols.
\par
\endgroup

Each of the three $C_2$--action labels occurs twenty times, so always
predicting the same label gives an accuracy of $1/3$. Under this rule on the saved run, the GW
matrix of upper bounds and the three $C_2$ lower-bound matrices attain this
baseline under both exclusion protocols. This is expected: standard GW ignores
the $C_2$--action, while Proposition~\ref*{propGchainineq}(a) shows that, for
isometric $C_2$--actions, the $C_2$ bounds reduce to their classical counterparts and
therefore depend only on the underlying mm-spaces. By contrast, both
$C_2\times C_2$ bounds and the $C_2$--Equivariant GW matrix of upper bounds classify all
sixty queries correctly under both protocols.

Separately, the median lower/upper bracketing ratios for the three $C_2$ bounds range from $0.250$ to $0.341$, whereas the $C_2\times C_2$ ratios rise to $0.815$ and $0.885$. Equivalently, for the latter two bounds the normalized bracket widths $(U-L)/U$ have medians $18.5\%$ and $11.5\%$. These are lower/upper bracket widths, not Frank--Wolfe optimality gaps.

\begin{figure}[H]
    \centering
    \includegraphics[width=\linewidth]{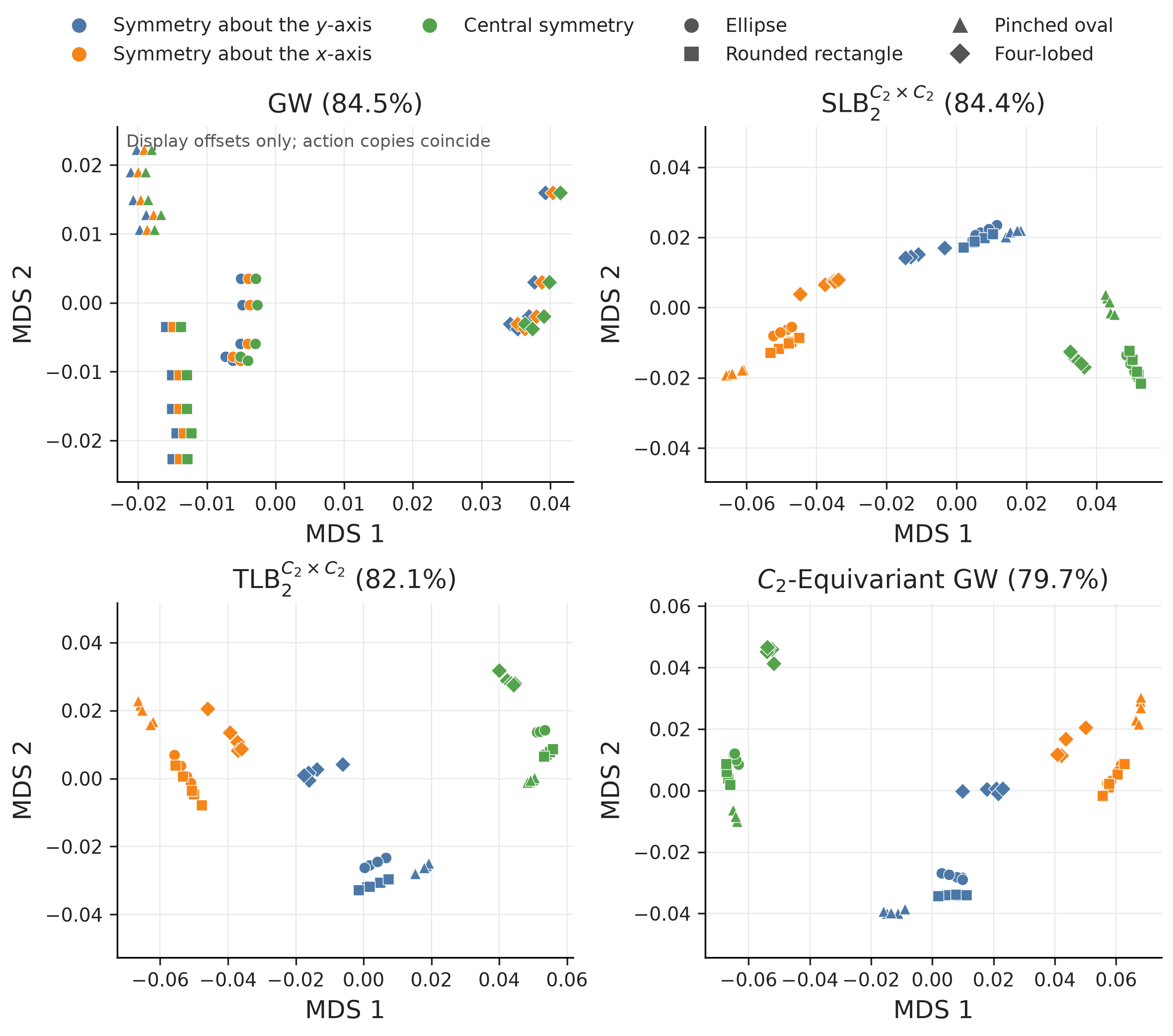}
    \stepcounter{footnote}
    \caption[Classical MDS of the matrices in Figure~\ref{figplanarCtwomatrices}.]{Classical MDS of the matrices in
    Figure~\ref{figplanarCtwomatrices}. Colors indicate the $C_2$--action,
    and markers indicate the curve family. The percentages give the positive
    inertia\hyperlink{mds-positive-inertia-note}{\protect\footnotemark[\value{footnote}]}
    represented by the first two coordinates. For GW, the
    three copies of each curve, one for each $C_2$--action, have identical coordinates; the small
    horizontal offsets only make all three colors visible.}
    \label{figplanarCtwomds}
\end{figure}

\begin{figure}[H]
    \centering
    \includegraphics[width=\linewidth]{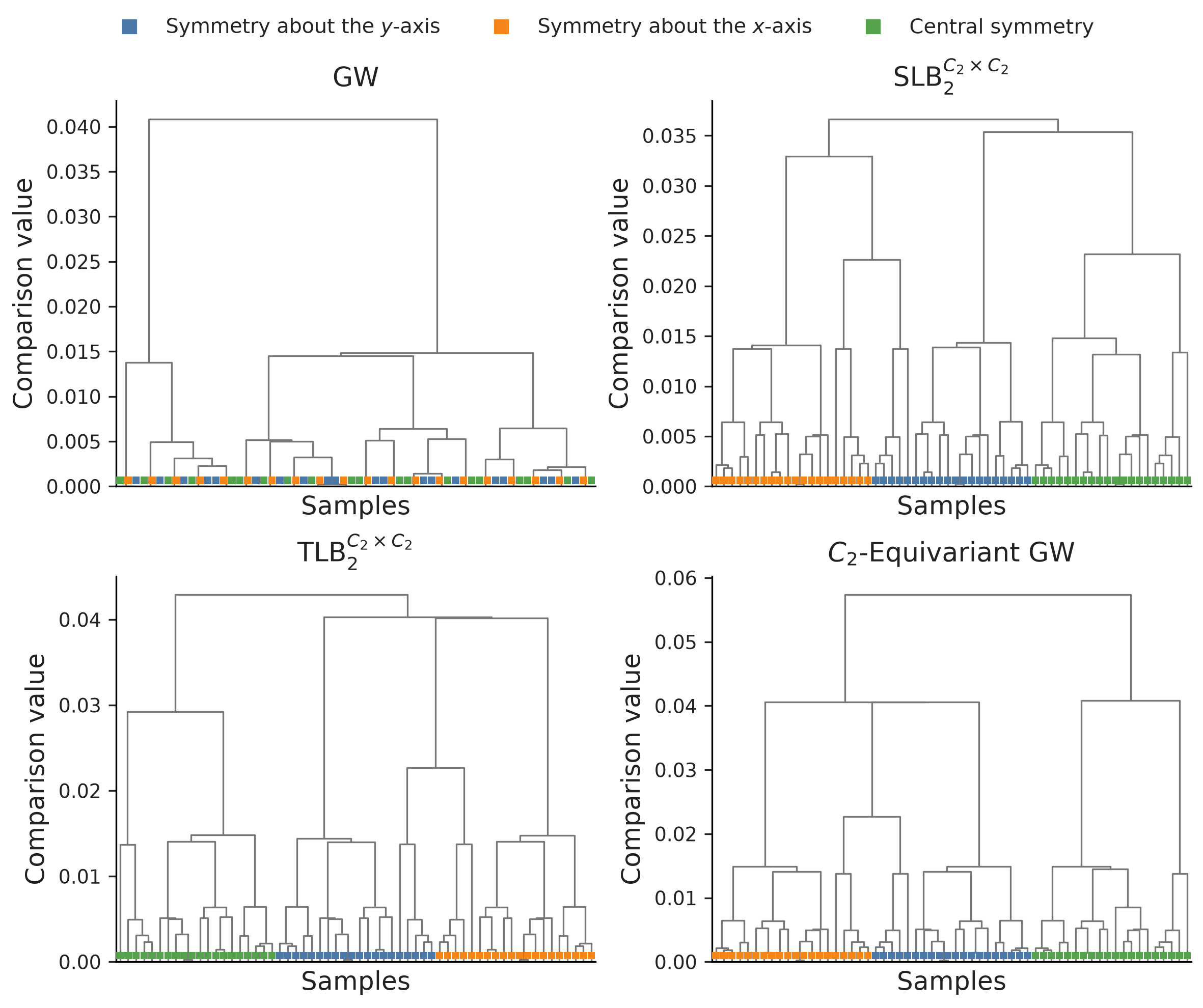}
    \caption{Single-linkage dendrograms for the same four matrices. The
    colored strip records the $C_2$--action at each leaf; the leaves are
    arranged only to improve readability. The two lower bounds are computed
    exactly, whereas the GW values are numerically computed feasible upper
    bounds.}
    \label{figplanarCtwodendrograms}
\end{figure}

Figures~\ref{figplanarCtwomds} and~\ref{figplanarCtwodendrograms} show
two-dimensional classical multidimensional scaling (MDS) embeddings
\cite{Tor52} and single-linkage dendrograms for these four matrices.

\begingroup
\footnotetext[\value{footnote}]{\hypertarget{mds-positive-inertia-note}{}Positive
inertia is the sum of the positive eigenvalues of the doubly centered
squared-distance matrix. Let $\lambda_1\ge\lambda_2\ge\cdots$ be these
eigenvalues, and set $\lambda_j^+=\max\{\lambda_j,0\}$. The reported percentage is
$100(\lambda_1^++\lambda_2^+)/\sum_j\lambda_j^+$.
The reported percentage measures the share of positive inertia captured by the
two-dimensional display; the percentage calculation excludes negative
eigenvalues and does not measure percentage accuracy of the original distances. See \cite{CoxCox01,MarKenBib79}.}
\endgroup

Finally, the MDS plots and single-linkage dendrograms are descriptive. Across
the four displayed matrices, the first two MDS coordinates represent between
$79.7\%$ and $84.5\%$ of the positive inertia, a statistic that does not
account for negative eigenvalues or embedding stress.

\clearpage
\phantomsection
\addcontentsline{toc}{section}{References}
\newcommand{\etalchar}[1]{$^{#1}$}
\providecommand{\bysame}{\leavevmode\hbox to3em{\hrulefill}\thinspace}
\providecommand{\MR}{\relax\ifhmode\unskip\space\fi MR }
\providecommand{\MRhref}[2]{%
  \href{http://www.ams.org/mathscinet-getitem?mr=#1}{#2}
}
\providecommand{\href}[2]{#2}

\clearpage
\appendix

\section{Appendix}

\subsection{\texorpdfstring{$G$--Equivariant disintegration theorem, lifting lemma, and $G$--Invariant gluing lemma}{G-Equivariant disintegration theorem, lifting lemma, and G-Invariant gluing lemma}}
\label{pflemgluing}

The following lemma is an equivariant version of the disintegration theorem;
see \cite[Theorem~14.D.10]{BacBlaKar24} and
\cite[proof of Lemma~7.6, pp.~209--210]{Vil03} for the standard result.

\begin{lem}[$G$--Equivariant disintegration theorem]\label{lemdisintegration}
Let $X$ be a Polish space and $Y$ a standard Borel space,
equipped with actions $\alpha_X,\alpha_Y$ of $G$ such that, for every fixed
$g\in G$, the maps $\alpha_X(g,\cdot)$ and $\alpha_Y(g,\cdot)$ are Borel
automorphisms. As in Lemma~\ref{lemlifting}, this is a local relaxation of
the continuous-action convention; only fixed-$g$ measurability is assumed. Let
$\mu_{XY}\in\mathcal P(X\times Y)$ be invariant under the diagonal $G$--action,
and suppose that its marginal on $Y$ is $\mu_Y$. Then there exists a
Borel map $\mu_{X|Y}\colon Y\to\mathcal P(X)$, unique
$\mu_Y$--almost everywhere, such that
\[
    \mu_{XY}(dx\times dy)
    =
    \mu_{X|Y}(y,dx)\,\mu_Y(dy).
\]
Moreover, for every fixed $g\in G$, there exists a measurable set
$N_g\subseteq Y$, possibly depending on $g$, with $\mu_Y(N_g)=0$ such that
\[
    \mu_{X|Y}(\alpha_Y(g,y),\cdot)
    =
    (\alpha_X(g,\cdot))_{\#}\mu_{X|Y}(y,\cdot)
    \quad\text{for every $y\in Y\setminus N_g$}.
\]
\end{lem}
\begin{proof}
The disintegration theorem gives $\mu_{X|Y}$, uniquely up to a
$\mu_Y$--null set; see \cite[proof of Lemma~7.6, pp.~209--210]{Vil03} and
\cite[Theorem~14.D.10]{BacBlaKar24}.

For fixed $g$, the map
\[
    y\longmapsto
    (\alpha_X(g,\cdot))_{\#}
    \mu_{X|Y}(\alpha_Y(g^{-1},y),\cdot)
\]
is Borel: for every Borel $A\subseteq X$, its evaluation
on $A$ is the Borel function
\[
    y\longmapsto
    \mu_{X|Y}\bigl(\alpha_Y(g^{-1},y),\alpha_X(g^{-1},A)\bigr).
\]
Thus it is a Borel probability kernel. It
also gives a disintegration of $\mu_{XY}$ over $\mu_Y$, because $\mu_{XY}$ and
$\mu_Y$ are $G$--invariant. Uniqueness in the disintegration theorem gives
\[
    (\alpha_X(g,\cdot))_{\#}
    \mu_{X|Y}(\alpha_Y(g^{-1},y),\cdot)
    =\mu_{X|Y}(y,\cdot)
\]
for $\mu_Y$--almost every $y$.
Replacing $y$ by $\alpha_Y(g,y)$ and using the
$G$--invariance of $\mu_Y$ gives the asserted identity outside a null set
possibly depending on $g$.
\end{proof}

\begin{proof}[Proof of Lemma~\ref{lemlifting}]
$G$--equivariance of $f_X,f_Y$ and
$G$--invariance of $\mu_X,\mu_Y$ imply that the
graph measures
\[
    (\operatorname{id}_X,f_X)_{\#}\mu_X,
    \qquad
    (\operatorname{id}_Y,f_Y)_{\#}\mu_Y
\]
are invariant under the diagonal $G$--actions
on $X\times Z$ and $Y\times T$, respectively.
Apply Lemma~\ref{lemdisintegration} to obtain Borel
probability kernels $\mu_{X|Z}$ and $\mu_{Y|T}$. The graphs of $f_X,f_Y$
are measurable because the target spaces are %
standard Borel: their diagonals are measurable and
$f_X,f_Y$ are Borel maps. Since each
graph measure gives its graph mass one, disintegration shows that the
conditional measures are concentrated on the corresponding fibers. Thus
\[
\begin{aligned}
    (f_X)_{\#}\mu_{X|Z}(z,\cdot)&=\delta_z
    &&\text{for $(f_X)_{\#}\mu_X$--almost every $z$},\\
    (f_Y)_{\#}\mu_{Y|T}(t,\cdot)&=\delta_t
    &&\text{for $(f_Y)_{\#}\mu_Y$--almost every $t$}.
\end{aligned}
\]
Define the probability measure
\[
    \mu_\nu(dx\times dy)
    :=\int_{Z\times T}
      \mu_{X|Z}(z,dx)\mu_{Y|T}(t,dy)\,\nu(dz\times dt).
\]
For Borel sets $A\subseteq X$ and $B\subseteq Y$, the marginals of $\nu$
and the disintegration identities give
\[
\begin{aligned}
    \mu_\nu(A\times Y)
    &=\int_Z\mu_{X|Z}(z,A)\,(f_X)_{\#}\mu_X(dz)=\mu_X(A),\\
    \mu_\nu(X\times B)
    &=\int_T\mu_{Y|T}(t,B)\,(f_Y)_{\#}\mu_Y(dt)=\mu_Y(B).
\end{aligned}
\]
For Borel sets $C\subseteq Z$ and $D\subseteq T$, the fiber identities
and the marginal conditions on $\nu$ give
\[
\begin{aligned}
    \bigl((f_X,f_Y)_{\#}\mu_\nu\bigr)(C\times D)
    &=\int_{Z\times T}
      \mu_{X|Z}\bigl(z,f_X^{-1}(C)\bigr)
      \mu_{Y|T}\bigl(t,f_Y^{-1}(D)\bigr)\,\nu(dz\times dt)\\
    &=\int_{Z\times T}\mathbf 1_C(z)\mathbf 1_D(t)\,\nu(dz\times dt)\\
    &=\nu(C\times D).
\end{aligned}
\]
Thus $(f_X,f_Y)_{\#}\mu_\nu=\nu$.

Now fix $g\in G$. Lemma~\ref{lemdisintegration} gives
\[
    (\alpha_X(g,\cdot))_{\#}\mu_{X|Z}(z,\cdot)
    =\mu_{X|Z}(\alpha_Z(g,z),\cdot),
    \qquad
    (\alpha_Y(g,\cdot))_{\#}\mu_{Y|T}(t,\cdot)
    =\mu_{Y|T}(\alpha_T(g,t),\cdot)
\]
outside measurable sets $N_{X,g}\subseteq Z$ and $N_{Y,g}\subseteq T$
that are null for $(f_X)_{\#}\mu_X$ and $(f_Y)_{\#}\mu_Y$, respectively.
Hence
\[
    \nu\bigl((N_{X,g}\times T)\cup(Z\times N_{Y,g})\bigr)=0.
\]
For Borel $A\subseteq X$ and $B\subseteq Y$, it follows that
\[
\begin{aligned}
    \bigl((\alpha_{X\times Y}(g,\cdot))_{\#}\mu_\nu\bigr)(A\times B)
    &=\int_{Z\times T}
      \mu_{X|Z}(\alpha_Z(g,z),A)
      \mu_{Y|T}(\alpha_T(g,t),B)\,\nu(dz\times dt)\\
    &=\int_{Z\times T}
      \mu_{X|Z}(z,A)\mu_{Y|T}(t,B)\,\nu(dz\times dt)\\
    &=\mu_\nu(A\times B),
\end{aligned}
\]
where the second equality uses $G$--invariance of $\nu$.
Equality on Borel rectangles proves invariance of
$\mu_\nu$ under this fixed map
$\alpha_{X\times Y}(g,\cdot)$. Since $g$ was arbitrary,
$\mu_\nu\in\mathcal C^G(\mu_X,\mu_Y)$.
The exceptional sets may depend on $g$; no common conull set for all
$g\in G$ is asserted or needed.
\end{proof}

\begin{proof}[Proof of Lemma~\ref{lemgluing}]
Apply Lemma~\ref{lemlifting} to the Polish spaces $X\times Y$ and
$Y\times Z$, with their diagonal $G$--actions and invariant probabilities
$\mu_{XY}$ and $\mu_{YZ}$, and to the projections
\[
    X\times Y\longrightarrow Y,\quad
    (x,y)\longmapsto y,
    \qquad\text{and}\qquad
    Y\times Z\longrightarrow Y,\quad
    (y',z)\longmapsto y'.
\]
Both maps are $G$--equivariant into the common target $Y$ with action
$\alpha_Y$, and both push the respective source measures forward to
$\mu_Y$. The diagonal coupling
$(\operatorname{id}_Y,\operatorname{id}_Y)_{\#}\mu_Y$ is invariant under
the diagonal action on $Y\times Y$, since $\mu_Y$ is $G$--invariant.
Lifting therefore gives an invariant coupling
$\lambda\in\mathcal C^G(\mu_{XY},\mu_{YZ})$ on
$(X\times Y)\times(Y\times Z)$ whose $(y,y')$--marginal is
the diagonal coupling
$(\operatorname{id}_Y,\operatorname{id}_Y)_{\#}\mu_Y$.
In particular,
$\lambda\bigl(\{((x,y),(y',z)):y=y'\}\bigr)=1$.
Define $\mu_{XYZ}$ as the pushforward of $\lambda$ under the $G$--equivariant
coordinate projection
\[
    (X\times Y)\times(Y\times Z)
    \longrightarrow X\times Y\times Z,\quad
    ((x,y),(y',z))\mapsto(x,y,z).
\]
It is $G$--invariant,
and its $X\times Y$ marginal is $\mu_{XY}$. Since $y=y'$ holds
$\lambda$--almost surely, its $Y\times Z$ marginal equals that obtained
from $(y',z)$, namely $\mu_{YZ}$. Finally, $G$--equivariance of $\pi_{XZ}$
gives the asserted $G$--invariant $X\times Z$ marginal.
\end{proof}

\subsection{\texorpdfstring{Incompleteness of
$\bigl(\mathbb M_\infty^{C_2},d_{\mathrm{GW},\infty}^{C_2}\bigr)$
and completeness of
$\bigl(\mathbb M_{\infty,\mathrm{isom}}^G,d_{\mathrm{GW},\infty}^G\bigr)$}{Incompleteness of (M-infinity-C2, d-GW-infinity-C2) and completeness of (M-infinity-isom-G, d-GW-infinity-G)}}
\label{pfcompletenessinfty}

\begin{proof}[Proof of Proposition~\ref{prop:infty-homeo-incomplete}]
For $n,m\in\mathbb N$, the diagonal coupling of $\mu_{X_n}$ and
$\mu_{X_m}$ is $C_2$--invariant and has distortion $|n^{-1}-m^{-1}|$.
Thus $\bigl((\mathcal X_n,\alpha_{X_n})\bigr)_{n\in\mathbb N}$ is a
Cauchy sequence with
respect to $d_{\mathrm{GW},\infty}^{C_2}$.

Let $E:=\{0,1\}$ carry the metric
$d_E(i,j):=|i-j|$, $i,j\in E$, and the uniform probability measure $\mu_E$,
and set $\mathcal E:=(E,d_E,\mu_E)$. Let
$\pi_1:\{0,1\}\times\{0,1\}\to E$ be given by $\pi_1((i,j)):=i$. For each
$n\in\mathbb N$,
$(\operatorname{id}_{X_n},\pi_1)_{\#}\mu_{X_n}$ is a
coupling of $\mu_{X_n}$ and $\mu_E$ with distortion $1/n$, and hence
\[
    d_{\mathrm{GW},\infty}(\mathcal X_n,\mathcal E)\leq\frac{1}{2n}.
\]
Thus the sequence of mm-spaces $(\mathcal X_n)_{n\in\mathbb N}$ converges
to $\mathcal E$ with respect to $d_{\mathrm{GW},\infty}$.

Suppose, for a contradiction, that
$\bigl((\mathcal X_n,\alpha_{X_n})\bigr)_{n\in\mathbb N}$ converges with
respect to $d_{\mathrm{GW},\infty}^{C_2}$ to a $C_2$--mm-space
$(\mathcal Y,\alpha_Y)$, where $\mathcal Y=(Y,d_Y,\mu_Y)$. Since
\[
    d_{\mathrm{GW},\infty}(\mathcal X_n,\mathcal Y)
    \leq
    d_{\mathrm{GW},\infty}^{C_2}\bigl(
      (\mathcal X_n,\alpha_{X_n}),(\mathcal Y,\alpha_Y)\bigr),
\]
the sequence $(\mathcal X_n)_{n\in\mathbb N}$ converges to $\mathcal Y$
with respect to $d_{\mathrm{GW},\infty}$. Thus
$\mathcal Y\cong\mathcal E$ by Theorem~\ref{thmclassicalGWmetric}. Choose a
measure-preserving isometry $\varphi:Y\to E$ and define
$\alpha_E:C_2\times E\to E$ by
\[
    \alpha_E(g,i):=\varphi\bigl(\alpha_Y(g,\varphi^{-1}(i))\bigr),
    \qquad g\in C_2,\ i\in E.
\]
Then $\alpha_E$ is a continuous $C_2$--action and $\mu_E$ is
$C_2$--invariant. Moreover, $\varphi$ is
$C_2$--equivariant. Therefore $(\mathcal Y,\alpha_Y)$ is $C_2$--isomorphic to
$(\mathcal E,\alpha_E)$, so the sequence converges to $(\mathcal E,\alpha_E)$.

For each $n\in\mathbb N$, choose a $C_2$--coupling
$\nu_n\in\mathcal C^{C_2}
\bigl((\mu_{X_n},\alpha_{X_n}),(\mu_E,\alpha_E)\bigr)$ so that
$\operatorname{dis}_\infty(\nu_n)\to0$ as $n\to\infty$.
For every $n\in\mathbb N$, we have $\mu_{X_n}=\mu_{X_1}$ and
$\alpha_{X_n}=\alpha_{X_1}$. Thus
$\nu_n\in\mathcal C^{C_2}
\bigl((\mu_{X_1},\alpha_{X_1}),(\mu_E,\alpha_E)\bigr)$ for every
$n\in\mathbb N$. Since $X_1\times E$ is finite, after passing
to a subsequence, $(\nu_n)_{n\in\mathbb N}$ converges weakly to some
$\nu\in\mathcal C^{C_2}
\bigl((\mu_{X_1},\alpha_{X_1}),(\mu_E,\alpha_E)\bigr)$.

Define $d_*:X_1\times X_1\to[0,\infty)$ by
\[
    d_*\bigl((i,j),(i',j')\bigr):=|i-i'|,
    \qquad (i,j),(i',j')\in X_1.
\]
The functional
$\eta\mapsto\norm{d_*-d_E}_{L^\infty(\eta\otimes\eta)}$
on $\mathcal P(X_1\times E)$ is lower semicontinuous for the weak topology.
Using the lower semicontinuity of the functional and the identity
$\norm{d_{X_n}-d_*}_{L^\infty(\nu_n\otimes\nu_n)}=1/n$, we obtain
\[
\begin{aligned}
    \norm{d_*-d_E}_{L^\infty(\nu\otimes\nu)}
    &\leq\liminf_{n\to\infty}\left(
      \norm{d_{X_n}-d_E}_{L^\infty(\nu_n\otimes\nu_n)}
      +\norm{d_{X_n}-d_*}_{L^\infty(\nu_n\otimes\nu_n)}\right)\\
    &=\liminf_{n\to\infty}
      \bigl(\operatorname{dis}_\infty(\nu_n)+1/n\bigr)=0.
\end{aligned}
\]
Thus
\[
    (\pi_1,\operatorname{id}_E)_{\#}\nu\in\mathcal C(\mu_E,\mu_E),
    \qquad
    \operatorname{dis}_\infty
    \bigl((\pi_1,\operatorname{id}_E)_{\#}\nu\bigr)=0.
\]
Hence $(\pi_1,\operatorname{id}_E)_{\#}\nu$ is supported on the graph of an isometry
$\psi:E\to E$. Note that $(\pi_1)_{\#}\mu_{X_1}=\mu_E$, and hence
\[
    (\pi_1,\operatorname{id}_E)_{\#}\nu
    =(\operatorname{id}_E,\psi)_{\#}\mu_E
    =(\pi_1,\psi\circ\pi_1)_{\#}\mu_{X_1}.
\]
Thus $\nu$ is supported on the graph of $\psi\circ\pi_1$; its first
marginal $\mu_{X_1}$ then gives
\[
    \nu=(\operatorname{id}_{X_1},\psi\circ\pi_1)_{\#}\mu_{X_1}.
\]
The diagonal $C_2$--invariance of $\nu$ implies that
$\psi\circ\pi_1$ is $C_2$--equivariant. For every
$(i,j)\in X_1=\{0,1\}\times\{0,1\}$,
\[
    \alpha_E(a,\psi(i))
    =\alpha_E\bigl(a,(\psi\circ\pi_1)((i,j))\bigr)
    =(\psi\circ\pi_1)\bigl(\alpha_{X_1}(a,(i,j))\bigr)
    =(\psi\circ\pi_1)((j,i))=\psi(j),
\]
where the first equality uses $\pi_1((i,j))=i$ and the second follows
from the $C_2$--equivariance of $\psi\circ\pi_1$.
Taking $(i,j)=(0,0)$ and $(i,j)=(0,1)$ gives both
$\alpha_E(a,\psi(0))=\psi(0)$ and
$\alpha_E(a,\psi(0))=\psi(1)$, contradicting injectivity of $\psi$.
Hence $\bigl((\mathcal X_n,\alpha_{X_n})\bigr)_{n\in\mathbb N}$ has no
limit with respect to $d_{\mathrm{GW},\infty}^{C_2}$.
\end{proof}

\begin{proof}[Proof of Theorem~\ref{thm:infty-complete}]
We adapt Sturm's projective-limit completeness argument for gauged
measure spaces \cite[proof of Theorem~5.8]{Stu23} to the
$G$--equivariant $L^\infty$ setting.

Let $\bigl((\mathcal X_n,\alpha_{X_n})\bigr)_{n\in\mathbb N}
\subseteq\mathcal M_{\infty,\mathrm{isom}}^G$ be a Cauchy sequence with
respect to $d_{\mathrm{GW},\infty}^G$.
For each $n\in\mathbb N$, write $\mathcal X_n=(X_n,d_{X_n},\mu_{X_n})$.
We shall construct
$(\mathcal X,\alpha_X)\in\mathcal M_{\infty,\mathrm{isom}}^G$ such that
\[
    \lim_{n\to\infty}d_{\mathrm{GW},\infty}^G
    \bigl((\mathcal X_n,\alpha_{X_n}),(\mathcal X,\alpha_X)\bigr)
    =0.
\]

\smallskip\noindent
\textit{Step 1. Construct a $G$--invariant measure
$\mu^{\mathbb N}\in\mathcal P(\prod_{n=1}^\infty X_n)$ satisfying
$(\pi_{n,n+1})_{\#}\mu^{\mathbb N}=\mu_{n,n+1}$ for every $n\in\mathbb N$.}
After passing to a subsequence and relabeling, choose
\[
    \mu_{n,n+1}\in\mathcal C^G
    \bigl((\mu_{X_n},\alpha_{X_n}),(\mu_{X_{n+1}},\alpha_{X_{n+1}})\bigr),
    \qquad
    \sum_{n=1}^\infty\operatorname{dis}_\infty(\mu_{n,n+1})<\infty.
\]
Put $r_k:=\sum_{n=k}^\infty\operatorname{dis}_\infty(\mu_{n,n+1})$.
Note that $\lim_{k\to\infty}r_k=0$.

Define the diagonal $G$--action on $\prod_{n=1}^\infty X_n$ by
\[
    \alpha^{\mathbb N}\bigl(g,(x_n)_{n\in\mathbb N}\bigr)
    :=\bigl(\alpha_{X_n}(g,x_n)\bigr)_{n\in\mathbb N}.
\]
This $G$--action is continuous, since each $\alpha_{X_n}$ is continuous.
For $N\geq1$, write
$\alpha^{(N)}:=\alpha_{X_1\times\cdots\times X_N}$ for the diagonal $G$--action
defined in Section~\ref{subsecgroupactions}.

Set $\mu^{(1)}:=\mu_{X_1}$.
Using the $G$--equivariant lifting lemma
(Lemma~\ref{lemlifting}), we iterate the gluing construction
in the proof of Lemma~\ref{lemgluing} to obtain $G$--invariant
measures $\mu^{(N)}$, $N\geq1$, on $\prod_{n=1}^N X_n$ such that
\[
    (\pi_{1,\ldots,N})_{\#}\mu^{(N+1)}=\mu^{(N)}
    \quad\text{and}\quad
    (\pi_{n,n+1})_{\#}\mu^{(N)}=\mu_{n,n+1},
    \quad 1\leq n<N.
\]
Here and below, $\pi_{n,n+1}((x_k)_k):=(x_n,x_{n+1})$ denotes the
projection onto the $n$-th and $(n+1)$-th coordinates, defined on finite or infinite
products as appropriate.
Since every $X_n$ is Polish, Daniell's extension theorem for countable
products \cite[Theorem~8.21]{Kal21} applies to this projective family and yields a
Borel probability measure $\mu^{\mathbb N}$ on
$\prod_{n=1}^\infty X_n$ whose marginal on the first $N$ coordinates is
$\mu^{(N)}$.
For every $g\in G$, the identity
$\pi_{1,\ldots,N}\circ\alpha^{\mathbb N}(g,\cdot)
=\alpha^{(N)}(g,\cdot)\circ\pi_{1,\ldots,N}$ gives
\[
    (\pi_{1,\ldots,N})_{\#}(\alpha^{\mathbb N}(g,\cdot))_{\#}\mu^{\mathbb N}
    =(\alpha^{(N)}(g,\cdot))_{\#}\mu^{(N)}
    =\mu^{(N)},
\]
where the last equality follows from the $G$--invariance of
$\mu^{(N)}$.
The sets $\pi_{1,\ldots,N}^{-1}(A)$, with $N\geq1$ and
$A\subseteq\prod_{n=1}^N X_n$ Borel, generate the Borel
$\sigma$--algebra of the countable product and are closed under finite
intersections. The two probability measures
$(\alpha^{\mathbb N}(g,\cdot))_{\#}\mu^{\mathbb N}$ and $\mu^{\mathbb N}$
agree on all these sets, so
$(\alpha^{\mathbb N}(g,\cdot))_{\#}\mu^{\mathbb N}=\mu^{\mathbb N}$.
Hence $\mu^{\mathbb N}$ is $G$--invariant.

\smallskip\noindent
\textit{Step 2. The limiting pseudometric.}
Set $S:=\operatorname{supp}(\mu^{\mathbb N})$.
For each $n\geq1$, the marginal identity
$(\pi_{n,n+1})_{\#}\mu^{\mathbb N}=\mu_{n,n+1}$ and continuity of
$\pi_{n,n+1}$ give
\[
    \pi_{n,n+1}(S)
    \subseteq\operatorname{supp}(\mu_{n,n+1}).
\]
By the definition of the $\infty$--distortion in
Definition~\ref{defGWdistance}, for
$\mathbf x:=(x_n)_{n\in\mathbb N},\mathbf x':=(x_n')_{n\in\mathbb N}\in S$,
we have
\[
    \left|d_{X_n}(x_n,x_n')-d_{X_{n+1}}(x_{n+1},x_{n+1}')\right|
    \leq\operatorname{dis}_\infty(\mu_{n,n+1}).
\]

Thus, whenever $m>k\geq1$,
\[
    \left|d_{X_k}(x_k,x_k')-d_{X_m}(x_m,x_m')\right|
    \leq\sum_{n=k}^{m-1}\operatorname{dis}_\infty(\mu_{n,n+1})
    \leq r_k.
\]
Consequently,
\[
    d_S(\mathbf x,\mathbf x')
    :=\lim_{n\to\infty}d_{X_n}(x_n,x_n')
\]
defines a continuous pseudometric on $S$, and
\[
    \sup_{\mathbf x,\mathbf x'\in S}
    \left|d_S(\mathbf x,\mathbf x')-d_{X_k}(x_k,x_k')\right|
    \leq r_k,
    \qquad\text{so}\qquad
    \lim_{k\to\infty}\sup_{\mathbf x,\mathbf x'\in S}
    \left|d_S(\mathbf x,\mathbf x')-d_{X_k}(x_k,x_k')\right|=0.
\]

\smallskip\noindent
\textit{Step 3. Construct the mm-space $\mathcal X=(X,d_X,\mu_X)$.}
For $\mathbf x,\mathbf x'\in S$, define $\mathbf x\sim\mathbf x'$ when
$d_S(\mathbf x,\mathbf x')=0$.
Let $(X,d_X)$ be the completion of $S/{\sim}$, and let $q:S\to X$ be the
canonical map. Continuity of $d_S$ implies continuity of $q$. Since $S$ is
separable and $q$ is continuous, $q(S)$ is separable. By construction,
$q(S)$ is dense in its completion $X$; hence $X$ is separable. Since
$\mu_{X_1}\in\mathcal P_\infty(X_1)$ has full support, $X_1$ is bounded.
Moreover, for $\mathbf x,\mathbf x'\in S$,
\[
    d_X\bigl(q(\mathbf x),q(\mathbf x')\bigr)
    =d_S(\mathbf x,\mathbf x')
    \leq d_{X_1}(x_1,x_1')+r_1,
\]
so $X$ is bounded. Thus $X$ is a bounded Polish space. Set
$\mu_X:=q_{\#}\mu^{\mathbb N}$. If $U\subseteq X$ is nonempty and open,
density of $q(S)$ gives $q(\mathbf x)\in U$ for some $\mathbf x\in S$.
Then $q^{-1}(U)$ is a nonempty relatively open subset of
$S$, so
$\mu_X(U)=\mu^{\mathbb N}(q^{-1}(U))>0$. Hence $\mu_X$ has full support.
Set $\mathcal X:=(X,d_X,\mu_X)$.

\smallskip\noindent
\textit{Step 4. Construct the isometric $G$--action $\alpha_X$.}
Since $\mu^{\mathbb N}$ is $G$--invariant, the support $S$ is
$G$--invariant. We also write $\alpha^{\mathbb N}:G\times S\to S$ for the
restriction of
$\alpha^{\mathbb N}:G\times\prod_{n=1}^\infty X_n\to\prod_{n=1}^\infty X_n$
to $G\times S$.
Since each $\alpha_{X_n}(g,\cdot)$ is isometric, for every $g\in G$ and
$\mathbf x,\mathbf x'\in S$,
\[
    d_S\bigl(\alpha^{\mathbb N}(g,\mathbf x),\alpha^{\mathbb N}(g,\mathbf x')\bigr)
    =\lim_{n\to\infty}
      d_{X_n}\bigl(\alpha_{X_n}(g,x_n),\alpha_{X_n}(g,x_n')\bigr)
    =d_S(\mathbf x,\mathbf x').
\]
This identity shows that $\alpha^{\mathbb N}(g,\cdot)$ preserves $\sim$ for every
$g\in G$ and induces an isometry of $S/{\sim}$.
The induced maps on the metric quotient extend uniquely to isometries of
$X$. Uniqueness of these extensions preserves the group law, so they define
a $G$--action $\alpha_X$ on $X$. By construction, $q$ is $G$--equivariant;
indeed,
\[
    \alpha_X\bigl(g,q(\mathbf x)\bigr)
    =q\bigl(\alpha^{\mathbb N}(g,\mathbf x)\bigr)
    \qquad g\in G,\ \mathbf x\in S.
\]
Since $\mu^{\mathbb N}$ is $G$--invariant,
\[
    (\alpha_X(g,\cdot))_{\#}\mu_X
    =(\alpha_X(g,\cdot)\circ q)_{\#}\mu^{\mathbb N}
    =(q\circ\alpha^{\mathbb N}(g,\cdot))_{\#}\mu^{\mathbb N}
    =\mu_X,
    \qquad g\in G.
\]
For every $\mathbf x\in S$, continuity of $\alpha^{\mathbb N}$ and continuity
of $q$ show that
$g\mapsto\alpha_X\bigl(g,q(\mathbf x)\bigr)$ is continuous. Since $q(S)$
is dense in $X$ and the $G$--action maps are isometries, for every $x\in X$,
the map $g\mapsto\alpha_X(g,x)$ is continuous. Continuity of
$\alpha_X:G\times X\to X$ follows from
\[
    d_X\bigl(\alpha_X(g,x),\alpha_X(g_0,x_0)\bigr)
    \leq d_X(x,x_0)
      +d_X\bigl(\alpha_X(g,x_0),\alpha_X(g_0,x_0)\bigr)
      \qquad g,g_0\in G,\ x,x_0\in X.
\]
Therefore
\[
    (\mathcal X,\alpha_X)\in\mathcal M_{\infty,\mathrm{isom}}^G.
\]

\smallskip\noindent
\textit{Step 5. Convergence of
$\bigl((\mathcal X_n,\alpha_{X_n})\bigr)_{n\in\mathbb N}$ to
$(\mathcal X,\alpha_X)$ with respect to $d_{\mathrm{GW},\infty}^G$.}
For each $n\geq1$, the map
\[
    (\pi_n,q):S\longrightarrow X_n\times X,
    \qquad
    (\pi_n,q)(\mathbf x):=\bigl(\pi_n(\mathbf x),q(\mathbf x)\bigr)
\]
is $G$--equivariant, so
\[
    (\pi_n,q)_{\#}\mu^{\mathbb N}
    \in\mathcal C^G
    \bigl((\mu_{X_n},\alpha_{X_n}),(\mu_X,\alpha_X)\bigr).
\]
The estimate in Step 2 and the identity
$d_X(q(\mathbf x),q(\mathbf x'))=d_S(\mathbf x,\mathbf x')$ for
$\mathbf x,\mathbf x'\in S$ give
\[
    \operatorname{dis}_\infty\bigl((\pi_n,q)_{\#}\mu^{\mathbb N}\bigr)
    \leq r_n.
\]
Hence, $\lim_{n\to\infty}
\operatorname{dis}_\infty\bigl((\pi_n,q)_{\#}\mu^{\mathbb N}\bigr)=0$. It follows
that $\bigl((\mathcal X_n,\alpha_{X_n})\bigr)_{n\in\mathbb N}$ converges to
$(\mathcal X,\alpha_X)$ with respect to $d_{\mathrm{GW},\infty}^G$, since the
selected subsequence has this limit and the original sequence is Cauchy.
\end{proof}

\subsection{\texorpdfstring{Separability of $\mathbb{M}_p^G$ and
$\mathbb{M}_{p,\mathrm{isom}}^G$}{\detokenize{Separability of M_p^G and M_{p,isom}^G}}}
\label{pfcompactGseparable}
\label{pfseparabilitycounterexamples}

\begin{proof}[Proof of Theorem~\ref{thm:compact-G-separable}]
We follow the strategy of the finitely supported-measure argument for Wasserstein separability
\cite[Theorem~6.18]{villani08} and Sturm's GW separability argument for
$p<\infty$
\cite[Proposition~2.4(ii), Proposition~2.6, and
Remark~1.13]{Stu23}. In the present setting, we replace a compact set
$K\subseteq X$ by the compact $G$--invariant set $\alpha_X(G\times K)$
and average couplings with respect to Haar measure.

    Let $(\mathcal{X},\alpha_X)\in\mathcal M_p^G$, where
    $\mathcal X=(X,d_X,\mu_X)$. Fix any $x_0\in X$ and set
    \[
        M:=\int_X d_X(x_0,x)^p\,\mu_X(dx)<\infty.
    \]
    We first reduce the proof to the case where $(\mathcal X,\alpha_X)$
    is a compact $G$--mm-space.

\smallskip\noindent
{\emergencystretch=2em
\textit{Step 1. Construct a compact $G$--mm-space $(\mathcal W,\alpha_W)$
approximating $(\mathcal X,\alpha_X)$.}
    Fix $0<\varepsilon<1/2$. Since $X$ is Polish, Ulam's theorem
    \cite[Theorem~7.1.4]{Dud02} implies that the finite Borel measure
    $(1+d_X(x_0,\cdot)^p)\mu_X$ is tight. We can therefore choose a compact
    $K\subseteq X$ such that\par}
    \[
        \mu_X(X\setminus K)
        +\int_{X\setminus K}d_X(x_0,x)^p\,\mu_X(dx)<\varepsilon.
    \]
    Set $W_0:=\alpha_X(G\times K)\subseteq X$. The set $W_0$ is compact,
    since $G\times K$ is compact and $\alpha_X$
    is continuous. The set $W_0$ is also $G$--invariant, since $gG=G$
    for every $g\in G$. Since $K\subseteq W_0$, we have
    $\mu_X(W_0)\geq\mu_X(K)>1-\varepsilon>1/2$.

    Define
    \[
        \mu_W:=\frac{\mu_X|_{W_0}}{\mu_X(W_0)},
        \qquad
        W:=\operatorname{supp}(\mu_W).
    \]
    The $G$--invariance of $\mu_X$ and $W_0$ implies that
    $\mu_W$ is $G$--invariant under $\alpha_X$, so its support $W$
    is also $G$--invariant.
    Moreover, $W$ is compact and $\mu_X(W_0\setminus W)=0$. Together
    with $K\subseteq W_0$, this gives
    \begin{equation}\label{eq:compact-approx-tail}
        \mu_X(W)=\mu_X(W_0),\quad
        \mu_W=\frac{\mu_X|_W}{\mu_X(W)},\quad
        \mu_X(X\setminus W)
        +\int_{X\setminus W}d_X(x_0,x)^p\,\mu_X(dx)<\varepsilon.
    \end{equation}
    The formula for $\mu_W$ and the bound $\mu_X(W)>1/2$ also give
    \begin{equation}\label{eq:compact-approx-moment}
        \int_W d_X(x_0,w)^p\,\mu_W(dw)
        \leq\frac{M}{\mu_X(W)}\leq2M.
    \end{equation}

    Define the induced mm-space and $G$--action by
    \[
        \mathcal W:=\bigl(W,d_X|_{W\times W},\mu_W\bigr),
        \qquad
        \alpha_W:=\alpha_X|_{G\times W}.
    \]
    Then $(\mathcal W,\alpha_W)$ is a compact $G$--mm-space.
    We now estimate the distance
    \[
        d_{\mathrm{GW},p}^G
        \bigl((\mathcal X,\alpha_X),(\mathcal W,\alpha_W)\bigr).
    \]
    Using $W\subseteq X$, regard $\operatorname{diag}_W$, defined in
    \eqref{eq:diagonal-map}, as a map $W\to X\times W$. The measure
    \[
        (\operatorname{diag}_W)_{\#}(\mu_X|_W)
        +(\mu_X|_{X\setminus W})\otimes\mu_W
    \]
    has marginals $\mu_X$ and $\mu_W$ and is $G$--invariant under the diagonal
    $G$--action on $X\times W$; hence
    it is a $G$--coupling of $(\mu_X,\alpha_X)$ and
    $(\mu_W,\alpha_W)$.

    Applying the standard distortion estimate from
    \cite[proof of Proposition~2.6(i)]{Stu23} to this $G$--coupling and
    using \eqref{eq:compact-approx-tail} and
    \eqref{eq:compact-approx-moment} gives
    \[
    \begin{aligned}
        d_{\mathrm{GW},p}^G
        \bigl((\mathcal X,\alpha_X),(\mathcal W,\alpha_W)\bigr)
        &\leq\frac12\operatorname{dis}_p\left(
          (\operatorname{diag}_W)_{\#}(\mu_X|_W)
          +(\mu_X|_{X\setminus W})\otimes\mu_W
          \right)\\
        &\leq\left(
          \int_{X\setminus W}\int_W d_X(x,w)^p
          \,\mu_W(dw)\mu_X(dx)
          \right)^{1/p}\\
        &\leq\left[
          2^{p-1}\left(
          \int_{X\setminus W}d_X(x_0,x)^p\,\mu_X(dx)
          +2M\mu_X(X\setminus W)
          \right)\right]^{1/p}\\
        &\leq\bigl(2^{p-1}\varepsilon(1+2M)\bigr)^{1/p}.
    \end{aligned}
    \]
    The last bound tends to zero as $\varepsilon\to0$. Thus the proof reduces
    to the case where $X$ is compact.

\smallskip\noindent
\textit{Step 2. Construct a $G$--mm-space $(\mathcal X_\varepsilon,\alpha_{X_\varepsilon})$
approximating $(\mathcal X,\alpha_X)$, with
$X_\varepsilon=\bigcup_{j=1}^m\{\alpha_{X_\varepsilon}(g,y_j):g\in G\}$
for some $y_1,\ldots,y_m\in X_\varepsilon$.}
    Assume now that $X$ is compact.
    Since $\alpha_X$ is continuous on the compact space
    $G\times X$, the family $\{\alpha_X(g,\cdot):g\in G\}$ is uniformly
    equicontinuous, meaning that for every $\varepsilon>0$
    there exists $\delta>0$ such that, for all $x,x'\in X$
    with $d_X(x,x')<\delta$,
    \[
        \sup_{g\in G}
        d_X\bigl(\alpha_X(g,x),\alpha_X(g,x')\bigr)<\varepsilon.
    \]
    Fix $\varepsilon>0$ and choose such a $\delta$. Choose a finite
    $\delta/2$--net
    $\{x_1,\ldots,x_n\}$ and a Borel map
    $f:X\to\{x_1,\ldots,x_n\}$ such that
    $d_X(x,f(x))<\delta$ for every $x\in X$. Then
    \[
        \sup_{g\in G}
        d_X\bigl(\alpha_X(g,x),\alpha_X(g,f(x))\bigr)
        <\varepsilon,
        \qquad\text{for every }x\in X.
    \]
    Define
    \[
    \begin{gathered}
        \mu:=\av^G\bigl((\operatorname{id}_X,f)_{\#}\mu_X\bigr),
        \qquad
        \mu_{X_\varepsilon}:=(\pi_2)_{\#}\mu,\\
        X_\varepsilon:=\operatorname{supp}(\mu_{X_\varepsilon}),
        \qquad
        \mathcal X_\varepsilon:=\bigl(X_\varepsilon,d_X|_{X_\varepsilon\times X_\varepsilon},\mu_{X_\varepsilon}\bigr).
    \end{gathered}
    \]
    Let $\alpha_{X_\varepsilon}:=\alpha_X|_{G\times X_\varepsilon}$. Then $\mu$ is a $G$--coupling
    of $(\mu_X,\alpha_X)$ and $(\mu_{X_\varepsilon},\alpha_{X_\varepsilon})$, and
    \[
        X_\varepsilon\subseteq
        \bigcup_{i=1}^n\{\alpha_X(g,x_i):g\in G\}.
    \]
    Since $X_\varepsilon$ is $G$--invariant, it contains the whole
    $G$--orbit of each of its points. The inclusion above therefore shows
    that $X_\varepsilon$ is a disjoint union of finitely many $G$--orbits.
    Moreover, $\operatorname{supp}(\mu)$ lies in
    $\{(x,y)\in X\times X_\varepsilon:d_X(x,y)\leq\varepsilon\}$.
    For every $(x,y),(x',y')\in\operatorname{supp}(\mu)$, the inequality
    $|d_X(x,x')-d_X(y,y')|
    \leq d_X(x,y)+d_X(x',y')\leq2\varepsilon$
    gives $d_{\mathrm{GW},p}^G
    \bigl((\mathcal X,\alpha_X),(\mathcal X_\varepsilon,\alpha_{X_\varepsilon})\bigr)
    \leq\varepsilon$.

\smallskip\noindent
\textit{Step 3. Prove separability of the subspace represented by
finite unions of $G$--orbits.}
Fix $n,R\in\mathbb N$. It suffices to prove separability of the
subspace consisting of classes $[(\mathcal X,\alpha_X)]$, where
$\mathcal X=(X,d_X,\mu_X)$, $X$ has exactly $n$ distinct $G$--orbits,
and $\operatorname{diam}(X)\leq R$.
To do so, we can construct a separable space $P_{n,R}$ and a
continuous map $\Phi_{n,R}:P_{n,R}\to\mathbb M_p^G$ whose image is
the subspace of classes of $G$--mm-spaces with exactly $n$ distinct
$G$--orbits and diameter at most $R$.

Set $Q_n:=\{1,\ldots,n\}\times G$.
Let $C(Q_n\times Q_n)$ denote the space of continuous real-valued
functions on $Q_n\times Q_n$, equipped with the supremum norm
$\norm{f}_\infty:=\sup_{a,b\in Q_n}|f(a,b)|$.
Define $P_{n,R}$ as the set of pairs
$(f,\mathbf w)\in C(Q_n\times Q_n)\times(0,1]^n$ for which there exist a
$G$--mm-space $(\mathcal X,\alpha_X)$ satisfying the two conditions
above, an ordering $X=\bigsqcup_{i=1}^n O_i$ of its orbits, and
representatives $x_i\in O_i$, such that
\begin{equation}\label{eq:finite-orbit-data}
    f\bigl((i,g),(j,g')\bigr)
    =d_X\bigl(\alpha_X(g,x_i),\alpha_X(g',x_j)\bigr),\quad
    w_i=\mu_X(O_i),\quad
    i,j\in\{1,\ldots,n\},\ g,g'\in G.
\end{equation}
Each $O_i$ is compact and open in $X$, so its mass $w_i$ is positive;
the masses sum to $1$.
Since $Q_n$ is compact metrizable, $C(Q_n\times Q_n)$ is separable
under the supremum norm. Thus $P_{n,R}$ is a separable metric subspace
of $C(Q_n\times Q_n)\times(0,1]^n$, with the supremum norm on
$C(Q_n\times Q_n)$ and the $\ell^1$ norm on $(0,1]^n$.

Suppose that $(f,\mathbf w)\in P_{n,R}$ satisfies
\eqref{eq:finite-orbit-data} for both $(\mathcal X,\alpha_X)$, with
representatives $x_i\in O_i$, $i\in\{1,\ldots,n\}$, and
$(\mathcal X',\alpha_{X'})$, with representatives $x_i'\in O_i'$,
$i\in\{1,\ldots,n\}$. Then the map
$\alpha_X(g,x_i)\mapsto\alpha_{X'}(g,x_i')$ is a well-defined,
$G$--equivariant isometry, since the distance functions agree.
Moreover, the map preserves the measures, since on the $i$--th $G$--orbit
in either space the invariant measure is determined by its mass $w_i$.
Consequently, the map
\[
    \Phi_{n,R}:P_{n,R}\longrightarrow\mathbb M_p^G,\qquad
    \Phi_{n,R}(f,\mathbf w):=[(\mathcal X,\alpha_X)],
\]
is well-defined, and its image is the subspace of classes of
$G$--mm-spaces with exactly $n$ distinct $G$--orbits and diameter at most $R$.

To prove continuity of $\Phi_{n,R}$, take
$(f,\mathbf w),(f',\mathbf w')\in P_{n,R}$.
Choose $G$--mm-spaces $(\mathcal X,\alpha_X)$ and
$(\mathcal X',\alpha_{X'})$, with representatives $x_i\in O_i$ and
$x_i'\in O_i'$, $i\in\{1,\ldots,n\}$, satisfying
\eqref{eq:finite-orbit-data} for the two pairs, respectively. Set
\[
    \mu_0:=\sum_{i=1}^n\min\{w_i,w_i'\}\,
    \av^G\bigl(\delta_{(x_i,x_i')}\bigr).
\]
The finite Borel measure $\mu_0$ on $X\times X'$ has total mass
$\sum_i\min\{w_i,w_i'\}$, which need not be $1$.
Note that $\bigl(\alpha_{X\times X'}(g,\cdot)\bigr)_{\#}\mu_0=\mu_0$
for every $g\in G$.
The measures $\mu_X-(\pi_X)_{\#}\mu_0$ on $X$ and
$\mu_{X'}-(\pi_{X'})_{\#}\mu_0$ on $X'$ are nonnegative and have common mass
$1-\sum_i\min\{w_i,w_i'\}=\frac12\norm{\mathbf w-\mathbf w'}_1$.
If $\mathbf w\ne\mathbf w'$, define
\[
    \mu:=\mu_0+
    \frac{\bigl(\mu_X-(\pi_X)_{\#}\mu_0\bigr)\otimes
    \bigl(\mu_{X'}-(\pi_{X'})_{\#}\mu_0\bigr)}
    {\frac12\norm{\mathbf w-\mathbf w'}_1}.
\]
If $\mathbf w=\mathbf w'$, set $\mu:=\mu_0$.
In either case, $\mu$ is a $G$--coupling between $(\mu_X,\alpha_X)$ and
$(\mu_{X'},\alpha_{X'})$.
By~\eqref{eq:finite-orbit-data}, the function $|d_X-d_{X'}|$ is at most
$\norm{f-f'}_\infty$ almost everywhere with respect to
$\mu_0\otimes\mu_0$.
The nonnegative measure $\mu\otimes\mu-\mu_0\otimes\mu_0$ has mass at
most $\norm{\mathbf w-\mathbf w'}_1$, and $|d_X-d_{X'}|\leq R$ everywhere.
Hence
\[
    d_{\mathrm{GW},p}^G
    \bigl(\Phi_{n,R}(f,\mathbf w),\Phi_{n,R}(f',\mathbf w')\bigr)
    \leq\frac12\operatorname{dis}_p(\mu)
    \leq\frac12\left(
        \norm{f-f'}_\infty^p+R^p\norm{\mathbf w-\mathbf w'}_1
    \right)^{1/p}.
\]
This proves continuity of $\Phi_{n,R}$.

Each image $\Phi_{n,R}(P_{n,R})$ is therefore separable.
By Steps~1 and~2, $\mathbb M_p^G$ is separable.

The argument for $\mathbb M_{p,\mathrm{isom}}^G$ is analogous.
Steps~1 and~2 preserve isometric $G$--actions, so the classes represented by
finite unions of orbits are also dense in $\mathbb M_{p,\mathrm{isom}}^G$.
Both $\mathbb M_{p,\mathrm{isom}}^G$ and its subspace of these classes are
separable as metric subspaces of $\mathbb M_p^G$.
\end{proof}

\subsection{Proofs and computations for the lower bounds}
\label{pfGlowerbounds}
\label{pfSameSpaceActions}

\phantomsection
\label{pfGtworeverse}

\paragraph{Detailed computation for Example~\ref{exGtworeverse}.}
Let $\mu$ be a $G$--coupling between $(\mu_X,\alpha_X)$ and
$(\mu_Y,\alpha_Y)$, and write $\mu_{i,j}:=\mu(\{(i,j)\})$ for
$1\leq i,j\leq3$. The diagonal $G$--invariance of $\mu$ gives
\[
    \mu_{1,1}=\mu_{2,2},\quad
    \mu_{1,2}=\mu_{2,1},\quad
    \mu_{3,1}=\mu_{3,2},\quad
    \mu_{1,3}=\mu_{2,3}.
\]
Every row and column sums to $1/3$, so
$\frac13-2\mu_{1,3}=\mu_{3,3}=\frac13-2\mu_{3,1}$.
Hence $\mu_{2,3}=\mu_{1,3}=\mu_{3,1}=\mu_{3,2}$.
Setting $u:=\mu_{1,1}$ and $v:=\mu_{1,2}$, the mass matrix is
\begin{equation}\label{eq:three-point-coupling-matrix}
    (\mu_{i,j})_{1\leq i,j\leq3}
    =\begin{pmatrix}
        u&v&\frac13-u-v\\
        v&u&\frac13-u-v\\
        \frac13-u-v&\frac13-u-v&2u+2v-\frac13
      \end{pmatrix},
    \qquad
    u,v\geq0,
    \quad\frac16\leq u+v\leq\frac13.
\end{equation}
Conversely, every such matrix defines a $G$--coupling.

\begin{itemize}
\item For $\operatorname{TLB}_1^G\bigl(
  (\mathcal X,\alpha_X),(\mathcal Y,\alpha_Y)\bigr)$,
the matrix of Wasserstein distances of order $1$
between the local distance distributions is given by
\[
    \left(d_{\mathrm W,1}^{\mathbb R}
      \bigl(dh_X(i),dh_Y(j)\bigr)\right)_{1\leq i,j\leq3}
    =\frac13\begin{pmatrix}
        0&1&1\\1&2&0\\1&0&2
      \end{pmatrix}.
\]
For an outer $G$--coupling $\nu=(\nu_{i,j})$ of the
form~\eqref{eq:three-point-coupling-matrix}, we have
$\sum_{i,j=1}^3 d_{\mathrm W,1}^{\mathbb R}
\bigl(dh_X(i),dh_Y(j)\bigr)\nu_{i,j}
\allowbreak=\nobreak{\frac43(u+v)\geq\frac29}$.
Equality holds when $u+v=\frac16$, so
\[
    \operatorname{TLB}_1^G\bigl(
      (\mathcal X,\alpha_X),(\mathcal Y,\alpha_Y)\bigr)=\frac19.
\]

\item For $\operatorname{SLB}_1^G\bigl(
  (\mathcal X,\alpha_X),(\mathcal Y,\alpha_Y)\bigr)$, set
$\widetilde d_X(i,i'):=\frac12\sum_{g\in G}
d_X\bigl(\alpha_X(g,i),\alpha_X(g,i')\bigr)$,
and define $\widetilde d_Y$ analogously.

Their matrices are
\[
    \bigl(\widetilde d_X(i,j)\bigr)_{1\leq i,j\leq3}
    =\begin{pmatrix}
        0&1&\frac52\\
        1&0&\frac52\\
        \frac52&\frac52&0
      \end{pmatrix},
    \qquad
    \bigl(\widetilde d_Y(i,j)\bigr)_{1\leq i,j\leq3}
    =\begin{pmatrix}
        0&3&\frac32\\
        3&0&\frac32\\
        \frac32&\frac32&0
      \end{pmatrix}.
\]
Their distributions are
\[
    (\widetilde d_X)_{\#}\mu_X^{\otimes2}
    =\frac13\delta_0+\frac29\delta_1+\frac49\delta_{5/2},
    \qquad
    (\widetilde d_Y)_{\#}\mu_Y^{\otimes2}
    =\frac13\delta_0+\frac49\delta_{3/2}+\frac29\delta_3.
\]
For every
$\gamma\in\mathcal C^G\bigl(
  (\mu_X^{\otimes2},\alpha_{X\times X}),
  (\mu_Y^{\otimes2},\alpha_{Y\times Y})\bigr)$,
the triangle inequality gives
\[
    \norm{d_X-d_Y}_{L^1(\gamma)}
    \geq\norm{\widetilde d_X-\widetilde d_Y}_{L^1(\gamma)}
    \geq d_{\mathrm W,1}^{\mathbb R}\bigl(
      (\widetilde d_X)_{\#}\mu_X^{\otimes2},
      (\widetilde d_Y)_{\#}\mu_Y^{\otimes2}\bigr)=\frac49.
\]
Let $f:X\to Y$, $1\mapsto1$, $2\mapsto3$, $3\mapsto2$, and set
$\gamma_f:=(\operatorname{id}_{X\times X},f\times f)_{\#}\mu_X^{\otimes2}$.
The map $f$ is an isometry satisfying $f_{\#}\mu_X=\mu_Y$.
The diagonal Haar average
$\av^G(\gamma_f)$ is a $G$--coupling between
$(\mu_X^{\otimes2},\alpha_{X\times X})$ and
$(\mu_Y^{\otimes2},\alpha_{Y\times Y})$.
\[
\begin{aligned}
    \norm{d_X-d_Y}_{L^1(\av^G(\gamma_f))}
    &=\frac1{18}\sum_{g\in G}\sum_{i,i'=1}^3
      \Bigl|d_X\bigl(\alpha_X(g,i),\alpha_X(g,i')\bigr)
      -d_Y\bigl(\alpha_Y(g,f(i)),\alpha_Y(g,f(i'))\bigr)\Bigr|\\
    &=\frac12\left(0+\frac29
      \bigl(|1-2|+|2-3|+|3-1|\bigr)\right)=\frac49.
\end{aligned}
\]
Hence
\[
    \operatorname{SLB}_1^G\bigl(
      (\mathcal X,\alpha_X),(\mathcal Y,\alpha_Y)\bigr)=\frac29.
\]

\item For $\operatorname{TLB}_1^{G\times G}\bigl(
  (\mathcal X,\alpha_X),(\mathcal Y,\alpha_Y)\bigr)$, fix
$\mu\in\mathcal C^G\bigl((\mu_X,\alpha_X),(\mu_Y,\alpha_Y)\bigr)$
of the form~\eqref{eq:three-point-coupling-matrix}. Then
\[
\makebox[\linewidth][r]{$\displaystyle
\begin{aligned}
\left(
 \int_{X\times Y}|d_X(i,i')-d_Y(j,j')|\,\mu(di'\times dj')
\right)_{1\leq i,j\leq3}
&=\left(
 \sum_{1\leq i',j'\leq3}|d_X(i,i')-d_Y(j,j')|\mu_{i',j'}
\right)_{1\leq i,j\leq3}\\
&=
\begin{pmatrix}
\frac23+2u+4v&\frac53-2v&\frac13+4u+4v\\
1+2u&2-4u-2v&4u+4v\\
\frac53-2v&\frac23+2u+4v&\frac83-6u-6v
\end{pmatrix}.
\end{aligned}
$}
\]
Minimizing each entry independently over $(u,v)$ such that $0\leq u,v$ and
$\frac16\leq u+v\leq\frac13$ yields
\[
    \bigl(c_{\mathcal X,\mathcal Y,1}^G(i,j)\bigr)_{1\leq i,j\leq3}
    =\begin{pmatrix}
        1&1&1\\
        1&\frac23&\frac23\\
        1&1&\frac23
      \end{pmatrix}.
\]
For a fixed
$\nu\in\mathcal C^G\bigl((\mu_X,\alpha_X),(\mu_Y,\alpha_Y)\bigr)$
having the form as in~\eqref{eq:three-point-coupling-matrix}, we have
\[
    \sum_{i,j=1}^3 c_{\mathcal X,\mathcal Y,1}^G(i,j)\nu_{i,j}
    =1-\frac{2u}{3}-\frac v3\geq\frac79.
\]
Equality holds at $(u,v)=(\frac13,0)$. Hence
\[
    \operatorname{TLB}_1^{G\times G}\bigl(
      (\mathcal X,\alpha_X),(\mathcal Y,\alpha_Y)\bigr)
    =\frac7{18}.
\]

\item For $\operatorname{SLB}_1^{G\times G}\bigl(
  (\mathcal X,\alpha_X),(\mathcal Y,\alpha_Y)\bigr)$,
define $\overline d_X$ and $\overline d_Y$ by
\[
    \overline d_X(i,i')
    :=\frac14\sum_{g,g'\in G}
      d_X\bigl(\alpha_X(g,i),\alpha_X(g',i')\bigr),
    \qquad
    \overline d_Y(j,j')
    :=\frac14\sum_{g,g'\in G}
      d_Y\bigl(\alpha_Y(g,j),\alpha_Y(g',j')\bigr)
\]
for $i,i'\in X$ and $j,j'\in Y$.
Their matrices are
\[
    \bigl(\overline d_X(i,i')\bigr)_{1\leq i,i'\leq3}=
    \begin{pmatrix}
        \frac12&\frac12&\frac52\\
        \frac12&\frac12&\frac52\\
        \frac52&\frac52&0
    \end{pmatrix},
    \qquad
    \bigl(\overline d_Y(j,j')\bigr)_{1\leq j,j'\leq3}=
    \begin{pmatrix}
        \frac32&\frac32&\frac32\\
        \frac32&\frac32&\frac32\\
        \frac32&\frac32&0
    \end{pmatrix}.
\]
The corresponding pushforward distributions are
\[
    (\overline d_X)_{\#}\mu_X^{\otimes2}
    =\frac19\delta_0+\frac49\delta_{1/2}+\frac49\delta_{5/2},
    \qquad
    (\overline d_Y)_{\#}\mu_Y^{\otimes2}
    =\frac19\delta_0+\frac89\delta_{3/2}.
\]
If $\gamma\in\mathcal C^{G\times G}\bigl(
  (\mu_X^{\otimes2},\alpha_X\times\alpha_X),
  (\mu_Y^{\otimes2},\alpha_Y\times\alpha_Y)\bigr)$,
the triangle inequality gives
\[
    \norm{d_X-d_Y}_{L^1(\gamma)}
    \geq\norm{\overline d_X-\overline d_Y}_{L^1(\gamma)}
    \geq d_{\mathrm W,1}^{\mathbb R}\bigl(
      (\overline d_X)_{\#}\mu_X^{\otimes2},
      (\overline d_Y)_{\#}\mu_Y^{\otimes2}\bigr)=\frac89.
\]
Set
\[
    \gamma_0:=\frac19\sum_{i,i'=1}^3
      \delta_{\bigl((i,i'),(i,i')\bigr)}.
\]
The $G\times G$--coupling $\gamma_0$ between
$(\mu_X^{\otimes2},\alpha_X\times\alpha_X)$ and
$(\mu_Y^{\otimes2},\alpha_Y\times\alpha_Y)$ has cost
\[
    \frac19\sum_{i,i'=1}^3|d_X(i,i')-d_Y(i,i')|=\frac89,
\]
so
\[
    \operatorname{SLB}_1^{G\times G}\bigl(
      (\mathcal X,\alpha_X),(\mathcal Y,\alpha_Y)\bigr)=\frac49.
\]
\end{itemize}

\phantomsection
\label{pfGeightpointactions}

\paragraph{Computation for Example~\ref{exGeightpointactions}.}
\begin{itemize}
\item We have
$\operatorname{SLB}_p(\mathcal X,\mathcal Y)
=\operatorname{TLB}_p(\mathcal X,\mathcal Y)=0$,
since the underlying mm-spaces coincide.
Since both $G$--actions are isometric,
Proposition~\ref{propGchainineq}(a) gives
\[
    \operatorname{FLB}_p^G\bigl(
      (\mathcal X,\alpha_X),(\mathcal Y,\alpha_Y)\bigr)
    =\operatorname{SLB}_p^G\bigl(
      (\mathcal X,\alpha_X),(\mathcal Y,\alpha_Y)\bigr)
    =\operatorname{TLB}_p^G\bigl(
      (\mathcal X,\alpha_X),(\mathcal Y,\alpha_Y)\bigr)=0.
\]

\item For $\operatorname{SLB}_p^{G\times G}\bigl(
  (\mathcal X,\alpha_X),(\mathcal Y,\alpha_Y)\bigr)$, fix
$\gamma\in\mathcal C^{G\times G}\bigl(
  (\mu_X^{\otimes2},\alpha_X\times\alpha_X),
  (\mu_Y^{\otimes2},\alpha_Y\times\alpha_Y)\bigr)$.
If $y=y'\in\{5,6,7,8\}$, then $\alpha_Y(a,y')=y'$ and hence
$d_Y(y,y')=d_Y(y,\alpha_Y(a,y'))=0$.
Since $\alpha_X(a,x')\ne x'$, the point $x$ cannot equal both
$x'$ and $\alpha_X(a,x')$. Thus at least one of $d_X(x,x')$ and
$d_X(x,\alpha_X(a,x'))$ is at least $1$.
Consequently, for $1\leq p<\infty$,
\[
    |d_X(x,x')-d_Y(y,y')|^p
    +|d_X(x,\alpha_X(a,x'))-d_Y(y,\alpha_Y(a,y'))|^p\geq1
\]
whenever $y=y'\in\{5,6,7,8\}$.
Integrating the pointwise inequality
and using the $Y^2$--marginal of $\gamma$ therefore gives
\[
\begin{aligned}
    2\norm{d_X-d_Y}_{L^p(\gamma)}^p
    &=2\int_{X^2\times Y^2}|d_X(x,x')-d_Y(y,y')|^p\,\gamma(dx\times dx'\times dy\times dy')\\
    &=\int_{X^2\times Y^2}|d_X(x,x')-d_Y(y,y')|^p\,\gamma(dx\times dx'\times dy\times dy')\\
    &\quad+\int_{X^2\times Y^2}
      |d_X(x,\alpha_X(a,x'))-d_Y(y,\alpha_Y(a,y'))|^p\,\gamma(dx\times dx'\times dy\times dy')\\
    &\geq\mu_Y^{\otimes2}\bigl(\{(5,5),(6,6),(7,7),(8,8)\}\bigr)
    =\frac1{16}.
\end{aligned}
\]
The $G\times G$--invariance of $\gamma$, applied to $(e,a)$,
makes the two integrals above equal.
For $p=\infty$, the same invariance gives the two absolute differences
above the same $\gamma$--essential supremum.
At least one of them is at least $1$ whenever
$y=y'\in\{5,6,7,8\}$, a set of $\gamma$--measure $1/16$.
Their common essential supremum is therefore at least $1$, so
$\norm{d_X-d_Y}_{L^\infty(\gamma)}\geq1$.
Therefore, Proposition~\ref{propGchainineq}(b) gives, for every
$p\in[1,\infty]$,
\[
    0<\frac12\left(\frac1{32}\right)^{1/p}
    \leq\operatorname{SLB}_p^{G\times G}\bigl(
      (\mathcal X,\alpha_X),(\mathcal Y,\alpha_Y)\bigr)
    \leq\operatorname{TLB}_p^{G\times G}\bigl(
      (\mathcal X,\alpha_X),(\mathcal Y,\alpha_Y)\bigr).
\]
\end{itemize}

\paragraph{Computation for Remark~\ref{remSameSpaceActionProfiles}(b).}\mbox{}\par
\noindent Identify the two copies of the space in
Example~\ref{exGeightpointactions}. The table lists the ordered pairs
$(x,x')\in X\times X$ for each value of the two functions.
\begingroup
\setlength{\arraycolsep}{4.5pt}
\[
\begin{array}{c|c|c|c}
 \text{function} & 2 & 1 & 0\\ \hline
 \bigl|d_X\circ(\operatorname{id}_X\times\alpha_X(a,\cdot))-d_X\bigr|
 & \begin{gathered}
     (5,5),(5,6),(6,5),(6,6),\\
     (7,7),(7,8),(8,7),(8,8)
   \end{gathered}
 & \begin{gathered}
     (1,1),(1,2),(2,1),(2,2),\\
     (3,3),(3,4),(4,3),(4,4)
   \end{gathered}
 & \text{other pairs}\\[6pt] \hline
 \bigl|d_X\circ(\operatorname{id}_X\times\alpha_Y(a,\cdot))-d_X\bigr|
 & \begin{gathered}
     (1,1),(1,3),(2,2),(2,4),\\
     (3,1),(3,3),(4,2),(4,4)
   \end{gathered}
 & \begin{gathered}
     (1,2),(1,4),(2,1),(2,3),\\
     (3,2),(3,4),(4,1),(4,3)
   \end{gathered}
 & \text{other pairs}
\end{array}
\]
\endgroup

\begin{proof}[Proof of Proposition~\ref{propSameSpaceActions}]
Fix $p\in[1,\infty]$ and a $G\times G$--coupling
$\gamma\in\mathcal C^{G\times G}
((\mu_X^{\otimes2},\alpha_1\times\alpha_1),
 (\mu_X^{\otimes2},\alpha_2\times\alpha_2))$.
Write $(x_1,x_1',x_2,x_2')\in X^4$ for its integration variables.

For every $g\in G$, the $G\times G$--invariance of $\gamma$, applied to
$(e_G,g)$, means that the map
\[
    (x_1,x_1',x_2,x_2')\longmapsto
    (x_1,\alpha_1(g,x_1'),x_2,\alpha_2(g,x_2'))
\]
preserves $\gamma$. Consequently,
for $1\leq p<\infty$,
\[
\begin{aligned}
 &\int_{X^4}
   |d_X(x_1,\alpha_1(g,x_1'))-d_X(x_2,\alpha_2(g,x_2'))|^p
   \,\gamma(dx_1\times dx_1'\times dx_2\times dx_2')\\
 &\qquad=\int_{X^4}|d_X(x_1,x_1')-d_X(x_2,x_2')|^p
   \,\gamma(dx_1\times dx_1'\times dx_2\times dx_2').
\end{aligned}
\]
The marginals of $\gamma$ identify the two profile values with the
$p$--th roots of the corresponding integrals over $X^4$. The reverse triangle inequality,
Minkowski's inequality, and the preceding identity therefore give
\[
\begin{aligned}
 |\rho_{\alpha_1,p}(g)-\rho_{\alpha_2,p}(g)|
 \leq2\left(\int_{X^4}|d_X(x_1,x_1')-d_X(x_2,x_2')|^p
   \,\gamma(dx_1\times dx_1'\times dx_2\times dx_2')\right)^{1/p}.
\end{aligned}
\]
For $p=\infty$, the same measure-preserving map preserves
$\gamma$--essential suprema. The marginals of $\gamma$, the reverse
triangle inequality, and subadditivity of the essential supremum
therefore bound
$|\rho_{\alpha_1,\infty}(g)-\rho_{\alpha_2,\infty}(g)|$
by twice the $\gamma$--essential supremum of
$|d_X(x_1,x_1')-d_X(x_2,x_2')|$.
These essential suprema are taken with respect to $\gamma$, not over
all of $X^4$.
Taking the supremum over $g\in G$ and then the infimum over $\gamma$
proves the first lower estimate in~\eqref{eq:same-space-action-lower}:
the factor $1/4$ accounts for the factor $2$ above and the factor $1/2$
in the definition of $\operatorname{SLB}_p^{G\times G}$.
\par

For the $\operatorname{TLB}_p^{G\times G}$ estimate, fix $g\in G$.

First suppose $1\leq p<\infty$. Fix $x_1,x_2\in X$ and a
$G$--coupling $\mu$ of $(\mu_X,\alpha_1)$ and $(\mu_X,\alpha_2)$.
Consider the two row quantities
\[
    \left(\int_X
      |d_X(x_i,\alpha_i(g,x_i'))-d_X(x_i,x_i')|^p
      \,\mu_X(dx_i')\right)^{1/p},\qquad i\in\{1,2\}.
\]
Since $\mu$ has both marginals equal to $\mu_X$, the reverse triangle
inequality and Minkowski's inequality bound the absolute difference
of these two quantities by
\[
    2\left(\int_{X^2}|d_X(x_1,x_1')-d_X(x_2,x_2')|^p
      \,\mu(dx_1'\times dx_2')\right)^{1/p}.
\]
Here the factor $2$ follows from diagonal $G$--invariance of $\mu$:
the change of variables
$(x_1',x_2')\mapsto(\alpha_1(g,x_1'),\alpha_2(g,x_2'))$
makes the transformed and untransformed distance-difference integrals
equal. Taking the infimum over $\mu$ bounds the same absolute
difference by $2c_{\mathcal X,\mathcal X,p}^G(x_1,x_2)$, where
\[
\begin{aligned}
 c_{\mathcal X,\mathcal X,p}^G(x_1,x_2)
    =\inf_{\mu\in\mathcal C^G((\mu_X,\alpha_1),(\mu_X,\alpha_2))}
 \left(\int_{X^2}|d_X(x_1,x_1')-d_X(x_2,x_2')|^p
      \,\mu(dx_1'\times dx_2')\right)^{1/p}.
\end{aligned}
\]
Let $\nu$ be any $G$--coupling of $(\mu_X,\alpha_1)$ and $(\mu_X,\alpha_2)$.
Tonelli's theorem and the marginals of $\nu$ give, for $i\in\{1,2\}$,
\[
    \int_{X^2}\int_X
      |d_X(x_i,\alpha_i(g,x_i'))-d_X(x_i,x_i')|^p
      \,\mu_X(dx_i')\,\nu(dx_1\times dx_2)
    =\rho_{\alpha_i,p}(g)^p.
\]
Applying the reverse triangle inequality to the $p$--th roots of
the outer integrals and then using the pointwise bound yields
\[
    |\rho_{\alpha_1,p}(g)-\rho_{\alpha_2,p}(g)|
    \leq2\left(\int_{X^2}c_{\mathcal X,\mathcal X,p}^G(x_1,x_2)^p
      \,\nu(dx_1\times dx_2)\right)^{1/p}.
\]
For $p=\infty$, replace the row quantities by the corresponding
$\mu_X$--essential suprema. The same argument with essential suprema,
using diagonal $G$--invariance and taking the infimum over $\mu$, gives the
pointwise bound $2c_{\mathcal X,\mathcal X,\infty}^G(x_1,x_2)$.
Continuity and full support of $\mu_X$ identify each row essential
supremum with its maximum over $x_i'\in X$. These row maxima are
continuous in $x_i$, so their $\nu$--essential suprema equal
$\rho_{\alpha_i,\infty}(g)$, because the corresponding marginal of
$\nu$ is $\mu_X$. The reverse triangle inequality for these outer
essential suprema consequently gives
\[
    |\rho_{\alpha_1,\infty}(g)-\rho_{\alpha_2,\infty}(g)|
    \leq2\norm{c_{\mathcal X,\mathcal X,\infty}^G}_{L^\infty(\nu)}.
\]
\par
Taking the infimum over $\nu$ and then the supremum over $g\in G$
proves the lower estimate for $\operatorname{TLB}_p^{G\times G}$
in~\eqref{eq:same-space-action-lower}.
\end{proof}

\subsection{\texorpdfstring{Measurable selection lemma}{Measurable selection lemma}}
\label{pfmeasurablepointedGselection}

\begin{proof}[Proof of Lemma~\ref{lem:measurable-pointed-G-selection}]
By Proposition~\ref{propG-couplings}, the set
$\mathcal C^G(\mu_X,\mu_Y)$ of $G$--couplings of
$(\mu_X,\alpha_X)$ and $(\mu_Y,\alpha_Y)$ is nonempty, compact,
and convex under the weak topology. It is metrizable, since $X\times Y$
is Polish. Define
\[
\begin{aligned}
    J_p:S\times\mathcal C^G(\mu_X,\mu_Y)&\longrightarrow[0,\infty],\\
    (s,\mu)&\longmapsto\norm{c(s,\cdot,\cdot)}_{L^p(\mu)}.
\end{aligned}
\]
For $p<\infty$, $J_p$ is lower semicontinuous by the Portmanteau theorem:
if $(s_n,\mu_n)_{n\in\mathbb N}$ converges to $(s,\mu)$, then
$(\delta_{s_n}\otimes\mu_n)_{n\in\mathbb N}$ converges weakly to
$\delta_s\otimes\mu$, and $c^p$ is continuous and nonnegative.
For $p=\infty$, the identity $J_\infty=\sup_{q\in\mathbb N,\,q\geq1}J_q$
gives the same conclusion.
Compactness and the finite-cost assumption imply that
\[
    v(s):=\min_{\mu\in\mathcal C^G(\mu_X,\mu_Y)}J_p(s,\mu)
\]
is attained and finite for every $s\in S$.
Moreover, $v:S\to[0,\infty)$ is lower semicontinuous: for every
$r\geq0$, its sublevel set is the projection onto $S$ of the closed set
$\{(s,\mu):J_p(s,\mu)\leq r\}$, and the other factor
$\mathcal C^G(\mu_X,\mu_Y)$ is compact.

Let $\operatorname{Opt}_p:S\rightrightarrows\mathcal C^G(\mu_X,\mu_Y)$
assign to $s$ the set
\[
    \operatorname{Opt}_p(s)
    :=\{\mu\in\mathcal C^G(\mu_X,\mu_Y):J_p(s,\mu)=v(s)\}.
\]
Its graph is Borel because $J_p$ and $v$ are Borel, and each
$\operatorname{Opt}_p(s)$ is nonempty and compact.
These sets are convex: for $p<\infty$, $J_p(s,\mu)^p$ is affine in
$\mu$; for $p=\infty$, a convex combination of two measures on which
$c(s,\cdot,\cdot)\leq v(s)$ almost everywhere has the same property.

The following measurable minimization step uses the
Arsenin--Kunugui theorem~\cite[Theorem~18.18]{Kec95}; see
also~\cite[Section~4]{Zae15} for measurable selection in constrained
optimal transport.
Choose a sequence $(f_n)_{n\in\mathbb N}$ of bounded continuous functions
$f_n:X\times Y\to\mathbb R$, with $\norm{f_n}_\infty\leq1$, that
separates probability measures, and define
\[
\begin{aligned}
    \Psi:\mathcal C^G(\mu_X,\mu_Y)&\longrightarrow[0,1],\\
    \mu&\longmapsto\sum_{n=1}^{\infty}2^{-n}
      \left(\int_{X\times Y}f_n\,d\mu\right)^2.
\end{aligned}
\]
Uniform convergence makes $\Psi$ continuous, and separation makes it
strictly convex. Thus $\Psi$ has a unique minimizer on each compact
convex set $\operatorname{Opt}_p(s)$.
For every $r\in\mathbb Q$, the Borel set
\[
    \{(s,\mu):\mu\in\operatorname{Opt}_p(s),\ \Psi(\mu)<r\}
\]
has sections that are open subsets of compact metrizable spaces,
hence $\sigma$--compact. The Arsenin--Kunugui theorem makes its
projection onto $S$ Borel, so the function
$s\mapsto\min_{\mu\in\operatorname{Opt}_p(s)}\Psi(\mu)$ is Borel.
The graph of the unique minimizers is consequently Borel.
A second application of the same theorem gives a Borel map
$S\to\mathcal C^G(\mu_X,\mu_Y)$, $s\mapsto\mu_s$, choosing these
minimizers. In particular, $J_p(s,\mu_s)=v(s)$.

Finally, the invariance of $c$ and of every
$\mu\in\mathcal C^G(\mu_X,\mu_Y)$ gives
$J_p(\alpha_S(g,s),\mu)=J_p(s,\mu)$ for every $g\in G$ and $s\in S$.
Hence $\operatorname{Opt}_p(\alpha_S(g,s))=\operatorname{Opt}_p(s)$.
Uniqueness of the minimizer of the fixed function $\Psi$ on this common
set gives $\mu_{\alpha_S(g,s)}=\mu_s$.
\end{proof}

\end{document}